\documentclass{amsart}
\usepackage{amsmath,amscd,xypic,amssymb,combelow,color,enumitem,graphicx,float,comment,mathtools,mathrsfs,tikz-cd,mathdots,amsbsy}

\newtheorem{theorem}[subsection]{Theorem}  

\newtheorem{proposition}[subsection]{Proposition}
\newtheorem{lemma}[subsection]{Lemma}
\newtheorem{corollary}[subsection]{Corollary}
\newtheorem{conjecture}[subsection]{Conjecture}
\newtheorem{definition}[subsection]{Definition}
\newtheorem{claim}[subsection]{Claim}

\newtheorem{remark}[subsection]{Remark}

\def\fg{{\mathfrak{g}}}

\def\fm{{\mathfrak{m}}}

\def\fsl{{\mathfrak{sl}}}

\def\BC{{\mathbb{C}}}

\def\BN{{\mathbb{N}}}

\def\BZ{{\mathbb{Z}}}

\def\CI{{\mathcal{I}}}

\def\CM{{\mathcal{M}}}

\def\CO{{\mathcal{O}}}
\def\CP{{\mathcal{P}}}
\def\CQ{{\mathcal{Q}}}
\def\CR{{\mathcal{R}}}
\def\CS{{\mathcal{S}}}

\def\CV{{\mathcal{V}}}

\def\ph{\varphi}

\def\sym{\textrm{sym}}
\def\Sym{\textrm{Sym}}

\def\uu{U_q(L\fsl_2)}

\def\UU{U_q(L\fg)}
\def\UUp{U_q^+(L\fg)}

\def\UUm{U_q^-(L\fg)}

\def\bs{\boldsymbol{\varsigma}}

\def\nn{{\mathbb{N}^I}}

\def\bpsi{{\boldsymbol{\psi}}}

\def\bn{{\boldsymbol{n}}}

\def\bx{{\boldsymbol{x}}}
\def\by{{\boldsymbol{y}}}

\def\b0{{\boldsymbol{0}}}

\def\loccit{\emph{loc.~cit.~}}
\def\loccitt{\emph{loc.~cit.}}

\def\fS{\mathfrak{S}}

\begin{document}

\title[$q,t$-CHARACTERS VIA SHUFFLE ALGEBRAS]{\Large{\textbf{$q,t$-characters via shuffle algebras}}} 

\author[Andrei Negu\cb t]{Andrei Negu\cb t}

\address{École Polytechnique Fédérale de Lausanne (EPFL), Lausanne, Switzerland \newline \text{ } \ \ Simion Stoilow Institute of Mathematics (IMAR), Bucharest, Romania} 

\email{andrei.negut@gmail.com}
\def\uppercasenonmath#1{}

\maketitle

\begin{abstract} For every type $1$ finite-dimensional simple $\UU$-module, we use shuffle algebras to construct a $q,t$-character, whose $t=1$ specialization produces the usual $q$-character. We conjecture that our $q,t$-characters match those of Nakajima and Hernandez, and prove this modulo an explicit property of a Jantzen-like filtration on standard modules. We interpret the aforementioned property as a loop analogue of the relation between Jantzen layers of Verma modules and Kazhdan-Lusztig multiplicities. \end{abstract}

\section{Introduction}
\label{sec:intro}

\medskip 

\subsection{The conjecture}
\label{sub:intro conj}

Let $\fg$ be a complex finite-dimensional simple Lie algebra (henceforth referred to as ``finite type"), with symmetrized Cartan matrix 
\begin{equation}
\label{eqn:symmetrized cartan}
\Big(d_{ij} = (\alpha_i, \alpha_j) \in \BZ\Big)_{i,j \in I}
\end{equation}
which satisfies the well-known properties
\begin{align*}
&\frac{d_{ii}}2 = d_i \in \BZ_{>0}, \quad \forall i \in I \\
&d_{ij} = d_{ji} \in \BZ_{\leq 0}, \quad \forall i \neq j
\end{align*} 
Fix a parameter $q \in \BC^* \backslash \sqrt[\BN]{1}$, let $q_i=q^{d_i}$ and consider the quantum loop algebra $U_q(L\fg)$. We will be interested in studying type $1$ finite-dimensional simple modules
\[
U_q(L\fg) \curvearrowright L(\bpsi)
\]
which are indexed by loop weights
\[
\bpsi = \left(\psi_j(y) \right)_{j \in I} \in \left( \BC[[y^{-1}]]^\times \right)^I 
\]
Examples of loop weights include the fundamental and simple
\begin{align*}
&Y_{i,c} = \left( \left( \frac {yq_i-c}{y-q_ic} \right)^{\delta_{ij}} \right)_{j \in I} \\
&A_{i,c} = \left(\frac {yq^{d_{ij}}-c}{y-cq^{d_{ij}}} \right)_{j \in I}
\end{align*}
loop weights, respectively, for any $c \in \BC^*$. With this in mind, a classical fact that goes back to \cite{CP} is that the simple module $L(\bpsi)$ is finite-dimensional if and only if $\bpsi$ is dominant, i.e. it can be written as a product
\begin{equation}
\label{eqn:loop weight intro}
\bpsi = \prod_{i \in I} \prod_{c \in \BC^*} Y_{i,c}^{w_{i,c}}
\end{equation}
with $w_{i,c} \geq 0$ and almost all the $w_{i,c}$ being $0$. The simple modules $L(\bpsi)$ were initially studied in \cite{CP}, and their $q$-characters were introduced and studied in \cite{FR}:
\begin{equation}
\label{eqn:q character}
\chi_{q}(L(\bpsi)) = [\bpsi] \sum^{\text{multisets}}_{\bx = (x_{i1},\dots,x_{in_i})_{i \in I} \subset \BC^*} \dim_{\BC} \left( L(\bpsi)_{\bx} \right) \prod_{i \in I} A_{i,x_{i1}}^{-1} \dots A_{i,x_{in_i}}^{-1}
\end{equation} 
Indeed, there is a correspondence between multisets $\bx$ as above and joint eigenvalues for the commuting operators
\begin{equation}
\label{eqn:loop cartan intro}
\left\{\ph_{i,0}^+, \ph_{i,1}^+, \ph_{i,2}^+,\dots \right\}_{i \in I} \subset \UU
\end{equation}
acting on the module $L(\bpsi)$, with corresponding generalized eigenspaces $L(\bpsi)_{\bx}$. In \cite{H fr, H}, Hernandez constructed by algebraic means certain so-called $q,t$-characters
\begin{equation}
\label{eqn:q,t character}
\chi_{q,t}(L(\bpsi)) \in [\bpsi] \cdot \BZ[t^{\pm 1}, A_{i,c}^{-1}]_{i \in I, c \in \BC^*}
\end{equation} 
(the formal symbols $[\bpsi]$ for various loop weights $\bpsi$ are multiplied component-wise) which he showed are completely determined by the following axioms. These axioms are generalizations of those used by Nakajima in simply-laced types (\cite{Na short, Na 1, Na 2}), which provided the original notion of $q,t$-characters using quiver varieties.

\medskip 

\noindent \textbf{Axiom 1:} $\chi_{q,t}(L(\bpsi))$ is invariant under $t \leftrightarrow t^{-1}$, i.e.
\begin{equation}
\label{eqn:axiom 1}
\chi_{q,t^{-1}}(L(\bpsi)) = \chi_{q,t}(L(\bpsi))
\end{equation}

\medskip 

\noindent \textbf{Axiom 2:} for any $j \in I$, we have
\begin{equation}
\label{eqn:axiom 2}
\chi_{q,t}(L(\bpsi)) \in \BZ[t^{\pm 1}, Y_{i,c}^{\pm 1}]_{i \neq j, c \in \BC^*}\text{-span} \Big( \text{RHS of \eqref{eqn:q,t-character root sl 2}} \Big)
\end{equation} 
The expressions inside the span in \eqref{eqn:axiom 2} are the $q,t$-characters for the subalgebra $U_{q_j}(L\fsl_2) \subset \UU$, which we will recall and fully describe in Section~\ref{sec:sl 2}.

\medskip 

\noindent \textbf{Axiom 3:} if $\bpsi = Y_{i_1,c_1} \dots Y_{i_N,c_N}$ with $\frac {c_s}{c_t} \notin q^{\BZ_{>0}}$ if $s<t$, consider the expression  
\begin{equation}
\label{eqn:axiom 3 def}
t^{-\#} \chi_{q,t} \left(L(Y_{i_1,c_1}) \right) *_t \dots *_t \chi_{q,t} \left(L(Y_{i_N,c_N}) \right)
\end{equation}
with the $t$-deformed multiplication $*_t$ defined in \eqref{eqn:star}. The prefactor $t^{-\#}$ is defined so that the leading term $[\bpsi]$ has coefficient $1$ in \eqref{eqn:axiom 3 def}. Then the axiom states that
\begin{equation}
\label{eqn:axiom 3}
\Big(\text{expression \eqref{eqn:axiom 3 def}}\Big) \in \chi_{q,t}(L(\bpsi)) + \sum^{\text{dominant}}_{\bpsi' < \bpsi} t^{-1}\BZ[t^{-1}] \cdot \chi_{q,t}(L(\bpsi'))
\end{equation}
where we write $\bpsi' \leq \bpsi$ if $\bpsi' \in \bpsi \prod_{\text{various }i,c} A_{i,c}^{-1}$.

\medskip 

\begin{conjecture}
\label{conj:main} 

(\cite{H}) We have $\chi_{q,t}(L(\bpsi))|_{t \mapsto 1} = \chi_q(L(\bpsi))$ for all $\bpsi$.

\end{conjecture}

\medskip 

\noindent For simply-laced $\fg$, Conjecture \ref{conj:main} was proved using quiver varieties in Nakajima's seminal work (\cite{Na short, Na 1, Na 2}), which was also the origin of $q,t$-characters. In \cite{H}, Hernandez generalized the algebraic aspects of $q,t$-characters to all finite type $\fg$, and stated Conjecture~\ref{conj:main}. This conjecture was later proved in \cite{FHOO} for type $B$ and in \cite{FQ} for type $C$, by using various interesting techniques that go beyond the scope of this paper (see also \cite{FHOO cluster,KKO,Na cluster} for further connections to the cluster algebras of \cite{HL}). It would be very interesting to give a uniform proof of Conjecture~\ref{conj:main}.

\medskip 

\noindent In the present paper, we use shuffle algebras to construct alternate $q,t$-characters
\begin{equation}
\label{eqn:shuffle q,t character}
\chi_{q,t}^{\text{shuf}}(L(\bpsi))
\end{equation}
We will prove that the objects \eqref{eqn:shuffle q,t character} satisfy Axioms $1$ and $2$, together with Axiom $3'$ that will be described in Subsection~\ref{sub:axiom 3 prime}. The latter axiom is an alternate version of the triangularity condition \eqref{eqn:axiom 3}. Our construction makes manifest the equality
\begin{equation}
\label{eqn:main intro}
\chi_{q,t}^{\text{shuf}}(L(\bpsi)) \Big|_{t \mapsto 1} = \chi_q(L(\bpsi))
\end{equation}
for all $\bpsi$. In Conjecture~\ref{conj:jantzen}, we propose a technical statement about shuffle algebras, which we interpret as a loop version of a construction of \cite{GJ} pertaining to Kazhdan-Lusztig polynomials. We will prove that the aforementioned conjecture implies
\begin{equation}
\label{eqn:match intro}
\chi_{q,t}^{\text{shuf}}(L(\bpsi)) = \chi_{q,t}(L(\bpsi))
\end{equation}
Taken together, \eqref{eqn:main intro} and \eqref{eqn:match intro} provide a proof of Conjecture~\ref{conj:main} uniformly in $\fg$, conditionally on Conjecture~\ref{conj:jantzen}.

\medskip 

\subsection{The construction}
\label{sub:intro cons}

We recall that the $q$-characters of simple modules are intimately related to Drinfeld's new triangular decomposition:
\begin{equation}
\label{eqn:triangular intro}
\UUp \otimes \frac {\BC[\ph_{i,0}^{\pm},\ph_{i,1}^{\pm},\ph_{i,2}^{\pm},\dots]_{i \in I}}{(\ph_{i,0}^+\ph_{i,0}^--1)_{i \in I}} \otimes \UUm \xrightarrow{\sim} \UU
\end{equation}
Following \cite{E,FO,NT}, we will consider the realization of $\UUm$ as a shuffle algebra
\[
\UUm \cong \CS^- \subseteq \bigoplus_{(n_i\geq 0)_{i \in I}} \BC[z_{i1}^{\pm 1},\dots,z_{in_i}^{\pm 1}]^{\sym}_{i \in I}
\]
where $\CS^-$ is the set of symmetric Laurent polynomials that satisfy the wheel conditions \eqref{eqn:wheel}, made into an algebra using the shuffle product \eqref{eqn:shuffle product}. In \cite{N Cat}, we realized
\[
L(\bpsi) \cong \CS^- \Big/ J(\bpsi)
\]
where $J(\bpsi)$ is the set of symmetric Laurent polynomials that satisfy condition \eqref{eqn:j n}. A similar quotient construction exists for the generalized eigenspaces $L(\bpsi)_{\bx}$ with respect to the commutative subalgebra \eqref{eqn:loop cartan intro}, see \eqref{eqn:j x}, which allows one to interpret the coefficients of the $q$-character \eqref{eqn:q character} as the dimensions of certain vector spaces. In the present paper, we consider the filtration
\begin{equation}
\label{eqn:filtration simple intro}
L(\bpsi)_{\bx} = L(\bpsi)_{\bx}^{\geq 0} \supseteq L(\bpsi)_{\bx}^{\geq 1} \supseteq L(\bpsi)_{\bx}^{\geq 2} \supseteq \dots \supseteq 0
\end{equation}
induced from the natural filtration of $\CS^-$ by order of vanishing of Laurent polynomials at $\bx = (x_{i1},\dots,x_{in_i})_{i \in I}$. Then we form the Hilbert series 
\begin{multline}
\label{eqn:q,t character shuffle}
\chi_{q,t}^{\text{shuf}}(L(\bpsi)) = [\bpsi] \sum_{d \geq 0} \sum^{\text{multisets}}_{\bx = (x_{i1},\dots,x_{in_i})_{i \in I} \subset \BC^*} \\ \dim_{\BC} \left( \frac {L(\bpsi)^{\geq d}_{\bx}}{L(\bpsi)^{\geq d+1}_{\bx}} \right) t^{\tau(\bpsi)_{\bx}-2d} \prod_{i \in I} A_{i,x_{i1}}^{-1} \dots A_{i,x_{in_i}}^{-1}
\end{multline} 
where $\tau(\bpsi)_{\bx}$ is defined in \eqref{eqn:tau}. Setting $t=1$ clearly yields \eqref{eqn:main intro}. 

\medskip 

\begin{theorem}
\label{thm:main}

For all finite types $\fg$ and all highest loop weights $\bpsi$ as in \eqref{eqn:loop weight intro}, the expression $\chi_{q,t}^{\emph{shuf}}(L(\bpsi))$ of \eqref{eqn:q,t character shuffle} satisfies Axioms $1$ and $2$ of Subsection~\ref{sub:intro conj}. 

\end{theorem}

\medskip 

\subsection{Axiom $3$} 
\label{sub:axiom 3}

As explained in \cite{H}, the triangularity condition in \eqref{eqn:axiom 3} is not the only one that can determine $q,t$-characters uniquely, but it is simply (arguably) the most elegant one. We will now propose an alternate triangularity condition, which arises from the study of Jantzen filtrations on standard modules (and conjecturally yields the same $q,t$-characters as those of \loccitt, see \eqref{eqn:match intro}). We begin from the well-known fact that \eqref{eqn:axiom 3 def} should be interpreted as the $q,t$-character of the standard module of \cite{H, Na 2}:
\begin{equation}
\label{eqn:standard intro}
\UU \curvearrowright M(\widetilde{\bpsi})
\end{equation}
where we write $\widetilde{\bpsi}$ to indicate a factorization
\[
\bpsi = Y_{i_1,c_1}\dots Y_{i_N,c_N}
\]
with $\frac {c_s}{c_t} \notin q^{\BZ_{>0}}$ for all $s < t$. To construct \eqref{eqn:standard intro} explicitly using shuffle algebras, let 
\[
R = \BC[[\varepsilon]]
\]
Define
\[
M(\widetilde{\bpsi})_R = (\CS^- \otimes R) \Big/ J(\widetilde{\bpsi})_R
\]
where the ideal $J(\widetilde{\bpsi})_R$ will be constructed in Definition~\ref{def:standard}. The $R$-module $M(\widetilde{\bpsi})_R$ is free, which suggests to consider its central fiber
\[
M(\widetilde{\bpsi}) = M(\widetilde{\bpsi})_R \Big|_{\varepsilon = 0}
\]
It is a finite-dimensional $\UU$-module, which is isomorphic to the Weyl module of \cite{CP Weyl}. Its generalized eigenspaces with respect to the loop Cartan subalgebra \eqref{eqn:loop cartan intro} have a filtration akin to \eqref{eqn:filtration simple intro}:
\begin{equation}
\label{eqn:filtration standard intro}
M(\widetilde{\bpsi})_{\bx} = M(\widetilde{\bpsi})_{\bx}^{\geq 0} \supseteq M(\widetilde{\bpsi})_{\bx}^{\geq 1} \supseteq M(\widetilde{\bpsi})_{\bx}^{\geq 2} \supseteq \dots \supseteq 0
\end{equation}
Then we form the Hilbert series 
\begin{multline}
\label{eqn:q,t character shuffle standard}
\chi_{q,t}^{\text{shuf}}(M(\widetilde{\bpsi})) = [\bpsi] \sum_{d \geq 0} \sum^{\text{multisets}}_{\bx = (x_{i1},\dots,x_{in_i})_{i \in I} \subset \BC^*} \\ \dim_{\BC} \left( \frac {M(\widetilde{\bpsi})^{\geq d}_{\bx}}{M(\widetilde{\bpsi})^{\geq d+1}_{\bx}} \right) t^{\tau(\bpsi)_{\bx}-2d} \prod_{i \in I} A_{i,x_{i1}}^{-1} \dots A_{i,x_{in_i}}^{-1}
\end{multline} 
In Corollary~\ref{cor:product}, we will prove that 
\begin{equation}
\label{eqn:product formula}
\chi_{q,t}^{\text{shuf}}(M(\widetilde{\bpsi})) = t^{-\#} \chi_{q,t}^{\text{shuf}} \left(L(Y_{i_1,c_1}) \right) *_t \dots *_t \chi_{q,t}^{\text{shuf}} \left(L(Y_{i_N,c_N}) \right)
\end{equation}
with the notation as in \eqref{eqn:axiom 3 def}. The content of Axiom $3$ is therefore
\[
\chi_{q,t}^{\text{shuf}}(M(\widetilde{\bpsi})) \in \chi_{q,t}^{\text{shuf}}(L(\bpsi)) + \sum^{\text{dominant}}_{\bpsi' < \bpsi} t^{-1}\BZ[t^{-1}] \cdot \chi_{q,t}^{\text{shuf}}(L(\bpsi'))
\]
which should naturally underlie a composition series of the standard module $M(\widetilde{\bpsi})$. The positive powers of $t^{-1}$ which appear in the right-hand side of the formula above should be interpreted as measuring the location in the filtration \eqref{eqn:filtration standard intro} of the generators of the aforementioned composition factors of the standard module in question.

\medskip 

\subsection{Axiom $3'$}
\label{sub:axiom 3 prime}

By emulating the classical construction of \cite{J} for Verma modules of $\fg$ (see also \cite{BB, GJ} for the connection to Kazhdan-Lusztig multiplicities), we will construct a Jantzen-like filtration on standard modules. To do so, we will use the shuffle algebra incarnation to construct a symmetric contravariant $R$-bilinear form:
\begin{equation}
\label{eqn:form intro}
M(\widetilde{\bpsi})_R \otimes M(\widetilde{\bpsi})_R \xrightarrow{(\cdot,\cdot)_R} R
\end{equation}
As in the classical theory, define
\[
W^k = \Big\{v \in M(\widetilde{\bpsi}) \ \Big| \ \exists x \in M(\widetilde{\bpsi})_R \text{ s.t. } v = x|_{\varepsilon = 0} \text{ and }(x, M(\widetilde{\bpsi})_R )_R \in \varepsilon^kR \Big\}
\]
which provides a finite flag of $\UU$-submodules
\[
0 = W^m \subseteq \dots \subseteq W^2 \subseteq W^1 \subseteq W^0 = M(\widetilde{\bpsi}) 
\]
We have $W^1 = J(\bpsi)/J(\widetilde{\bpsi})$. The successive quotients 
\begin{equation}
\label{eqn:quotient}
Q^k = W^k/W^{k+1}
\end{equation}
inherit $\UU$-module structures. Just like in the classical theory, the $R$-bilinear form \eqref{eqn:form intro} induces a non-degenerate contravariant bilinear form
\begin{equation}
\label{eqn:form k}
Q^k \otimes Q^k \xrightarrow{(\cdot,\cdot)^k} \BC 
\end{equation}
for any $k$. We define the \emph{$q,t,r$-character} of standard modules as follows
\begin{multline}
\label{eqn:q,t,r}
\chi_{q,t,r}^{\text{shuf}}(M(\widetilde{\bpsi})) = [\bpsi] \sum_{k \geq 0} \sum_{d \geq 0} \sum^{\text{multisets}}_{\bx = (x_{i1},\dots,x_{in_i})_{i \in I} \subset \BC^*} \\ \dim_{\BC} \left( \frac {Q^{k,\geq d}_{\bx}}{Q^{k,\geq d+1}_{\bx}} \right) t^{\tau(\bpsi)_{\bx}-2d} r^k \prod_{i \in I} A_{i,x_{i1}}^{-1} \dots A_{i,x_{in_i}}^{-1}
\end{multline} 
where $Q_{\bx}^k$ is the generalized eigenspace of \eqref{eqn:quotient} on which the loop Cartan subalgebra acts with eigenvalue $\bx$, and
\[
Q^{k,\geq d}_{\bx} = \frac {W^k \cap M(\widetilde{\bpsi})_{\bx}^{\geq d}}{W^{k+1} \cap M(\widetilde{\bpsi})_{\bx}^{\geq d}}
\]
It is easy to see that setting $r = 1$ in \eqref{eqn:q,t,r} recovers \eqref{eqn:q,t standard}.

\medskip 

\begin{theorem}
\label{thm:axiom 3 prime}

The object \eqref{eqn:q,t,r} satisfies Axiom $3'$, namely the fact that
\begin{equation}
\label{eqn:axiom 3 prime}
\chi_{q,t,r}^{\emph{shuf}}(M(\widetilde{\bpsi})) = \chi_{q,t}^{\emph{shuf}}(L(\bpsi)) + \sum^{\emph{dominant}}_{\bpsi' < \bpsi} P_{\widetilde{\bpsi} \bpsi'}(t,r) \cdot \chi_{q,t}^{\emph{shuf}}(L(\bpsi'))
\end{equation}
where $P_{\widetilde{\bpsi} \bpsi'}(t,r) \in r\BN[t^{\pm 1},r]$ satisfy the identity
\begin{equation}
\label{eqn:functional identity}
P_{\widetilde{\bpsi} \bpsi'}(t^{-1},r) = P_{\widetilde{\bpsi} \bpsi'}(t,rt^2)
\end{equation}

\end{theorem}

\medskip 

\noindent We note that the set of polynomials $r\BN[t^{\pm 1},r]$ which satisfy \eqref{eqn:functional identity} enjoys the following key property of the set of polynomials $t^{-1}\BZ[t^{-1}]$ that featured in Axiom $3$ of \eqref{eqn:axiom 3}. For any two polynomials $P(t,r)$ and $P'(t,r)$ in this set, we have
\[
P(t,r) - P(t^{-1},r) = P'(t,r) - P'(t^{-1},r) \quad \Rightarrow P(t,r) = P'(t,r)
\] 
This fact is crucial to the functioning of the Kazhdan-Lusztig algorithm (see \cite{H}, which provides a loop analogue of the classical construction of \cite{KL}).

\medskip 

\subsection{The purity conjecture}
\label{sub:purity}

For any $\bpsi' < \bpsi$ in \eqref{eqn:axiom 3 prime}, we conjecture that
\begin{equation}
\label{eqn:conj}
P_{\widetilde{\bpsi} \bpsi'}(t,r) \text{ is a polynomial in }rt^{-1}
\end{equation}
If this is proved, then \eqref{eqn:product formula} and \eqref{eqn:axiom 3 prime} imply that $\chi_{q,t}^{\text{shuf}}(L(\bpsi))$ satisfies Axiom $3$ of \eqref{eqn:axiom 3}, and so we would conclude equation \eqref{eqn:match intro} and Conjecture~\ref{conj:main}.

\medskip  

\begin{conjecture}
\label{conj:jantzen}

For any $k > 0$, there is a composition series of $\UU$-modules
\begin{equation}
\label{eqn:jh k}
W^{k+1} = V_0 \subset V_1 \subset \dots \subset V_{n-1} \subset V_n = W^k
\end{equation}
with the following property. For any $\ell \in \{1,\dots,n\}$, we may choose a representative $F_{\ell} \in V_{\ell}$ of a generator of the simple quotient $V_{\ell}/V_{\ell-1}$ such that

\medskip 

\begin{itemize}[leftmargin=*]

\item once $V_{\ell-1}$ has been fixed, we choose the representative 
\begin{equation}
\label{eqn:conj 1}
F_{\ell} \in M(\widetilde{\bpsi})_{\by_{\ell}}
\end{equation}
with $\by_{\ell}$ having maximal number of entries, and

\medskip 

\item we choose $F_{\ell}$ among its coset modulo $V_{\ell-1}$ such that
\begin{equation}
\label{eqn:conj 2}
F_\ell \in M(\widetilde{\bpsi})_{\by_{\ell}}^{\geq d_{\ell}} \backslash M(\widetilde{\bpsi})_{\by_{\ell}}^{\geq d_{\ell}+1}
\end{equation}
with $d_{\ell}$ maximal. 

\end{itemize}

\medskip 

\noindent With the choices above, we have $2d_{\ell}-\tau(\bpsi)_{\by_{\ell}} = k$ for all $\ell \in \{1,\dots,n\}$.

\end{conjecture}

\medskip 

\noindent At the end of Section~\ref{sec:3}, we will prove that Conjecture~\ref{conj:jantzen} implies \eqref{eqn:conj}, and with it, formula \eqref{eqn:match intro} and Conjecture~\ref{conj:main}. Thus, we think of Conjecture~\ref{conj:jantzen} as the main representation theoretic result that remains to be proved. It is reminiscent of results of \cite{BB,W} in the classical theory. It is also quite likely that \eqref{eqn:conj} could be tackled by generalizing Nakajima's geometric framework (\cite{Na 1, Na 2}) from the setting of cohomology of smooth quiver varieties to that of critical cohomology.

\medskip

\subsection{Acknowledgements} I would like to thank David Hernandez and Keyu Wang for numerous very interesting conversations about the topics of this paper. I gratefully acknowledge the support of the Swiss National Science Foundation grant 10005316.

\bigskip 

\section{Simple modules via shuffle algebras}
\label{sec:algebra}

\medskip 

\subsection{The quantum affine algebra}
\label{sub:quantum affine algebra}

Fix a finite type Lie algebra $\fg$, which is completely determined by the integers $d_{ij}$ of \eqref{eqn:symmetrized cartan}. The Cartan matrix of $\fg$ is
\begin{equation}
\label{eqn:cartan}
\left(c_{ij} = \frac {2d_{ij}}{d_{ii}} \in \BZ\right)_{i,j \in I}
\end{equation}
Fix $q \in \BC^* \backslash \sqrt[\BN]{1}$ and a total order $<$ on $I$. Using the $d_{ij}$'s, we define the zeta function
\begin{equation}
\label{eqn:zeta}
\zeta_{ij}(x) = \frac {(-x)^{-\delta_{i>j}}(x-q^{-d_{ij}})}{(x-1)^{\delta_i^j}} \in \BC(x)
\end{equation}
for all $i,j \in I$, where we write $\delta_x^y$ for the Kronecker delta function, and $\delta_{x>y}$ for the indicator function of whether the statement $x>y$ is true or false. The following definition is due to Drinfeld (\cite{Dr}) and its equivalence to the usual Drinfeld-Jimbo quantum affine algebra is due to \cite{B}.

\medskip 

\begin{definition}
\label{def:quantum affine}

The quantum affine algebra (with trivial central charge) is
\begin{equation}
\label{eqn:quantum affine}
\UU = \BC \Big \langle e_{i,d}, f_{i,d}, \ph^\pm_{i,d'} \Big \rangle_{i \in I, d \in \BZ, d' \geq 0} \Big/ \Big(\text{relations \eqref{eqn:rel 1}-\eqref{eqn:rel 8}} \Big) 
\end{equation}
Using the notation $\delta(x) = \sum_{d \in \BZ} x^d$ and
\begin{align*}
&e_i(x) = \sum_{d \in \BZ} \frac {e_{i,d}}{x^d} \\
&f_i(x) = \sum_{d \in \BZ} \frac {f_{i,d}}{x^d} \\
&\ph_i^\pm(x) = \sum_{d' = 0}^{\infty} \frac {\ph^\pm_{i,d'}}{x^{\pm d'}}
\end{align*}
we impose the relations
\begin{equation}
\label{eqn:rel 1}
e_i(x) e_j(y) (x - yq^{d_{ij}}) = e_j(y) e_i(x) (xq^{d_{ij}} - y)
\end{equation}
\begin{equation}
\label{eqn:rel 2}
f_j(y) f_i(x)  (x - yq^{d_{ij}}) = f_i(x) f_j(y) (xq^{d_{ij}} - y)
\end{equation}
\begin{equation}
\label{eqn:rel 3}
\left[\ph^+_{i}(x), \ph^+_{j}(y)\right] = \left[\ph^+_{i}(x), \ph^-_{j}(y)\right] = \left[\ph^-_{i}(x), \ph^-_{j}(y)\right] = 0, \quad
\ph^+_{i,0}\ph^-_{i,0} = 1
\end{equation} 
\begin{align}
&\ph^\pm_i(x) e_j(y) = e_j(y) \ph^\pm_i(x) \frac {xq^{d_{ij}}-y}{x-yq^{d_{ij}}} \label{eqn:rel 4} \\
&f_j(y)\ph^\pm_i(x)  = \ph^\pm_i(x)  f_j(y) \frac {xq^{d_{ij}}-y}{x-yq^{d_{ij}}} \label{eqn:rel 5} 
\end{align}
\begin{equation}
\label{eqn:rel 6}
\Big[e_{i}(x), f_{j}(y)\Big] = \delta_{ij} \delta \left(\frac xy \right) \frac {\ph^+_i(x) - \ph^-_j(y)}{q_i-q_i^{-1}}
\end{equation} 
for all $i,j \in I$, as well as the relations (we write $\binom{n}{k}_{q}$ for $q$-binomial coefficients)
\begin{align}
\sum_{k=0}^{1-c_{ij}} (-1)^k \binom{1-c_{ij}}{k}_{q_i} \emph{Sym} \Big[ e_i(x_1) \cdots e_i(x_k) e_j(y) e_i(x_{k+1}) \cdots e_i(x_{1-c_{ij}}) \Big] = 0 \label{eqn:rel 7} \\
\sum_{k=0}^{1-c_{ij}} (-1)^k \binom{1-c_{ij}}{k}_{q_i} \emph{Sym} \Big[ f_i(x_1) \cdots f_i(x_k) f_j(y) f_i(x_{k+1}) \cdots f_i(x_{1-c_{ij}}) \Big] = 0 \label{eqn:rel 8}
\end{align}
for all $i \neq j$, where $q_i = q^{d_i}$ and we let $\emph{Sym}$ denote symmetrization over the $x$ variables. In equations \eqref{eqn:rel 4} and \eqref{eqn:rel 5}, we expand the rational function in the RHS in non-positive or non-negative powers of $\frac xy$, depending on whether $\pm$ is $+$ or $-$.

\end{definition}

\medskip 

\noindent There is a well-known triangular decomposition (see \cite{B})
\begin{equation}
\label{eqn:triangular}
\UU = \UUp \otimes \frac {\BC[\ph_{i,0}^\pm, \ph_{i,1}^\pm, \ph_{i,2}^\pm, \dots]_{i \in I}}{(\ph_{i,0}^+ \ph_{i,0}^--1)_{i \in I}} \otimes \UUm
\end{equation}
where $\UUp$ and $\UUm$ denote the subalgebras generated by $e_{i,d}$ and $f_{i,d}$, respectively. These two subalgebras are isomorphic to the abstract algebras generated by $e_{i,d}$ and $f_{i,d}$, respectively, modulo the applicable relations among \eqref{eqn:rel 1}-\eqref{eqn:rel 8}. 

\medskip 

\subsection{The shuffle algebra}
\label{sub:shuffle algebra}

The set $\BN$ will henceforth contain $0$, so
\[
\bs^i = (\underbrace{\dots,0,1,0,\dots}_{1 \text{ on }i\text{-th position}}) \quad \text{and} \quad \b0 = (0,\dots,0)
\]
denote elements of $\nn$. Consider the vector space
\begin{equation}
\label{eqn:big}
\CV^- = \bigoplus_{\bn = (n_i)_{i \in I} \in \nn} \BC[z_{i1}^{\pm 1},\dots,z_{in_i}^{\pm 1}]_{i \in I}^{\text{sym}} 
\end{equation} 
of \emph{color-symmetric} Laurent polynomials in the variables $z_{ia}$, i.e. those which are symmetric in $z_{i1},z_{i2},\dots$ for all $i \in I$ separately. The vector space $\CV^-$ is an algebra with respect to the following associative shuffle product (\cite{E,FO}):
\begin{equation}
\label{eqn:shuffle product}
F( z_{i1}, \dots, z_{i n_i})_{i \in I} * F'(z_{i1}, \dots,z_{i n'_i})_{i \in I} = \frac 1{\bn!  \bn'!}\,\cdot
\end{equation}
\[
\textrm{Sym} \left[ F(z_{i1}, \dots, z_{in_i})_{i \in I} F'(z_{i,n_i+1}, \dots, z_{i,n_i+n'_i})_{i \in I}
\prod_{i,j \in I} \mathop{\prod_{1 \leq a \leq n_i}}_{n_j < b \leq n_j+n_j'} \zeta_{ji} \left( \frac {z_{jb}}{z_{ia}} \right) \right]
\]
where $\bn! = \prod_{i \in I} n_i!$. Above, $\Sym$ denotes the sum over the symmetric group
\[
\fS_{\bn+\bn'} = \prod_{i \in I} \fS_{n_i+n_i'}
\]
which permutes the variables $z_{i1}, \dots, z_{i,n_i+n'_i}$ for each $i \in I$ separately. The unit of $\CS^-$ is
\begin{equation}
\label{eqn:vac}
\varnothing = \Big( \text{the function }1 \text{ in }\b0 \text{ variables}\Big)
\end{equation}
It was conjectured in \cite{E} and proved in \cite{NT} that there is an isomorphism
\begin{equation}
\label{eqn:iso} 
\Upsilon^- : \UUm \xrightarrow{\sim} \CS^- \subset \CV^-, \qquad f_{i,d} \mapsto z_{i1}^d
\end{equation}
where $\CS^-$ is the set of symmetric Laurent polynomials $F$ such that
\begin{equation}
\label{eqn:wheel}
F(\dots, z_{ia}, \dots,z_{jb},\dots)\Big|_{(z_{i1},z_{i2}, \dots, z_{im}) \mapsto (w, w q^{d_{ii}},  \dots, w q^{(m-1)d_{ii}}),\, z_{j1} \mapsto w q^{-d_{ij}}} =  0
\end{equation}
for any $i \neq j$ in $I$, where $m = 1 - c_{ij}$. The vanishing \eqref{eqn:wheel} is called a Feigin-Odesskii \emph{wheel condition}, after their discovery in \cite{FO}. Consider the \emph{horizontal grading}
\begin{equation}
\label{eqn:horizontal}
\CS^- = \bigoplus_{\bn \in \nn} \CS_{-\bn} \subseteq \bigoplus_{\bn \in \nn} \CV_{-\bn} = \CV^-
\end{equation}
where $\CS_{-\bn} \subseteq \CV_{-\bn}$ consist of Laurent polynomials in $\bn$ many colored variables. As a consequence of \eqref{eqn:iso}, we see that $\CS_{-\bn}$ is linearly spanned by elements of the form
\begin{equation}
\label{eqn:span}
f_{i_n,d_n} * \dots * f_{i_1,d_1} = \Sym \left[z_1^{d_1} \dots z_n^{d_n} \prod_{1 \leq a < b \leq n} \zeta_{i_ai_b} \left(\frac {z_a}{z_b} \right) \right]
\end{equation}
as $d_1,\dots,d_n \in \BZ$, and $i_1,\dots,i_n \in I$ range over \emph{orderings} of $\bn$, by which we mean 
\begin{equation}
\label{eqn:ordering n}
\bs^{i_1}+\dots+\bs^{i_n} = \bn
\end{equation} 
In \eqref{eqn:span}, we make the convention that each $z_a$ should be interpreted as $z_{i_a\bullet_a}$, where $\bullet_1,\dots,\bullet_n$ are the minimal positive integers such that $\bullet_a < \bullet_b$ if $a<b$ and $i_a = i_b$.

\medskip 

\subsection{Simple modules}
\label{sub:simple}

Let $\mathscr{P} \subset \BC[[y^{-1}]]$ denote the set of power series which

\medskip 

\begin{itemize} 
	
\item arise as expansions in $y^{-1}$ of rational functions $R(y)$,

\medskip 

\item such that $R(0)$ and $R(\infty)$ are non-zero and have product $1$,

\medskip 

\item all zeroes and poles of $R(y)$ lie in $q^{\BZ}$.

\medskip

\end{itemize} 

\noindent Following \cite{CP} (although our terminology will be slightly different), we will classify finite-dimensional modules of $\UU$ in terms of \emph{loop weights}
\begin{equation}
\label{eqn:loop weight}
\bpsi = \left(\psi_i(y) = \psi_{i,0} + \frac {\psi_{i,1}}y + \frac {\psi_{i,2}}{y^2} + \dots \right)_{i \in I} \in \mathscr{P}^I
\end{equation}

\medskip 

\noindent For any loop weight \eqref{eqn:loop weight}, we will write $L(\bpsi)$ for the unique type $1$ simple module generated by a vector $v$ which satisfies the properties
\begin{equation}
\label{eqn:highest weight}
\begin{split} 
&\ph_i^+(y) \cdot v = \psi_i(y) v, \quad \ \forall i \in I \\
&e_{i,d} \cdot v = 0, \qquad \forall i \in I, d \in \BZ 
\end{split}
\end{equation}
As shown in \loccitt, the simple module $L(\bpsi)$ is finite-dimensional if and only if there exist integers $\{w_{i,k} \geq 0\}_{i \in I}^{k \in \BZ}$ (all but finitely many of which are $0$) such that 
\begin{equation}
\label{eqn:finite-dimensional}
\bpsi = \prod_{i \in I} \prod_{k \in \BZ} Y_{i,q^k}^{w_{i,k}}
\end{equation}
where for all $c \in \BC^*$ we write
\begin{equation}
\label{eqn:fundamental}
Y_{i,c} = \left(1, \dots, 1, \frac {y q_i - c}{y-q_ic}, 1, \dots, 1 \right) 
\end{equation}
with the non-trivial rational function on the $i$-th factor. We will write $\mathscr{P}^I_{\text{f.d.}}$ for the set of loop weights of the form \eqref{eqn:finite-dimensional}. While the conventions above restrict the simple/standard modules from the Introduction to those whose spectral parameters lie in $q^{\BZ}$, the following block phenomenon is well known: if one proves all our results in the restricted setup then one can infer said results in the general case.

\medskip 

\begin{definition}
\label{def:simple}
	
(\cite{N Cat}) For any $\bpsi \in \mathscr{P}^I$, let $J(\bpsi) \subseteq \CS^-$ be given by
\begin{equation}
\label{eqn:j def}
J(\bpsi) = \bigoplus_{\bn \in \nn} J(\bpsi)_{\bn} 
\end{equation}
where $J(\bpsi)_{\bn}$ is the set of Laurent polynomials $F(z_{i1},\dots,z_{in_i})_{i \in I} \in \CS_{-\bn}$ such that
\begin{equation}
\label{eqn:j n}
\int_{z_1} \dots \int_{z_n} \frac {F (z_1,\dots,z_n)z_1^{d_1}\dots z_n^{d_n}}{\prod_{1\leq a < b \leq n} \zeta_{i_bi_a} \left(\frac {z_b}{z_a} \right)} \prod_{a=1}^n \psi_{i_a}(z_a) = 0
\end{equation}
for all $d_1,\dots,d_n \in \BZ$ and all orderings $i_1,\dots,i_n$ of $\bn$. In \eqref{eqn:j n}, we write $z_a = z_{i_a\bullet_a}$ where $\bullet_1,\dots,\bullet_n$ denote the minimal positive integers such that $\bullet_a < \bullet_b$ if $a<b$ and $i_a = i_b$, see the end of Subsection~\ref{sub:shuffle algebra}. The integral sign in \eqref{eqn:j n} is defined as
\[
\int_z f(z) = - \underset{z=0}{\emph{Res }} f(z) - \underset{z=\infty}{\emph{Res }} f(z)
\]
In the multivariate setting of \eqref{eqn:j n}, the fact that we place the integrals in the order $z_1,\dots,z_n$ should be read as requiring that the residues at $0$ and $\infty$ are first taken in the variable $z_n$, then in the variable $z_{n-1}$ $\dots$ and finally in the variable $z_1$. 

\end{definition}

\medskip 

\begin{theorem}
\label{thm:simple}

(\cite{N Cat}) For any $\bpsi \in \mathscr{P}^I$, the vector space
\begin{equation}
\label{eqn:l def}
L(\bpsi) = \CS^- \Big/ J(\bpsi)
\end{equation} 
is a simple $\UU$-module generated by the class of the element $\varnothing$ of \eqref{eqn:vac}, which satisfies properties \eqref{eqn:highest weight}. Explicitly, the action $\UU \curvearrowright L(\bpsi)$ is given as follows:

\medskip 

\begin{itemize}[leftmargin=*]
	
\item $\UUm \cong \CS^-$ acts on any $F(z_{i1},\dots,z_{in_i})_{i \in I} \in  \CS^- / J(\bpsi)$ by shuffle product \eqref{eqn:shuffle product};

\medskip 

\item $\ph_j^\pm(y)$ sends any $F(z_{i1},\dots,z_{in_i})_{i \in I} \in  \CS^- / J(\bpsi)$ to
\begin{equation}
\label{eqn:action psi}
F(z_{i1},\dots,z_{in_i})_{i \in I} \cdot \psi_j(y) \prod_{i \in I} \prod_{a=1}^{n_i} \frac {y - z_{ia}q^{d_{ij}}}{yq^{d_{ij}} - z_{ia}}
\end{equation}
expanded in negative or positive powers of $y$, depending on whether $\pm$ is $+$ or $-$;

\medskip 

\item $e_{j,d}$ sends any $F(z_{i1},\dots,z_{in_i})_{i \in I} \in  \CS^- / J(\bpsi)$ to
\begin{equation}
\label{eqn:action e}
\left( \underset{y=0}{\emph{Res}} - \underset{y=\infty}{\emph{Res}} \right) \frac {y^dF(\dots,z_{ia},\dots,y,\dots)}{\prod_{i,a}  \zeta_{ji} \left(\frac y{z_{ia}}\right)} \frac {\psi_j(y)}{q_j^{-1}-q_j}
\end{equation}
where in the right-hand side, we plug $y$ into one of the variables of $F$ of color $j$ (we declare the expression \eqref{eqn:action e} to be $0$ if $F$ does not have variables of color $j$) and then let $z_{ia}$ run over the remaining variables. 

\end{itemize} 

\end{theorem}

\medskip 

\noindent The weight decomposition of $L(\bpsi)$ is precisely 
\begin{equation}
\label{eqn:grading n}
L(\bpsi) = \bigoplus_{\bn \in \nn} L(\bpsi)_{\bn}
\end{equation}
where $L(\bpsi)_{\bn} = \CS_{-\bn} / J(\bpsi)_{\bn}$. In other words, the Cartan element $\ph_{i,0}^\pm$ acts on $L(\bpsi)_{\bn}$ by $q$ raised to a linear expression in $\bn$ (whose value will not matter to us).

\medskip 

\subsection{The pairing} 
\label{sub:pairing n}

We interpret Theorem~\ref{thm:simple} as a Verma-module like construction of simple modules of quantum loop algebras. As such, one expects an analogue of the Shapovalov form, which is provided by the following result. We still consider any $\bpsi \in \mathscr{P}^I$, i.e. we do not require \eqref{eqn:finite-dimensional} and so $L(\bpsi)$ need not be finite-dimensional.

\medskip 

\begin{proposition}
\label{prop:pairing n}
	
For any $\bn \in \nn$, we have a non-degenerate symmetric pairing
\begin{equation}
\label{eqn:pairing n}
L(\bpsi)_{\bn} \otimes L(\bpsi)_{\bn} \xrightarrow{( \cdot,\cdot )_{\bn}} \BC 
\end{equation}
given by (let $\gamma_{\bn} =  \prod_{i \in I} (q_i^{-1} - q_i)^{-n_i}$ below):
\begin{equation}
\label{eqn:pairing n formula}
(F,F')_{\bn} = \gamma_{\bn} \int_{z_1} \dots \int_{z_n} \frac {F (z_1,\dots,z_n)z_1^{d_1}\dots z_n^{d_n}}{\prod_{1\leq a < b \leq n} \zeta_{i_bi_a} \left(\frac {z_b}{z_a} \right)} \prod_{a=1}^n \psi_{i_a}(z_a)
\end{equation}	
for any $F'$ of the form \eqref{eqn:span}. See \eqref{eqn:j n} for the way to interpret the variables of $F$.
	
\end{proposition}

\medskip 

\begin{proof} Formula \eqref{eqn:pairing n formula} clearly defines the pairing \eqref{eqn:pairing n} in the first argument. Because the elements \eqref{eqn:span} span $\CS_{-\bn}$, and therefore also $L(\bpsi)_{\bn}$, the pairing is also determined in the second argument, but one must prove that it is well-defined. To this end, we will prove the following analogue of \cite[Lemma 2.17]{N Arb}, which will also establish the symmetry of the pairing $(\cdot,\cdot)_{\bn}$. If
\begin{align*}
&F = \Sym \left[w_1^{c_1} \dots w_n^{c_n} \prod_{1 \leq a < b \leq n} \zeta_{j_aj_b} \left(\frac {w_a}{w_b} \right) \right] \\
&F' = \Sym \left[z_1^{d_1} \dots z_n^{d_n} \prod_{1 \leq a < b \leq n} \zeta_{i_ai_b} \left(\frac {z_a}{z_b} \right) \right]
\end{align*} 
for possibly different orderings $i_1,\dots,i_n$ and $j_1,\dots,j_n$ of the same $\bn$ (we make the convention that $z_a = z_{i_a\bullet_a}$ and $w_a = z_{j_a\bullet'_a}$ for various $\bullet_a, \bullet'_a$, $\forall a \in \{1,\dots,n\}$), then	
\begin{multline}
\label{eqn:pairing equality} 
\int_{z_1} \dots \int_{z_n} \frac {F (z_1,\dots,z_n)z_1^{d_1}\dots z_n^{d_n}}{\prod_{1\leq a < b \leq n} \zeta_{i_bi_a} \left(\frac {z_b}{z_a} \right)} \prod_{a=1}^n \psi_{i_a}(z_a) \\ = \int_{w_1} \dots \int_{w_n} \frac {F' (w_1,\dots,w_n)w_1^{c_1}\dots w_n^{c_n}}{\prod_{1\leq a < b \leq n} \zeta_{j_bj_a} \left(\frac {w_b}{w_a} \right)} \prod_{a=1}^n \psi_{j_a}(w_a) 
\end{multline}
We have
\[
\text{LHS of \eqref{eqn:pairing equality}} = \int_{z_1} \dots \int_{z_n} \mathop{\sum_{\text{permutations }\sigma}}_{\text{ s.t. } i_a = j_{\sigma(a)}, \forall a} z_1^{c_{\sigma(1)}+d_1}\dots z_n^{c_{\sigma(n)}+d_n} \mathop{\prod_{a<b}}_{\sigma(a)<\sigma(b)} \frac {\zeta_{i_ai_b} \left(\frac {z_a}{z_b} \right)}{\zeta_{i_bi_a} \left(\frac {z_b}{z_a} \right)} \prod_{a=1}^n \psi_{i_a}(z_a)
\]
\[
\text{RHS of \eqref{eqn:pairing equality}} = \int_{w_1} \dots \int_{w_n} \mathop{\sum_{\text{permutations }\tau}}_{\text{ s.t. } j_a = i_{\tau(a)}, \forall a} w_1^{c_1+d_{\tau(1)}}\dots w_n^{c_n+d_{\tau(n)}} \mathop{\prod_{a<b}}_{\tau(a)<\tau(b)} \frac {\zeta_{j_aj_b} \left(\frac {w_a}{w_b} \right)}{\zeta_{j_bj_a} \left(\frac {w_b}{w_a} \right)}  \prod_{a=1}^n \psi_{j_a}(w_a) 
\]
If we replace $\tau$ by $\sigma^{-1}$ in the latter equality (and have the product run over all $\sigma(a)<\sigma(b)$ instead of over all $a<b$), then we obtain
\[
\text{RHS of \eqref{eqn:pairing equality}} = \int_{w_1} \dots \int_{w_n} \mathop{\sum_{\text{permutations }\sigma}}_{\text{ s.t. } i_a = j_{\sigma(a)}, \forall a} w_{\sigma(1)}^{c_{\sigma(1)}+d_1}\dots w_{\sigma(n)}^{c_{\sigma(n)}+d_n} \mathop{\prod_{a<b}}_{\sigma(a)<\sigma(b)} \frac {\zeta_{i_ai_b} \left(\frac {w_{\sigma(a)}}{w_{\sigma(b)}} \right)}{\zeta_{i_bi_a} \left(\frac {w_{\sigma(b)}}{w_{\sigma(a)}} \right)}  \prod_{a=1}^n \psi_{j_a}(w_a) 
\]
Because the only mixed poles (i.e. of the form $w_a-w_b\gamma$ for various $\gamma \in \BC^*$) in the integrand come from the zeta functions, we may reorder the contours as follows
\begin{multline*}
\text{RHS of \eqref{eqn:pairing equality}} = \mathop{\sum_{\text{permutations }\sigma}}_{\text{ s.t. } i_a = j_{\sigma(a)}, \forall a} \int_{w_{\sigma(1)}} \dots \int_{w_{\sigma(n)}}  w_{\sigma(1)}^{c_{\sigma(1)}+d_1}\dots w_{\sigma(n)}^{c_{\sigma(n)}+d_n} \\ \mathop{\prod_{a<b}}_{\sigma(a)<\sigma(b)} \frac {\zeta_{i_ai_b} \left(\frac {w_{\sigma(a)}}{w_{\sigma(b)}} \right)}{\zeta_{i_bi_a} \left(\frac {w_{\sigma(b)}}{w_{\sigma(a)}} \right)}  \prod_{a=1}^n \psi_{j_a}(w_a) 
\end{multline*}
After one performs the substitution $z_a = w_{\sigma(a)}$ for all $a$, one recognizes the above integral to match the LHS of \eqref{eqn:pairing equality}, which concludes the proof. \end{proof}

\medskip 

\noindent Formula \eqref{eqn:pairing n formula} is convenient for establishing the following contravariance properties
\begin{equation}
\label{eqn:contravariance 1}
\Big(e_{j,d} (F), F' \Big) =  \Big(F, f_{j,d} (F') \Big) 
\end{equation}
for all $j\in I$ and $d \in \BZ$, as well as
\begin{equation}
\label{eqn:contravariance 2}
\left(\ph_{j,d}^\pm (F), F' \right) =  \left(F, \ph_{j,d}^\pm (F') \right) 
\end{equation}
for all $j\in I$ and $d \geq 0$. The second formula is an immediate consequence of the fact that the loop Cartan elements act on $F$ and $F'$ via multiplication by color-symmetric Laurent polynomials, see \eqref{eqn:action psi}. Meanwhile, the first and third bullets in Theorem~\ref{thm:simple} show that both the left and right-hand sides of \eqref{eqn:contravariance 1} are equal to
\[
(\text{constant}) \int_{z_1} \dots \int_{z_n} \int_y \frac {F (z_1,\dots,z_n,y)z_1^{d_1}\dots z_n^{d_n}y^d}{\prod_{1\leq a < b \leq n} \zeta_{i_bi_a} \left(\frac {z_b}{z_a} \right)} \cdot \psi_j(y) \prod_{a=1}^n \frac {\psi_{i_a}(z_a)}{\zeta_{ji_a} \left(\frac y{z_a} \right)}
\]
for any $F'$ of the form \eqref{eqn:span}, where $y$ denotes a variable of $F$ of color $j$. 

\medskip 

\subsection{The spectrum of the loop Cartan subalgebra} 
\label{sub:spectrum}

As already remarked, \eqref{eqn:grading n} is the weight decomposition of the simple module $L(\bpsi)$, i.e. the eigenspace decomposition with respect to the Cartan subalgebra $\{\ph_{i,0}^\pm\}_{i\in I}$. We will now refine it to a loop weight decomposition, i.e. the generalized eigenspace decomposition of the simple module $L(\bpsi)$ with respect to the loop Cartan subalgebra $\{\ph_{i,d}^\pm\}_{i\in I}^{d \geq 0}$. Specifically, we use shuffle algebras to implement the following important feature of $\UU$, whose study goes back to \cite{FR}. The commuting elements
\begin{equation}
\label{eqn:loop cartan}
\left( \ph_{i,0}^+, \ph_{i,1}^+, \ph_{i,2}^+, \dots \right)_{i \in I} \in \UU 
\end{equation}
give an infinite family of commuting operators on the $\UU$-module $L(\bpsi)$. By general principles, the latter module splits up as a direct sum of generalized eigenspaces, which were shown in \cite{FM} to be indexed by unordered tuples $(x_{i1},\dots,x_{in_i}) \subset q^{\BZ}$. We parameterize the aforementioned generalized eigenspaces by
\begin{equation}
\label{eqn:x}
\bx = (x_{i1},\dots,x_{in_i})_{i \in I} \in \CQ_{\bn} := \prod_{i \in I} (q^{\BZ})^{(n_i)}
\end{equation}
More specifically, \loccit associated to $\bx$ the expression $\prod_{i \in I} \prod_{a=1}^{n_i} A_{i,x_{ia}}^{-1}$, where
\[
A_{i,c} = Y_{i,cq_i^{-1}} Y_{i,cq_i} \prod_{j \neq i} \prod_{r=0}^{-c_{ji}-1} Y_{j,cq_j^{c_{ji}+1+2r}}^{-1}= \left( \frac {zq^{d_{ij}} - c}{z - cq^{d_{ij}}} \right)_{j \in I}
\]
With this in mind, the following result was proved in \cite{N Cat}, again for all $\bpsi \in \mathscr{P}^I$.

\medskip 

\begin{theorem}
\label{thm:eigenspace}

The generalized eigenspace decomposition of the elements \eqref{eqn:loop cartan} is	
\begin{equation}
\label{eqn:eigenspace}
L(\bpsi)_{\bn} \cong \bigoplus_{\bx \in \CQ_{\bn}} L(\bpsi)_{\bx}
\end{equation}
where
\begin{equation}
\label{eqn:j x def}
L(\bpsi)_{\bx} = \CS_{-\bn} \Big/ J(\bpsi)_{\bx}
\end{equation}
Above, we define $J(\bpsi)_{\bx}$ to be the set of Laurent polynomials $F \in \CS_{-\bn}$ such that
\begin{equation}
\label{eqn:j x}
\underset{z_n = x_n}{\emph{Res}} \dots \underset{z_1 = x_1}{\emph{Res}} \frac {F (z_1,\dots,z_n)z_1^{d_1}\dots z_n^{d_n}}{\prod_{1\leq a < b \leq n} \zeta_{i_bi_a} \left(\frac {z_b}{z_a} \right)} \prod_{a=1}^n \psi_{i_a}(z_a) = 0 
\end{equation}
for all orderings $i_1,\dots,i_n$ of $\bn$, all $d_1,\dots,d_n \in \BZ$, and all 
\begin{equation} 
\label{eqn:ordering x}
\text{orderings }x_1,\dots,x_n \text{ of }\bx 
\end{equation} 
which underlie \eqref{eqn:ordering n}, i.e. collections $x_1,\dots,x_n \in \BC^*$ such that $x_a = x_{i_a\bullet_a}, \forall a$ for some $\bullet_a \in \{1,\dots,n_{i_a}\}$, subject to the requirement $\bullet_a \neq \bullet_b$ if $a \neq b$ and $i_a = i_b$.

\end{theorem}

\medskip 

\noindent It is clear that
\[
J(\bpsi)_{\bn} = \bigcap_{\bx \in \CQ_{\bn}} J(\bpsi)_{\bx}
\]
because $F \in J(\bpsi)_{\bn}$ boils down to certain vanishing conditions on the derivatives of $F$ at all $\bx \in \CQ_{\bn}$, which are precisely the same conditions that determine $F \in J(\bpsi)_{\bx}$. As such, the content of Theorem~\ref{thm:eigenspace} is that for all $\bx \in \CQ_{\bn}$, the natural inclusion $J(\bpsi)_{\bn} \subseteq J(\bpsi)_{\bx}$ induces the projection onto the generalized eigenspace
\begin{equation}
\label{eqn:projection}
L(\bpsi)_{\bn} \twoheadrightarrow L(\bpsi)_{\bx}
\end{equation}
To obtain a splitting of this projection, i.e. the inclusion
\begin{equation}
\label{eqn:inclusion}
L(\bpsi)_{\bx} \hookrightarrow L(\bpsi)_{\bn}
\end{equation}
we consider the image of the operator of multiplication on $L(\bpsi)_{\bn}$ by a certain symmetric Laurent polynomial whose sufficiently high order jet is $1$ at $\bx$ and $0$ at all other points of $\CQ_{\bn}$ at which the residue \eqref{eqn:j x} may be non-zero (to see that there are only finitely many such points, note that one can only obtain a non-zero residue if $x_1$ is a pole of $\psi_{i_1}$, $x_2$ is a pole of $\psi_{i_2}$ or equal to $x_1q^{-d_{i_1i_2}}$ etc). With this in mind, we obtain a non-degenerate symmetric pairing 
\begin{equation}
\label{eqn:pairing x}
L(\bpsi)_{\bx} \otimes L(\bpsi)_{\bx} \xrightarrow{( \cdot,\cdot )_{\bx}} \BC 
\end{equation}
by restricting \eqref{eqn:pairing n formula} to those residues in $\CQ_{\bn}$ obtained as permutations of $\bx$:
\begin{equation}
\label{eqn:pairing x formula}
(F,F')_{\bx} = \gamma_{\bn} \mathop{\sum_{(x_1,\dots,x_n)}}_{\text{ordering of }\bx} \underset{z_n = x_n}{\text{Res}} \dots \underset{z_1 = x_1}{\text{Res}} \frac {F (z_1,\dots,z_n)z_1^{d_1}\dots z_n^{d_n}}{\prod_{1\leq a < b \leq n} \zeta_{i_bi_a} \left(\frac {z_b}{z_a} \right)} \prod_{a=1}^n \psi_{i_a}(z_a)
\end{equation}	
for any $F'$ of the form \eqref{eqn:span}. Every ordering $(x_1,\dots,x_n)$ appears exactly once in the sum in the right-hand side of \eqref{eqn:pairing x formula}, even if some of the coordinates $x_a$ repeat.

\medskip 

\begin{proposition}
\label{prop:pairing split} 

Consider any $\bpsi \in \mathscr{P}^I$ and $\bx,\bx' \in \CQ_{\bn}$. We have
\begin{equation}
\label{eqn:split orthogonally}
(F,F')_{\bn} = \begin{cases} (F,F')_{\bx} &\text{if }\bx = \bx' \\ 0 &\text{otherwise} \end{cases} 
\end{equation}
for all $F \in L(\bpsi)_{\bx}$, $F' \in L(\bpsi)_{\bx'}$.

\end{proposition}

\medskip 

\begin{proof} Recall from \eqref{eqn:inclusion} that any $F \in L(\bpsi)_{\bx}$ (respectively $F' \in L(\bpsi)_{\bx'}$)  is a multiple of a Laurent polynomial $G$ (respectively $G'$) which vanishes to arbitrarily high order at any $\bx'' \neq \bx$ (respectively $\bx'' \neq \bx'$). With these choices, we may write
\[
F' = \text{linear combination of } \text{Sym }\left[ z_1^{d_1} \dots z_n^{d_n} G'(z_1,\dots,z_n) \prod_{1\leq a < b \leq n} \zeta_{i_ai_b} \left( \frac {z_a}{z_b} \right) \right] 
\]
Plugging the formula above into \eqref{eqn:pairing n formula}, we conclude that
\begin{multline*}
(F,F')_{\bn} = \text{linear combination of }  \int_{z_1} \dots \int_{z_n} \\ \frac {F(z_1,\dots,z_n)G'(z_1,\dots,z_n)z_1^{d_1}\dots z_n^{d_n}}{\prod_{1\leq a < b \leq n} \zeta_{i_bi_a} \left(\frac {z_b}{z_a} \right)} \prod_{a=1}^n \psi_{i_a}(z_a)
\end{multline*}
By the choice of $G'$, the only residue which survives in the integral above is at $z_1=x_1,\dots,z_n=x_n$, where $(x_1,\dots,x_n)$ is an ordering of $\bx'$. However, because $G|F$ the corresponding residue vanishes if $\bx \neq \bx'$, hence we conclude the second option of \eqref{eqn:split orthogonally}. If $\bx = \bx'$, then the corresponding residue is precisely \eqref{eqn:pairing x formula}, hence we obtain the first option of \eqref{eqn:split orthogonally}. \end{proof}

\medskip 

\subsection{The filtration by order of vanishing}
\label{sub:filtration}

Fix $\bx \in \CQ_{\bn}$. Condition \eqref{eqn:j x} is equivalent to a finite collection of differential operators applied to $F$ vanishing at the point $\bx$. As such, we will often find it useful to consider the filtration by order of vanishing at $\bx$:
\begin{equation}
\label{eqn:filtration shuffle}
\CS_{-\bn} = \CS_{-\bn}^{\geq 0} \supseteq \CS_{-\bn}^{\geq 1} \supseteq \CS_{-\bn}^{\geq 2} \supseteq \dots 
\end{equation}
where we let $\fm_{\bx} = (z_1-x_1,\dots,z_n-x_n)$ and define for all $d \geq 0$
\[
\CS_{-\bn}^{\geq d} = \CS_{-\bn} \cap \fm_{\bx}^d
\]
(above, we consider compatible orderings $z_b$ and $x_b$ of the variables $z_{ia}$ and the coefficients $x_{ia}$ of $\bx$, respectively). The intersection in the formula above is calculated in the ring of not-necessarily-color-symmetric Laurent polynomials in $z_1,\dots,z_n$. By taking images under the map $\CS_{-\bn} \twoheadrightarrow L(\bpsi)_{\bx}$, we obtain a filtration
\begin{equation}
\label{eqn:filtration simple}
L(\bpsi)_{\bx} = L(\bpsi)^{\geq 0}_{\bx} \supseteq L(\bpsi)^{\geq 1}_{\bx} \supseteq L(\bpsi)^{\geq 2}_{\bx} \supseteq \dots \supseteq 0
\end{equation}
which eventually becomes $0$, due to the obvious fact that $\CS_{-\bn}^{\geq d} \subseteq J(\bpsi)_{\bx}$ if $d$ is large enough (in other words, any symmetric Laurent polynomial which vanishes to high enough order at $\bx$ satisfies condition \eqref{eqn:j x} automatically). We will write
\begin{equation}
\label{eqn:associated graded}
L(\bpsi)_{\bx}^d = L(\bpsi)_{\bx}^{\geq d} \Big/ L(\bpsi)_{\bx}^{\geq d+1}
\end{equation}
and extend this notation to negative $d$ by setting $L(\bpsi)^{\geq 0}_{\bx} = L(\bpsi)^{\geq d}_{\bx}$ if $d < 0$.

\medskip

\begin{theorem}
\label{thm:pairing}

For any $\bpsi \in \mathscr{P}^I$ and $\bx \in \CQ_{\bn}$, consider the integer
\begin{equation}
\label{eqn:tau}
\tau(\bpsi)_{\bx} = \sum_{(i,a) \neq (i',a')} \Big(\delta_{x_{ia}q^{d_{ii'}}}^{x_{i'a'}} - \delta_i^{i'} \delta_{x_{ia}}^{x_{i'a'}} \Big) - \sum_{(i,a)} \Big( \emph{ord}_{x_{ia}}(\psi_i) + 1\Big) 
\end{equation}
The first sum runs over all ordered pairs of distinct occurrences, while in the second sum the symbols ``\emph{ord}" are defined by
\begin{equation}
\label{eqn:order}
\psi_i(z) = (z-c)^{\emph{ord}_c(\psi_i)} \Big(\text{regular, non-vanishing at }c\Big)
\end{equation}
for all $i \in I, c \in \BC^*$. Then we have
\begin{equation}
\label{eqn:pairing}
\dim_{\BC} (  L(\bpsi)_{\bx}^d ) = \dim_{\BC} (  L(\bpsi)_{\bx}^{\tau(\bpsi)_{\bx}-d} )
\end{equation} 
for all $d \geq 0$.
	
\end{theorem}

\medskip

\noindent Theorem~\ref{thm:pairing} holds for all $\bpsi \in \mathscr{P}^I$, not just the ones of the form \eqref{eqn:finite-dimensional} that correspond to finite-dimensional modules $L(\bpsi)$. We will prove Theorem~\ref{thm:pairing} in Section~\ref{sec:1}, and presently note that it implies that the expression (recall that $\CQ = \sqcup_{\bn \in \nn} \CQ_{\bn}$)
\[
\chi_{q,t}^{\text{shuf}}(L(\bpsi)) = [\bpsi] \sum_{d \geq 0} \sum_{\bx \in \CQ} \dim_{\BC} \left( L(\bpsi)^{d}_{\bx} \right) t^{\tau(\bpsi)_{\bx}-2d} \prod_{i \in I} A_{i,x_{i1}}^{-1} \dots A_{i,x_{in_i}}^{-1}
\]
is invariant with respect to $t \leftrightarrow t^{-1}$. Therefore, $\chi_{q,t}^{\text{shuf}}(L(\bpsi))$ satisfies Axiom $1$.

\bigskip 

\section{The case of $\fg = \fsl_2$}
\label{sec:sl 2}

\medskip 

\subsection{Intervals}
\label{sub:intervals}

We will calculate all the quantities from Section~\ref{sec:algebra} very explicitly for $\fg = \fsl_2$. In this particular case, a construction related to \eqref{eqn:filtration simple intro}, \eqref{eqn:filtration standard intro} can be found in \cite{YZ}, using Nakajima quiver varieties. Because the set $I$ has a single element, we will suppress the index $i \in I$ from all our notation. Moreover, all boldface symbols that have so far denoted $I$-tuples (e.g. $\bpsi$, $\bn$, $\bx$) will be written without boldface (e.g. $\psi$, $n$, $x$). The fundamental loop weights will therefore be denoted by 
\[
Y_c = \frac {yq-c}{y-qc} 
\]
and the simple loop weights by
\[
A_c =  \frac {yq^2-c}{y-q^2c} 
\]
for any $c \in \BC^*$. We fix a highest loop weight of the form
\begin{equation}
\label{eqn:sl 2 finite dim}
\psi = \prod_{k \in \BZ} Y_{q^{2k-1}}^{w_k}
\end{equation}
which is therefore represented by the rational function
\[
\psi(y) = \prod_{k \in \BZ} \left(\frac {yq^{1-k}-q^{k-1}}{yq^{-k}-q^{k}} \right)^{w_k}
\]
We restrict the zeroes and poles of loop weights to even powers of $q$ because there is no interaction between different equivalence classes in $\BC^*/q^{2\BZ}$ when discussing the representation theory of $\uu$. Following \cite{CP}, any $\psi$ as in \eqref{eqn:sl 2 finite dim} can be written uniquely up to permutation as a product 
\begin{equation}
\label{eqn:loop weight sl2}
\psi = \psi_{[\alpha_1,\beta_1]} \dots \psi_{[\alpha_N,\beta_N]}
\end{equation}
where we write
\begin{equation}
\label{eqn:chain}
\psi_{[\alpha,\beta]} =  Y_{q^{2\alpha-1}} Y_{q^{2\alpha+1}} \dots Y_{q^{2\beta-3}} Y_{q^{2\beta-1}} \quad \left(\text{so } \psi_{[\alpha,\beta]}(y) = \frac {yq^{1-\alpha}-q^{\alpha-1}}{yq^{-\beta}-q^{\beta}} \right)
\end{equation}
and the intervals $\{\alpha_i,\dots,\beta_i\}$ and $\{\alpha_j,\dots,\beta_j\}$ in \eqref{eqn:loop weight sl2} are in general position for all $i \neq j$ (i.e. the intervals are either contained in one another, or are disjoint and their union is not an interval). Indeed, one simply lets $\alpha_1$ be minimal such that the monomial $Y_{q^{2\alpha_1-1}}$ appears in $\psi$, and then chooses $\beta_1$ maximal such that $\psi_{[\alpha_1,\beta_1]}$ divides $\psi$; then one repeats this algorithm for $\psi/\psi_{[\alpha_1,\beta_1]}$ etc. The relevance of the decomposition \eqref{eqn:loop weight sl2} is that there exists an isomorphism of $\uu$-modules
\[
L(\psi) = L(\psi_{[\alpha_1,\beta_1]}) \otimes \dots \otimes L(\psi_{[\alpha_N,\beta_N]})
\]
The modules $L(\psi_{[\alpha,\beta]})$ which appear in the right-hand side formula above are called \emph{Kirillov-Reshetikhin (KR) modules}, and they are the building blocks of the representation theory of $\uu$. In particular, one obtains an equality of $q$-characters
\begin{equation}
\label{eqn:q char rank 1}
\chi_q(L(\psi)) = \chi_q(L(\psi_{[\alpha_1,\beta_1]})) \dots \chi_q(L(\psi_{[\alpha_N,\beta_N]}))
\end{equation}
Since the $q$-character of a KR module is given by the particularly simple formula
\begin{equation}
\label{eqn:q char rank 1 explicit}
\chi_q \left(L(\psi_{[\alpha,\beta]}) \right) = \psi_{[\alpha,\beta]} \left( 1 + A_{q^{2\beta}}^{-1} + A_{q^{2\beta-2}}^{-1} A_{q^{2\beta}}^{-1} + \dots + A_{q^{2\alpha}}^{-1} \dots A_{q^{2\beta}}^{-1} \right)
\end{equation}
this gives an explicit way to compute the $q$-characters of all simple $\uu$-modules

\medskip

\subsection{Shuffle algebras}
\label{sub:shuffle rank 1}

We now consider the shuffle algebra \eqref{eqn:big} associated to $\fg = \fsl_2$. In the case at hand, the wheel conditions \eqref{eqn:wheel} are vacuous, so we have
\[
\CS^- = \CV^- = \bigoplus_{n = 0}^{\infty} \BC[z_1^{\pm 1},\dots,z_n^{\pm 1}]^\sym
\]
For all $n \geq 0$, the set $J(\psi)_n$ from Definition~\ref{def:simple} is defined to consist of all symmetric Laurent polynomials $F(z_1,\dots,z_n)$ such that
\begin{equation}
\label{eqn:j n sl2}
\int_{z_1} \dots \int_{z_n} \frac {F (z_1,\dots,z_n)z_1^{d_1}\dots z_n^{d_n}}{\prod_{1\leq a < b \leq n} \frac {z_b-z_aq^{-2}}{z_b-z_a}} \prod_{a=1}^n \psi(z_a) = 0
\end{equation}
for all $d_1,\dots,d_n \in \BZ$. Clearly, we have
\[
J(\psi)_n = \bigcap_{x \in \CQ_n} J(\psi)_x
\]
where $\CQ_n$ denotes the set of unordered $n$-tuples $x = (x_1,\dots,x_n) \subset q^{2\BZ}$, and $J(\psi)_x$ denotes the set of symmetric Laurent polynomials $F(z_1,\dots,z_n)$ such that 
\begin{equation}
\label{eqn:j x sl2}
\underset{z_n = x_n}{\text{Res}} \dots \underset{z_1 = x_1}{\text{Res}} \frac {F (z_1,\dots,z_n)z_1^{d_1}\dots z_n^{d_n}}{\prod_{1\leq a < b \leq n} \frac {z_b-z_aq^{-2}}{z_b-z_a}} \prod_{a=1}^n \psi(z_a) = 0
\end{equation}
for all orderings $x_1,\dots,x_n$ of the coordinates of $x$, and all $d_1,\dots,d_n \in \BZ$. 

\medskip 

\subsection{The $q,t$-characters}
\label{sub:q,t sl2}

The contents of this Subsection follow \cite{H,Na 2}. Let $\CM$ denote the set of all Laurent monomials in the symbols $\{Y_{q^{2k-1}}\}_{k \in \BZ}$, and consider any function
\[
\Gamma : \CM \times \CM \rightarrow \BZ 
\]
which is anti-symmetric, satisfies
\[
\Gamma \left(Y_{q^{2k-1}}, A_{q^{2\ell}}^{-1} \right) = \delta_k^{\ell+1} - \delta_k^\ell 
\]
for all $k,\ell \in \BZ$, and is additive with respect to multiplication of monomials. Additivity yields
\[
\Gamma \left(A_{q^{2k}}^{-1}, A_{q^{2\ell}}^{-1}\right) = - \Gamma \left(Y_{q^{2k-1}}, A_{q^{2\ell}}^{-1} \right) - \Gamma \left(Y_{q^{2k+1}}, A_{q^{2\ell}}^{-1} \right) = \delta_{k}^{\ell-1} - \delta_{k}^{\ell+1}
\]
The particular value of $\Gamma(Y_{q^{2k-1}},Y_{q^{2\ell-1}})$ will not be important to us, as long as the formulas required above are satisfied. With this notation in mind, we define $t$-deformed multiplication
\begin{equation}
\label{eqn:star sl2}
m *_t m' = t^{\Gamma(m,m')} mm'
\end{equation}
for all $m,m' \in \CM$. It was shown in \cite{H, Na 2} that the $q,t$-character of the simple module $\uu \curvearrowright L(\psi)$ is
\begin{equation}
\label{eqn:q,t-character sl 2}
\chi_{q,t}(L(\psi)) = t^{-\sum_{1 \leq i < j \leq N} \Gamma(\psi_{[\alpha_i,\beta_i]}, \psi_{[\alpha_j,\beta_j]})}
\end{equation} 
\[ 
\left(\psi_{[\alpha_1,\beta_1]} \sum_{\gamma_1 = \alpha_1}^{\beta_1+1} A_{q^{2\gamma_1}}^{-1} \dots A_{q^{2\beta_1}}^{-1} \right) *_t \dots *_t \left(\psi_{[\alpha_N,\beta_N]} \sum_{\gamma_N = \alpha_N}^{\beta_N+1} A_{q^{2\gamma_N}}^{-1} \dots A_{q^{2\beta_N}}^{-1} \right)
\]
for any decomposition into intervals \eqref{eqn:loop weight sl2}. The power of $t$ on the first line is placed there to counterbalance the power of $t$ of the leading term of the second line.

\medskip 

\subsection{Quiver Grassmannians}
\label{sub:quiver grassmannian}

The constructions in the present Subsection closely follow \cite{HL}. Let us consider the infinite quiver with vertices indexed by $k \in \BZ$, and an arrow $k \rightarrow k+1$ for all $k$. We will only consider \emph{dimension vectors}
\[
w = (\dots, w_{-1},w_0,w_1,\dots) \in \BN^{\BZ}
\]
such that all but finitely many of the $w_k$'s are $0$. A $w$-dimensional quiver representation therefore consists of vector spaces $W_k$ of dimension $w_k$ for all $k \in \BZ$, and linear maps $W_k \rightarrow W_{k+1}$ for all $k$. Because all but finitely many of the $w_k$'s are zero, any representation of our infinite quiver is in fact simply a representation of a finite linear quiver, and thus the usual results on finite type quiver representations apply. To any interval $\{\alpha,\alpha+1,\dots,\beta-1,\beta\}$ we associate the dimension vector
\begin{equation}
\label{eqn:w chain}
r_{[\alpha,\beta]} = (\dots,0,1,1,\dots,1,0,\dots)
\end{equation}
with the $1$'s on positions $\alpha$ through $\beta$. We make the convention that $r_{[\beta+1,\beta]} = 0$. We consider the quiver representation with the dimension vector above
\begin{equation}
\label{eqn:W chain}
R_{[\alpha,\beta]} = \Big( \cdots \rightarrow 0 \rightarrow \BC \xrightarrow{\text{Id}} \BC \xrightarrow{\text{Id}} \cdots \xrightarrow{\text{Id}} \BC \rightarrow 0 \rightarrow \cdots \Big)
\end{equation}
This representation is indecomposable and rigid.  Set $R_{[\beta+1,\beta]} = 0$. As explained in Subsection~\ref{sub:intervals}, we can uniquely decompose any dimension vector $w$ as
\begin{equation}
\label{eqn:w sum}
w = r_{[\alpha_1,\beta_1]} + \dots + r_{[\alpha_N,\beta_N]}
\end{equation}
with the intervals being pairwise in general position. We let
\begin{equation}
\label{eqn:W sum}
W = R_{[\alpha_1,\beta_1]} \oplus \dots \oplus R_{[\alpha_N,\beta_N]}
\end{equation}
and think of it as a quiver representation, i.e. with the quiver arrows $W_k \rightarrow W_{k+1}$ inherited via direct sums from those of \eqref{eqn:W chain}. Consider the bilinear form
\[
\langle v',v''\rangle = \sum_{k \in \BZ} v'_k(v''_k - v''_{k+1})
\]
for all $v',v'' \in \BN^{\BZ}$ with almost all entries equal to $0$, and note the elementary identity
\begin{equation}
\label{eqn:elementary}
\Big \langle r_{[\gamma',\beta']} , r_{[\alpha'',\gamma''-1]} \Big \rangle = \delta_{\alpha'' \leq \gamma' \leq \gamma''-1 \leq \beta'} - \delta_{\gamma' + 1 \leq \alpha'' \leq \beta'+1 \leq \gamma''-1} 
\end{equation}
for all $\alpha'' \leq \gamma''$ and $\gamma' \leq \beta'$ (the value of \eqref{eqn:elementary} is $0$ if $\gamma' = \beta'+1$ or $\alpha'' = \gamma''$).

\medskip

\begin{definition}
\label{def:grassmannian}

For any dimension vector $v \leq w$ (by which we mean that $v_k \leq w_k$ for all $k \in \BZ$), define the quiver Grassmannian
\begin{equation}
\label{eqn:grassmannian}
\emph{Gr}(v,W)
\end{equation}
as the moduli space parameterizing linear subspaces $V_k \subseteq W_k$ for all $k \in \BZ$, such that the quiver arrow $W_k \rightarrow W_{k+1}$ takes $V_k$ into $V_{k+1}$, for all $k \in \BZ$.

\end{definition}

\medskip 

\noindent For example, the quiver Grassmannians of $W = R_{[\alpha,\beta]}$ for the dimension vector $v = r_{[\gamma,\beta]}$ (for an arbitrary $\gamma \in \{\alpha,\dots,\beta+1\}$) consist of the single point
\[
R_{[\gamma,\beta]} = \Big( \cdots \rightarrow 0 \rightarrow \BC \xrightarrow{\text{Id}} \BC \xrightarrow{\text{Id}} \cdots \xrightarrow{\text{Id}} \BC \rightarrow 0 \rightarrow \cdots \Big)
\]
with the $\BC$'s situated on positions $\gamma,\dots,\beta$. The quiver Grassmannians of $W = R_{[\alpha,\beta]}$ corresponding to any other dimension vector $v$ are empty.

\medskip 

\begin{proposition}
\label{prop:grassmannian}

When nonempty, the quiver Grassmannian \eqref{eqn:grassmannian} is a smooth projective variety of dimension
\begin{equation}
\label{eqn:dim}
\dim \emph{Gr}(v,W) = \langle v,w-v\rangle
\end{equation}

\end{proposition}

\medskip 

\begin{proof} We will prove the required statements by induction, with the key fact being the following recursive description of quiver Grassmannians. Let $\ell$ be the smallest integer such that $w_\ell \neq 0$, and let $v',W'$ be the result of replacing the $\ell$-th entry of $v,W$ by $0$, respectively. We have the closed embedding
\begin{equation}
\label{eqn:lci}
\text{Gr}(v,W) \stackrel{\iota}\hookrightarrow \text{Gr}(v',W') \times \text{Gr}(v_{\ell}, W_{\ell})
\end{equation}
(where the right-most factor denotes the usual Grassmannian of $v_{\ell}$-dimensional subspaces of the vector space $W_{\ell}$) which is cut out by the composition
\[
V_{\ell} \hookrightarrow W_{\ell} \rightarrow W_{\ell+1} \twoheadrightarrow W_{\ell+1}/V_{\ell+1}
\]
If we let $\CV_{\ell}$ and $\CV_{\ell+1}$ denote the obvious universal sheaves on the two Grassmannians in the codomain of \eqref{eqn:lci}, then $\iota$ is cut out by a section of the vector bundle 
\begin{equation}
\label{eqn:bundle}
\left(W_{\ell+1}/\CV_{\ell+1}\right) \otimes \CV^\vee_{\ell}
\end{equation}
Thus, we obtain the inequality
\[
\dim \text{Gr}(v,W) \geq \dim \text{Gr}(v',W') + v_{\ell}(w_{\ell}-v_{\ell} - w_{\ell+1}+v_{\ell+1})
\]
To obtain the opposite inequality (and the claimed smoothness), we will show that the tangent spaces to $\text{Gr}(v,W)$ are all of dimension \eqref{eqn:dim}, cf. \cite{CR}. To this end, fix a point $V = (\dots \rightarrow V_k \rightarrow V_{k+1}\rightarrow \cdots)$ of the Grassmannian, and note that the tangent space can be explicitly realized as the set of linear maps $\{\ph_k\}_{k \in \BZ}$ which make the following diagram commute
\begin{equation}
\label{eqn:tangent}
\text{Tan}_V(\text{Gr}(v,W)) = \left\{ \begin{tikzcd} \cdots \arrow[r] & V_k \arrow[d,"\ph_k"] \arrow[r] & V_{k+1}  \arrow[d,"\ph_{k+1}"] \arrow[r] & \cdots \\ \cdots \arrow[r] & W_k/V_k \arrow[r] & W_{k+1}/V_{k+1}\arrow[r] & \cdots \end{tikzcd} \right\} 
\end{equation}
We endow $\text{Gr}(v,W)$ with the induced action of the torus $T = (\BC^*)^N$ which scales the direct summands of \eqref{eqn:W sum} independently. Since the dimension of tangent spaces to a projective variety is maximal at a torus fixed point (by upper semicontinuity), it suffices to evaluate \eqref{eqn:tangent} for a $T$-fixed point $V$, and to show that its dimension is $\langle v,w-v\rangle$. However, such $V$ are all of the form
\begin{equation}
\label{eqn:fixed point}
V = R_{[\gamma_1,\beta_1]} \oplus \dots \oplus R_{[\gamma_N,\beta_N]}
\end{equation}
for various collections of $\gamma_i \in \{\alpha_i,\dots,\beta_i+1\}$. For such a $V$, the data in the right-hand side of \eqref{eqn:tangent} amounts to a collection of maps of quiver representations
\[
R_{[\gamma_i,\beta_i]} \longrightarrow R_{[\alpha_j,\beta_j]}/R_{[\gamma_j,\beta_j]} \cong R_{[\alpha_j;\gamma_j-1]}
\]
for all $i,j \in \{1,\dots,N\}$. For any pair $(i,j)$, there is a $1$-dimensional set of such quiver representations if $\alpha_j \leq \gamma_i \leq \gamma_j -1 \leq \beta_i$ and $0$-dimensional otherwise. We conclude that the dimension of the tangent space \eqref{eqn:tangent} for $V$ of the form \eqref{eqn:fixed point} is 
\[
\sum_{i,j=1}^N \delta_{\alpha_j \leq \gamma_i \leq \gamma_j -1 \leq \beta_i} = \sum_{i,j=1}^N \left(\delta_{\alpha_j \leq \gamma_i \leq \gamma_j -1 \leq \beta_i} - \delta_{\gamma_i +1 \leq \alpha_j \leq \beta_i+1 \leq \gamma_j-1} \right) 
\]
The equality is due to the fact that the second $\delta$ is always $0$, due to the fact that the chains $[\alpha_i,\beta_i]$ and $[\alpha_j,\beta_j]$ are in general position. On the other hand, formula \eqref{eqn:elementary} implies that the right-hand side of the expression above is precisely equal to
\[
\sum_{i,j = 1}^N \langle r_{[\gamma_i,\beta_i]}, r_{[\alpha_j,\gamma_j-1]} \rangle 
\]
Since $w = \sum_{i=1}^N r_{[\alpha_i,\beta_i]}$ and $v = \sum_{i=1}^N r_{[\gamma_i,\beta_i]}$, the expression above is equal to the right-hand side of \eqref{eqn:dim} due to the bilinearity of $\langle \cdot, \cdot \rangle$. \end{proof}

\medskip

\subsection{Cohomology of quiver Grassmannians}
\label{sub:cohomology}

Consider the obvious universal vector bundles $\{\CV_k\}_{k \in \BZ}$ on $\text{Gr}(v,W)$, and express their Chern polynomials as
\[
\sum_{d=0}^{\text{rank }\CV_k} t^{\text{rank }\CV_k - d} c_{d}(\CV^\vee_k) (-1)^d = (t - u_{k1})\dots(t - u_{kv_k}) 
\]
where $u_{k1},\dots,u_{kv_k}$ denote Chern roots of $\CV_k^\vee$. We have a ring homomorphism
\begin{equation}
\label{eqn:surjective}
\BC[u_{k1},\dots,u_{kv_k}]_{k \in \BZ}^{\sym} \rightarrow H^*\left(\text{Gr}(v,W) \right)
\end{equation} 
where the superscript ``sym" refers to polynomials which are symmetric in $u_{k1}$, $\dots$, $u_{kv_k}$ for each $k \in \BZ$ independently. 

\medskip 

\begin{lemma}
\label{lem:surjective}

\eqref{eqn:surjective} is surjective, hence $\emph{Gr}(v,W)$ has no odd cohomology.

\end{lemma}

\medskip

\begin{proof} The surjectivity of \eqref{eqn:surjective} is often referred to as $\text{Gr}(v,W)$ being generated by universal classes $G$, as $G(u_{k1},\dots,u_{kv_k})_{k \in \BZ}$ runs over all symmetric polynomials. To prove this, it suffices to express the class of the diagonal in $\text{Gr}(v,W) \times \text{Gr}(v,W)$ in terms of universal classes. To see this, consider the homomorphism
\[
\upsilon : \bigoplus_{k \in \BZ} \text{Hom}(\CV_k, W_k/\CV_k') \rightarrow \bigoplus_{k \in \BZ}  \text{Hom}(\CV_k, W_{k+1}/\CV_{k+1}'),
\]
given by 
\[
f \leadsto f \circ (\text{quiver maps in }V) - (\text{quiver maps in }W/V') \circ f
\]
where $\CV_k$ and $\CV'_k$ denote the universal vector bundles on the two copies of $\text{Gr}(v,W)$. A straightforward $\text{Ext}^1$ computation shows that $\upsilon$ is fiberwise surjective, and so its kernel is a vector bundle of rank precisely $\langle v, w-v\rangle$. The composition
\[
\CV_k \hookrightarrow W_k \twoheadrightarrow W_k / \CV_k'
\]
induces a section of $\text{Ker }\upsilon$ which precisely cuts out the diagonal, and therefore the class of the diagonal can be expressed in terms of the Chern classes of the universal bundles $\CV_k, \CV'_k$. \end{proof}

\medskip 

\noindent Since $H^*\left(\text{Gr}(v,W) \right)$ is finite-dimensional, there are many linear relations between universal classes $G$, as $G(u_{k1},\dots,u_{kv_k})_{k \in \BZ}$ runs over all symmetric polynomials. An effective way to determine when a class is $0$ is by using the equivalence
\[
\Big( G = 0 \text{ in }H^*(\text{Gr}(v,W)) \Big) \quad \Leftrightarrow \quad \int_{H^*(\text{Gr}(v,W))} GH = 0
\]
for all symmetric polynomials $H(u_{k1},\dots,u_{kv_k})_{k \in \BZ}$. 

\medskip 

\begin{proposition}
\label{prop:integral grassmannian}

For any symmetric polynomial $H(u_{k1},\dots,u_{kv_k})_{k \in \BZ}$, we have
\begin{multline}
\label{eqn:integral grassmannian}
\int_{H^*(\emph{Gr}(v,W))} H \ = \ \stackrel{\downarrow}{\emph{Res}} H(u_{k 1},\dots,u_{k v_{k}})_{k \in \BZ} \\ \prod_{k \in \BZ} \frac {\prod_{1 \leq a \neq b \leq v_k}(u_{k a} - u_{k b})}{v_k!\prod_{a=1}^{v_{k}} u_{k a}^{w_k-w_{k+1}} \prod_{a=1}^{v_{k}}  \prod_{b=1}^{v_{k+1}} (u_{k a} - u_{k+1,b})}
\end{multline}
where the symbol $\stackrel{\downarrow}{\emph{Res}}$ is defined as the iterated residue
\[
\stackrel{\downarrow}{\emph{Res}}  \ = \ \cdots \underset{u_{k1}=0}{\emph{Res}} \cdots \underset{u_{kv_k}=0}{\emph{Res}} \ \underset{u_{k+1,1}=0}{\emph{Res}} \cdots \underset{u_{k+1,v_{k+1}}=0}{\emph{Res}} \cdots
\]
	
\end{proposition}

\medskip 

\begin{proof} As we saw in the proof of Proposition~\ref{prop:grassmannian} (we will reuse the notation $\ell$ and $v'$ therein), the map that forgets the $\ell$-th vector space in a quiver representation factors as
\[
\text{Gr}(v,W) \stackrel{\iota}\hookrightarrow \text{Gr}(v',W') \times \text{Gr}(v_{\ell},W_{\ell}) \xrightarrow{\pi} \text{Gr}(v',W')
\]
Because the map $\iota$ is a regular embedding cut out by a section of the vector bundle \eqref{eqn:bundle}, we have
\[
\iota_*(1) = \prod_{a=1}^{v_{\ell}} \frac {u_{\ell a}^{w_{\ell+1}}}{\prod_{b=1}^{v_{\ell+1}} (u_{\ell a} - u_{\ell+1,b})}
\]
with the right-hand side expanded in non-negative powers of $\frac {u_{\ell+1,b}}{u_{\ell a}}$. On the other hand, for the usual Grassmannian $\text{Gr}(v_{\ell},W_{\ell})$ and any polynomial $H$ in the Chern roots $u_{\ell 1},\dots,u_{\ell v_{\ell}}$ of $\CV^\vee_{\ell}$, we have the well-known formula
\[
\int_{\text{Gr}(v_{\ell},W_{\ell})} H = \underset{u_{\ell 1} = 0}{\text{Res}} \dots \underset{u_{\ell v_\ell} = 0}{\text{Res}} \left( H(u_{\ell 1},\dots,u_{\ell v_{\ell}}) \frac {\prod_{1 \leq a \neq b \leq v_\ell}(u_{\ell a} - u_{\ell b})}{v_\ell!\prod_{a=1}^{v_{\ell}} u_{\ell a}^{w_\ell}} \right)
\]
Combining the two formulas above, we conclude that $(\pi \circ \iota)_*(H)$ equals
\[
\underset{u_{\ell 1} = 0}{\text{Res}} \dots \underset{u_{\ell v_\ell} = 0}{\text{Res}} \left( H(u_{\ell 1},\dots,u_{\ell v_{\ell}}) \frac {\prod_{1 \leq a \neq b \leq v_\ell}(u_{\ell a} - u_{\ell b})}{v_\ell!\prod_{a=1}^{v_{\ell}} u_{\ell a}^{w_\ell-w_{\ell+1}} \prod_{a=1}^{v_{\ell}}  \prod_{b=1}^{v_{\ell+1}} (u_{\ell a} - u_{\ell+1,b})} \right)
\]
Iterating this equality, first for $\ell$, then for $\ell+1$, etc yields \eqref{eqn:integral grassmannian}. \end{proof}

\medskip 

\noindent As a consequence of Proposition~\ref{prop:integral grassmannian}, we obtain an isomorphism of graded rings
\begin{equation}
\label{eqn:iso graded rings}
H^*(\text{Gr}(v,W)) \cong \BC[u_{k1},\dots,u_{kv_k}]^{\sym}_{k \in \BZ} \Big/ \CI_v
\end{equation}
where $\CI_v$ denotes the set of symmetric polynomials $G(u_{k1},\dots,u_{kv_k})_{k \in \BZ}$ such that
\begin{multline}
\label{eqn:ai}
\stackrel{\downarrow}{\text{Res}} \ G(u_{k 1},\dots,u_{k v_{k}})_{k \in \BZ} H(u_{k 1},\dots,u_{k v_{k}})_{k \in \BZ} \\ \prod_{k \in \BZ} \frac {\prod_{1 \leq a \neq b \leq v_k}(u_{k a} - u_{k b})}{\prod_{a=1}^{v_{k}} u_{ka}^{w_k-w_{k+1}} \prod_{a=1}^{v_{k}}  \prod_{b=1}^{v_{k+1}} (u_{ka} - u_{k+1,b})} = 0
\end{multline}
By letting $H$ run over the symmetrizations of monomials of the form $\prod_{k \in \BZ} \prod_{a=1}^{v_k} u_{ka}^{d_{ka}}$, we conclude that $\CI_v$ is the set of all symmetric polynomials $G$ such that 
\begin{equation}
\label{eqn:bi}
\stackrel{\downarrow}{\text{Res}}  G(u_{k 1},\dots,u_{k v_{k}})_{k \in \BZ} \prod_{k \in \BZ} \frac {\prod_{a=1}^{v_k} u_{ka}^{d_{ka}-w_k+w_{k+1}} \prod_{1 \leq a \neq b \leq v_k}(u_{k a} - u_{k b})}{\prod_{a=1}^{v_{k}}  \prod_{b=1}^{v_{k+1}} (u_{k a} - u_{k+1,b})} = 0
\end{equation}
for all $\{d_{ka} \geq 0\}_{k \in \BZ, a \in \{1,\dots,v_k\}}$. The equivalence between \eqref{eqn:ai} and \eqref{eqn:bi} is due to the fact that the rational function in \eqref{eqn:bi} has no poles of the form $u_{ka}-u_{kb}$, and so the residues corresponding to $u_{k1},\dots,u_{kv_k}$ can be permuted arbitrarily. Therefore, the residue of the rational function in \eqref{eqn:bi} is equal to (a constant times) the residue of the symmetrization of said rational function. Moreover, condition \eqref{eqn:bi} is equivalent to the a priori stronger condition 
\begin{equation}
\label{eqn:ci}
\stackrel{\downarrow}{\text{Res}} G(u_{k 1},\dots,u_{k v_{k}})_{k \in \BZ}\\ \prod_{k \in \BZ} \frac {\prod_{a=1}^{v_k} u_{ka}^{d_{ka}-w_k+w_{k+1}} \prod_{1 \leq a < b \leq v_k}(u_{k a} - u_{k b})}{\prod_{a=1}^{v_{k}}  \prod_{b=1}^{v_{k+1}} (u_{k a} - u_{k+1,b})} = 0
\end{equation}
for all $d_{ka} \geq 0$, because the residue above only depends on the symmetrization of 
\[
\prod_{a=1}^{v_k} u_{ka}^{d_{ka}} \prod_{a<b} (u_{ka}-u_{kb})
\]
and any symmetric expression which is a multiple of $\prod_{a < b} (u_{ka}-u_{kb})$ must actually be a multiple of $\prod_{a\neq b} (u_{ka}-u_{kb})$. In the following result, we recall that the cohomology of quiver Grassmannians is all even (Lemma~\ref{lem:surjective}).

\medskip

\begin{proposition}
\label{prop:bb}

For a dimension vector $w$ of the form \eqref{eqn:w sum}, we have the equality
\begin{multline}
\label{eqn:bb}
\sum_{d \geq 0} \dim_{\BC}\left(H^{2d}(\emph{Gr}(v,W)) \right) t^{\dim \emph{Gr}(v,W)-2d} = \\ \sum t^{\sum_{1 \leq i < j \leq N} \left( \left \langle r_{[\gamma_i,\beta_i]}, r_{[\alpha_j,\gamma_j-1]} \right \rangle - \left \langle r_{[\gamma_j,\beta_j]}, r_{[\alpha_i,\gamma_i-1]} \right \rangle \right)}
\end{multline}
for any dimension vector $v \leq w$, where the big sum in the right-hand side goes over all collections $\{\gamma_i \in \{\alpha_i,\dots,\beta_i+1\}\}_{i \in \{1,\dots,N\}}$ such that $v =r_{[\gamma_1,\beta_1]}+\dots+r_{[\gamma_N,\beta_N]}$.

\end{proposition}

\medskip 

\noindent Taking the generating series of \eqref{eqn:bb} over all $v \leq w$ yields
\begin{equation}
\label{eqn:bb generating}
\psi  \sum_{v \geq 0} \sum_{d \geq 0} \dim_{\BC}\left(H^{2d}(\text{Gr}(v,W)) \right) t^{\dim \text{Gr}(v,W)-2d} \prod_{k \in \BZ} A_{q^{2k}}^{-v_k} = 
\end{equation}
\[
t^{-\#} \left(\psi_{[\alpha_1,\beta_1]} \sum_{\gamma_1 = \alpha_1}^{\beta_1+1} A_{q^{2\gamma_1}}^{-1} \dots A_{q^{2\beta_1}}^{-1} \right) *_t \dots *_t \left(\psi_{[\alpha_N,\beta_N]}  \sum_{\gamma_N = \alpha_N}^{\beta_N+1} A_{q^{2\gamma_N}}^{-1} \dots A_{q^{2\beta_N}}^{-1} \right)
\]
where $\psi = \prod_{k \in \BZ} Y_{q^{2k-1}}^{w_k}$, $\psi_{[\alpha,\beta]} = Y_{q^{2\alpha-1}} \dots Y_{q^{2\beta-1}}$, $\# = \sum_{1 \leq i < j \leq N} \Gamma(\psi_{[\alpha_i,\beta_i]}, \psi_{[\alpha_j,\beta_j]})$.

\medskip

\begin{proof}[Proof of Proposition~\ref{prop:bb}.] A numerical consequence of the Białynicki-Birula decomposition for a $\BC^*$ action on a smooth projective variety $X$ is that
\[
\sum_{d \geq 0} \dim_{\BC}(H^{2d}(X)) t^{\dim X - 2d} = \sum_{F_i \text{ component of }X^{\BC^*}} \sum_{d \geq 0} \dim_{\BC}(H^{2d}(F_i)) t^{\dim F_i - 2d + e^-_i - e_i^+}
\]
where the sum goes over all connected components $F_i$ of the fixed point locus of $X$, and $e_i^+$, $e_i^-$ denote the ranks of the attracting and repelling (respectively) tangent bundles to $F_i$ in $X$. We apply the formula above for $X = \text{Gr}(v,W)$ and a subtorus of the form
\[
t \mapsto \text{diag}(t^{d_1},\dots,t^{d_N}) 
\]
with $d_1 \gg \dots \gg d_N$ generic integers, which act on $\text{Gr}(v,W)$ via their natural action on the direct summands of \eqref{eqn:W sum}. The genericity condition implies that the fixed points of this action are the same as for the full rank $N$ torus, i.e. they are the isolated fixed points \eqref{eqn:fixed point} for various $\gamma_i \in \{\alpha_i,\dots,\beta_i+1\}$. As we have already seen in the proof of Proposition~\ref{prop:grassmannian}, the tangent space to such a point is 
\[
\bigoplus_{1 \leq i \neq j \leq N} \text{Hom}(R_{[\gamma_i,\beta_i]},R_{[\alpha_j,\beta_j]}/R_{[\gamma_j,\beta_j]})
\]
The attracting and repelling parts of the tangent space consist of the $i>j$ and $i<j$ (respectively) terms in the above direct sum, so we conclude that their dimensions are
\[
\sum_{1 \leq i < j \leq N} \langle r_{[\gamma_j,\beta_j]}, r_{[\alpha_i,\gamma_i-1]}\rangle = \sum_{1 \leq i < j \leq N} \delta_{\alpha_i \leq \gamma_j \leq \gamma_i -1 \leq \beta_j}
\]
\[
\sum_{1 \leq i < j \leq N} \langle r_{[\gamma_i,\beta_i]}, r_{[\alpha_j,\gamma_j-1]}\rangle = \sum_{1 \leq i < j \leq N} \delta_{\alpha_j \leq \gamma_i \leq \gamma_j -1 \leq \beta_i}
\]
Their difference is precisely the exponent in the right-hand side of \eqref{eqn:bb}, as required. \end{proof}

\medskip

\subsection{Connection to simple modules}
\label{sub:connection}

As already mentioned, the right-hand side of \eqref{eqn:bb generating} is the $q,t$-character of Nakajima and Hernandez for simple modules of $\uu$, with the highest loop weight expressed in the form \eqref{eqn:loop weight sl2}. In order to match these with our notion of $q,t$-characters \eqref{eqn:q,t character shuffle}, it suffices to invoke the isomorphism \eqref{eqn:iso graded rings} and to prove the following result.

\medskip 

\begin{proposition} 
\label{prop:match residues}

For any $w$ of the form \eqref{eqn:w sum}, and for any $v \leq w$ write
\begin{equation}
\label{eqn:x sl 2}
x = (\dots,\underbrace{q^{2k},\dots,q^{2k}}_{v_k \text{ times}},\dots)_{k \in \BZ}
\end{equation}
Then we have an isomorphism of filtered vector spaces
\begin{equation}
\label{eqn:match residues}
\BC[u_{k1},\dots,u_{kv_k}]^{\emph{sym}}_{k \in \BZ} \Big/ \CI_v \cong L(\psi)_{x}
\end{equation}
with the filtration on the LHS given by half the cohomological grading, and the filtration on the RHS given by the order of vanishing at $x$, as in \eqref{eqn:filtration simple}.
	
\end{proposition} 	

\medskip 

\begin{proof} Let $n = \sum_{k \in \BZ} v_k$. Recall that
\[
L(\psi)_x = \BC[z_1^{\pm 1},\dots,z_n^{\pm 1}]^{\sym} \Big/ J(\psi)_x
\]
where $J(\psi)_x$ consists of symmetric Laurent polynomials $F(z_1,\dots,z_n)$ such that
\[
\underset{z_n = x_n}{\text{Res}} \dots \underset{z_1 = x_1}{\text{Res}} \frac {F (z_1,\dots,z_n)z_1^{d_1}\dots z_n^{d_n}}{\prod_{1\leq a < b \leq n} \frac {z_b-z_aq^{-2}}{z_b-z_a}} \prod_{a=1}^n \psi(z_a) = 0
\]
for all $d_1,\dots,d_n \in \BZ$ and all orderings $x_1,\dots,x_n$ of the entries of \eqref{eqn:x sl 2}. Due to the fact that the integrand above only has poles when $z_b = z_a q^{-2}$ as $a < b$, we may change the order of the residues in accordance with $\log_q(x_1) \geq \dots \geq \log_q(x_n)$. Thus, we may assume the following equality of ordered sets
\[
(x_1,\dots,x_n) = (\dots,q^{2k},\dots,q^{2k},\dots)
\]
with the powers of $q$ in non-increasing order. Thus, if some $x_b$ for $b \in \{1,\dots,n\}$ corresponds to the $a$-th copy of $q^{2k}$ in the sequence above, we will relabel the corresponding variable
\[
z_b = q^{2k}(1+u_{ka})
\]
We will write $F(\dots,z_b,\dots) = G(\dots,u_{ka},\dots)$ with respect to the change of variables above. Note that
\begin{align*}
\prod_{a=1}^n \psi(z_a) &= (\text{unit})\prod_{k \in \BZ} \prod_{a=1}^{v_k} u_{ka}^{w_{k+1}-w_k} \\
\prod_{1 \leq a < b \leq n} \frac {z_b-z_a}{z_b-z_aq^{-2}} &= (\text{unit}) \prod_{k \in \BZ} \frac {\prod_{1 \leq a < b \leq v_k}(u_{k a} - u_{k b})}{\prod_{a=1}^{v_{k}}  \prod_{b=1}^{v_{k+1}} (u_{k a} - u_{k+1,b})}  
\end{align*}
where ``$(\text{unit})$" stands for a function which is regular and non-vanishing at $0$ in all the variables $u_{ka}$. With this in mind, the condition $F \in J(\psi)_{x}$ becomes equivalent to
\[
\stackrel{\downarrow}{\text{Res}} G(u_{k 1},\dots,u_{k v_{k}})_{k \in \BZ} (\text{unit}) \prod_{k \in \BZ} \frac {\prod_{a=1}^{v_k} u_{ka}^{d_{ka}-w_k+w_{k+1}} \prod_{1 \leq a < b \leq v_k}(u_{k a} - u_{k b})}{\prod_{a=1}^{v_{k}}  \prod_{b=1}^{v_{k+1}} (u_{k a} - u_{k+1,b})} = 0
\]
for all $\{d_{ka} \geq 0\}_{k \in \BZ, a \in \{1,\dots,v_k\}}$. The vanishing of residues as above boils down to $G$ being annihilated by a family of differential operators at $0$, a property which is unchanged by multiplication with the function $(\text{unit})$ that does not vanish at $0$. Therefore, the equation above is precisely equivalent to condition \eqref{eqn:ci}. We conclude that $F \in J(\psi)_{x}$ is equivalent to $G \in \CI_v$, which establishes the isomorphism \eqref{eqn:match residues} \footnote{Note a subtlety: while the function $F$ must be symmetric in all its variables, the function $G$ is only required to be symmetric in the variables $u_{ka}$ for each $k$ separately. The apparent discrepancy will be resolved in greater generality in Proposition~\ref{prop:jets} below.}. The fact that the order of vanishing in the $z_b$ variables matches the degree in the $u_{ka}$ variables is clear from the construction. \end{proof}

\medskip 

\noindent By combining \eqref{eqn:iso graded rings}, \eqref{eqn:bb generating} and \eqref{eqn:match residues}, we obtain the equality
\begin{equation}
\label{eqn:main rank 2}
\chi_{q,t}^{\text{shuf}} (L(\psi)) = \chi_{q,t}(L(\psi))
\end{equation} 
for any $\psi$ of the form \eqref{eqn:loop weight sl2}. Note that in the $\fg = \fsl_2$ case, the expression \eqref{eqn:tau} equals
\begin{equation}
\label{eqn:tau sl 2}
\tau(\psi)_x = \sum_{k \in \BZ} \Big(v_kv_{k+1}-v_k(v_k-1)\Big) + \sum_{k \in \BZ} v_k(w_k-w_{k+1}-1) = \langle v,w-v\rangle
\end{equation}

\medskip 

\begin{remark} 
\label{rem:root}

In Section~\ref{sec:2}, we will deal with root subalgebras $U_{q_j}(L\fsl_2) \subset \UU$ for any finite type Lie algebra $\fg$, and various $j \in I$. In this case, a type $1$ finite-dimensional simple module $U_{q_j}(L\fsl_2) \curvearrowright L(\psi)$ has a highest weight of the form
\[
\psi = \prod_{c \in \BC^*/q_j^{2\BZ}} \psi^{c} \Big|_{Y_{q^{2k-1}} \mapsto Y_{j,cq_j^{2k-1}}}
\]
where $c$ goes over a fixed set of coset representatives, and each $\psi^c$ is a highest loop weight of the form \eqref{eqn:sl 2 finite dim}. In this notation, the $q,t$-character of $L(\bpsi)$ is defined by
\begin{equation}
\label{eqn:q,t-character root sl 2}
\chi_{q,t}(L(\psi)) = \prod_{c \in \BC^*/q_j^{2\BZ}} \chi_{q,t}(L(\psi^c)) \Big|_{Y_{q^{2k-1}} \mapsto Y_{j,cq_j^{2k-1}}, A_{q^{2k}} \mapsto A_{j,cq_j^{2k}}}
\end{equation} 

\end{remark} 

\bigskip 

\section{Proving Axiom $1$}
\label{sec:1}

\medskip 

\subsection{Notation} 
\label{sub:notation}

Throughout the present Section, we will fix the following data

\medskip 

\begin{itemize}[leftmargin=*]

\item $\bn = (n_i)_{i \in I} \in \nn$ and $\bx = (x_{i1},\dots,x_{in_i})_{i \in I} \in \CQ_{\bn}$, 

\medskip 

\item an ordering $i_1,\dots,i_n \in I$ of $\bn$,

\medskip 

\item an ordering $x_1,\dots,x_n \in q^{\BZ}$ of $\bx$ compatible with that of the previous bullet.

\end{itemize}

\medskip

\noindent We will work with the local ring
\[
\CR = \BC[z_1,\dots,z_n]_{\bx}
\]
of rational functions in $z_1,\dots,z_n$ whose denominator does not vanish at $x_1,\dots,x_n$. Consider the subgroup of permutations
\[
\fS_{\bn} \subseteq \fS_n
\]
generated by those transpositions $(ab)$ such that $i_a = i_b$, for all $1 \leq a < b \leq n$. Let 
\[
\CR_{\bn} 
\]
be the ring of all $\fS_{\bn}$ invariant rational functions whose denominator does not vanish at $x_1,\dots,x_n$. Using the relabeling of variables explained after equation \eqref{eqn:j n}, we may think of $\CV_{-\bn}$ as the ring of Laurent polynomials inside $\CR_{\bn}$. Consider the ideal
\[
\CI \subseteq \CR 
\]
consisting of $F(z_1,\dots,z_n)$ such that
\begin{equation}
\label{eqn:j x bis}
\underset{z_{\sigma(n)} = x_{\sigma(n)}}{\text{Res}} \dots \underset{z_{\sigma(1)} = x_{\sigma(1)}}{\text{Res}} \frac {F (z_1,\dots,z_n)z_1^{d_1}\dots z_n^{d_n}}{\prod_{a <_\sigma b} \zeta_{i_bi_a} \left(\frac {z_b}{z_a} \right)} \prod_{a=1}^n \psi_{i_a}(z_a) = 0 
\end{equation}
for all permutations $\sigma$ of $\{1,\dots,n\}$ and all $d_1,\dots,d_n \in \BZ$. Above and henceforth
\[
a<_\sigma b \quad \text{denotes} \quad \sigma^{-1}(a)<\sigma^{-1}(b)
\]
for any $1 \leq a \neq b \leq n$. Finally, let 
\[
\CP_{\bn} \subseteq \CR_{\bn}
\]
denote the $\BC$-linear span of expressions 
\begin{equation}
\label{eqn:span bis}
\Sym^{\fS_{\bn}} \left[z_1^{d_1} \dots z_n^{d_n} \prod_{a<_\sigma b} \zeta_{i_ai_b} \left(\frac {z_a}{z_b} \right) \right]
\end{equation}
for all permutations $\sigma$ of $\{1,\dots,n\}$ and all $d_1,\dots,d_n \in \BZ$. Because of \eqref{eqn:span}, we have a natural identification between $\CP_{\bn}$ and $\CS_{-\bn}$. Since this identification clearly matches $\CP_{\bn} \cap \CI$ with $J(\bpsi)_{\bx}$, then formula \eqref{eqn:j x def} implies that
\begin{equation}
\label{eqn:j x def bis}
L(\bpsi)_{\bx} \cong \CP_{\bn} \Big / ( \CP_{\bn} \cap \CI )
\end{equation}

\medskip 

\subsection{Jets}
\label{sub:jets}

We now consider the subgroup 
\[
\fS_{\bx} \subseteq \fS_{\bn}
\]
generated by all transpositions $(ab)$ such that $(i_a,x_a) = (i_b,x_b)$. Let 
\[
\CR_{\bx}
\]
be the ring of all $\fS_{\bx}$ invariant rational functions whose denominator does not vanish at $x_1,\dots,x_n$. Write
\[
\CP_{\bx} \subseteq \CR_{\bx}
\]
for the $\BC$-linear span of expressions 
\begin{equation}
\label{eqn:span bis bis}
\Sym^{\fS_{\bx}} \left[z_1^{d_1} \dots z_n^{d_n} \prod_{a<_\sigma b} \zeta_{i_ai_b} \left(\frac {z_a}{z_b} \right) \right]
\end{equation}
for all permutations $\sigma$ of $\{1,\dots,n\}$ and all $d_1,\dots,d_n \in \BZ$. 

\medskip 

\begin{proposition} 
\label{prop:iso of vector spaces}

We have a vector space isomorphism
\begin{equation}
\label{eqn:iso of vector spaces}
L(\bpsi)_{\bx} \cong \CP_{\bx} \Big / (\CP_{\bx} \cap \CI)
\end{equation}

\end{proposition} 

\medskip 

\noindent Indeed, while $\CP_{\bn}$ is smaller than $\CP_{\bx}$ (being a subset of invariants), we will show that the finite-dimensional quotients in the right-hand sides of \eqref{eqn:j x def bis} and \eqref{eqn:iso of vector spaces} are actually equal. To prove this, consider the quotients of order $<d$ jets at $\bx$:
\[
\CR^{<d} = \CR \Big/ \CR^{\geq d}, \quad \text{where } \CR^{\geq d} = \fm_{\bx}^d
\]
and $\fm_{\bx} = (z_1-x_1,\dots,z_n-x_n)$ is the maximal ideal at the point $\bx$ (note that $\fm_{\bx}$ depends on the particular ordering of $\bx$ we chose in the bullets Subsection~\ref{sub:notation}). We will consider the objects
\begin{align*}
&\CR_{\bn}^{<d} = \CR_{\bn} \Big/ \CR_{\bn}^{\geq d}, \quad \text{where} \quad \CR_{\bn}^{\geq d} = \CR_{\bn} \cap \fm_{\bx}^d \\
&\CR_{\bx}^{<d} = \CR_{\bx} \Big/ \CR_{\bx}^{\geq d}, \quad \text{where} \quad \CR_{\bx}^{\geq d} = \CR_{\bx} \cap \fm_{\bx}^d 
\end{align*} 
and
\begin{align*}
&\CP_{\bn}^{<d} = \CP_{\bn} \Big/ \CP_{\bn}^{\geq d}, \quad \text{where} \quad \CP_{\bn}^{\geq d} = \CP_{\bn} \cap \fm_{\bx}^d \\
&\CP_{\bx}^{<d} = \CP_{\bx} \Big/ \CP_{\bx}^{\geq d}, \quad \text{where} \quad \CP_{\bx}^{\geq d} = \CP_{\bx} \cap \fm_{\bx}^d
\end{align*}
The subspaces and quotients above corresponds to jets at the point $(x_1,\dots,x_n)$. Since the ideal $\CI$ contains $\CR^{\geq d}$ for large enough $d$ (any residue as in \eqref{eqn:j x bis} automatically vanishes if $F$ itself vanishes to high enough order at $\bx$), Proposition~\ref{prop:iso of vector spaces} follows from \eqref{eqn:j x def bis} and the following result.

\medskip 

\begin{proposition}
\label{prop:jets}

For any $d \geq 0$, the natural inclusion induces an isomorphism
\begin{equation}
\label{eqn:jets}
\CR_{\bn}^{<d} \xrightarrow{\sim} \CR_{\bx}^{<d}
\end{equation}
which sends $\CP_{\bn}^{<d}$ isomorphically onto $\CP_{\bx}^{<d}$.

\end{proposition}

\medskip 

\begin{proof} Recall that we identify $\bx$ with $(x_1,\dots,x_n) \in (\BC^*)^n$, as in Subsection~\ref{sub:notation}. The map \eqref{eqn:jets} is clearly injective, so let us prove that it is surjective. By the definition of $\fS_{\bn} \supseteq \fS_{\bx}$, the points
\begin{equation}
\label{eqn:orbit}
(\fS_{\bn}/\fS_{\bx}) \cdot \bx \in (\BC^*)^n
\end{equation}
are all distinct. By the Chinese remainder theorem, there exists a Laurent polynomial $G(z_1,\dots,z_n)$ such that
\begin{equation}
\label{eqn:g}
G \in \delta_{\bx'}^{\bx} + \fm_{\bx'}^d
\end{equation}
for any point $\bx'$ of the form \eqref{eqn:orbit}, where $\fm_{\bx'}$ denotes the maximal ideal at $\bx'$. Therefore, for any $F \in \CR_{\bx}$, the average
\begin{equation}
\label{eqn:average}
\frac 1{|\fS_{\bx}|} \sum_{\sigma \in \fS_{\bn}} \sigma (FG) 
\end{equation}
is symmetric with respect to $\fS_{\bn}$, but has the same order $<d$ jets at $\bx$ as $F$ itself. This establishes the surjectivity of the map \eqref{eqn:jets}. Moreover, this map sends the subset
\[
\CP_{\bn}^{<d} \subseteq \CR_{\bn}^{<d} \quad \text{injectively into} \quad \CP_{\bx}^{<d} \subseteq \CR_{\bx}^{<d}
\]
simply by comparing \eqref{eqn:span bis} with \eqref{eqn:span bis bis}. To prove surjectivity, we take any $F \in \CP_{\bx}$ of the form \eqref{eqn:span bis}, and note that \eqref{eqn:average} is a linear combination of the elements \eqref{eqn:span} which has the same order $<d$ jets at $\bx$ as $F$ itself (the latter statement might require replacing $d$ by $d+{n \choose 2}$ in \eqref{eqn:g}, in order to counteract any cancellations from the denominators of the zeta functions in \eqref{eqn:span bis}). This precisely establishes the surjectivity of the map $\CP_{\bn}^{<d} \rightarrow \CP_{\bx}^{<d}$. \end{proof}

\medskip 

\subsection{New coordinates} 

With the notation as in Subsection~\ref{sub:notation}, let us write
\begin{equation}
\label{eqn:change of coordinates}
z_a = x_a(1+u_a)
\end{equation}
for all $a \in \{1,\dots,n\}$. We will work in the local ring at $(0,\dots,0)$: 
\[
R = \BC[u_1,\dots,u_n]_0
\]
Let $\fm \subset R$ be the maximal ideal of $u_1 = \dots = u_n = 0$, and consider the quotient of order $<d$ jets
\[
R^{<d} = R \Big/ R^{\geq d}, \quad \text{where} \quad R^{\geq d} = \fm^d
\]
We also have the action $\fS_{\bx} \curvearrowright R$ which permutes $u_a$ and $u_b$ for all $a \neq b$ such that $(i_a,x_a) = (i_b,x_b)$, and we will write
\[
R_{\bx} = R^{\fS_{\bx}}
\]
and 
\[
R_{\bx}^{<d} = R_{\bx} \Big/ R_{\bx}^{\geq d}, \quad \text{where} \quad R_{\bx}^{\geq d} = R_{\bx} \cap \fm^d
\]
The change of coordinates \eqref{eqn:change of coordinates} induces an isomorphism
\begin{equation}
\label{eqn:map}
\CR_{\bx}^{<d} \xrightarrow{\sim} R_{\bx}^{<d}
\end{equation}
for all $d \geq 0$, by writing a rational function in $z_1,\dots,z_n$ as a rational function in $u_1,\dots,u_n$. Let $I \subseteq R$ be the ideal consisting of $G(u_1,\dots,u_n)$ such that 
\begin{equation}
\label{eqn:j 0}
\underset{u_{\sigma(n)} = 0}{\text{Res}} \dots \underset{u_{\sigma(1)} = 0}{\text{Res}} \frac {G(u_1,\dots,u_n) \prod_{a=1}^n u_a^{d_a+\text{ord}_{x_a}(\psi_{i_a})}}{\prod_{a<_\sigma b} (u_a - u_b)^{\delta_{x_bq^{d_{i_ai_b}}}^{x_a} - \delta_{i_b}^{i_a} \delta_{x_b}^{x_a}}} = 0
\end{equation}
for all permutations and all $d_1,\dots,d_n \geq 0$ (recall the notation ``ord" from \eqref{eqn:order}).

\medskip 

\begin{proposition}
\label{prop:1}

The map \eqref{eqn:map} restricts to an isomorphism
\begin{equation}
\label{eqn:1}
(\CR_{\bx} \cap \CI) \Big/ (\CR_{\bx}^{\geq d} \cap \CI) \xrightarrow{\sim} (R_{\bx} \cap I) \Big/ (R_{\bx}^{\geq d} \cap I)
\end{equation}

\end{proposition}

\medskip 

\begin{proof}

 In what follows, we will use the notation ``(unit)" to indicate any unit in the ring $R^{<d}$, often referring to rational functions in $u_1,\dots,u_n$ which are regular and non-zero at $u_1=\dots=u_n=0$. With this in mind, note that we have
\[
\frac {\prod_{a=1}^n \psi_{i_a}(z_a)}{\prod_{a<_\sigma b} \zeta_{i_bi_a} \left(\frac {z_b}{z_a} \right)}  = \frac {(\text{unit})\prod_{a=1}^n u_a^{\text{ord}_{x_a}(\psi_{i_a})}}{\prod_{a<_\sigma b} (u_b - u_a)^{\delta_{x_bq^{d_{i_ai_b}}}^{x_a} - \delta_{i_b}^{i_a} \delta_{x_b}^{x_a}}}
\]
for all permutations $\sigma$. Since properties of residue vanishing for all $d_1,\dots,d_n$ such as \eqref{eqn:j x} and \eqref{eqn:j 0} are unchanged by multiplication by units, the map \eqref{eqn:map} sends
\[
(\CR_{\bx} \cap \CI) \Big/ (\CR_{\bx}^{\geq d} \cap \CI) \quad \text{to} \quad (R_{\bx} \cap I) \Big/ (R_{\bx}^{\geq d} \cap I)
\]
This map is injective because it is the restriction of the isomorphism \eqref{eqn:map} to a subset of the domain and a subset of the codomain, and it is surjective because both property \eqref{eqn:j x} (respectively \eqref{eqn:j 0}) are equivalent to the vanishing of various differential operators in $z_1,\dots,z_n$ (respectively $u_1,\dots,u_n$) at $\bx$ (respectively $0$). Since the change of coordinates \eqref{eqn:change of coordinates} is linear, the aforementioned vanishing conditions of differential operators are equivalent. In other words, if $G(u_1,\dots,u_n)$ is annihilated by certain differential operators at $0$, then 
\[
F(z_1,\dots,z_n) = G\left(\frac {z_1}{x_1}-1,\dots,\frac {z_n}{x_n}-1\right) 
\]
is also annihilated by the same differential operators at $\bx$, thus establishing the surjectivity of \eqref{eqn:1}. \end{proof}

\medskip 

\noindent Finally, we define $P_{\bx} \subset R_{\bx}$ as the $\BC$-linear span of expressions  
\begin{equation}
\label{eqn:span p}
\Sym^{\fS_{\bx}} \left[u_1^{d_1} \dots u_n^{d_n} \prod_{a<_\sigma b} (u_a - u_b)^{\delta_{x_aq^{d_{i_ai_b}}}^{x_b} - \delta_{i_b}^{i_a} \delta_{x_b}^{x_a}}\right]
\end{equation}
for all permutations $\sigma$ of $\{1,\dots,n\}$ and all $d_1,\dots,d_n \geq 0$. 

\medskip 

\begin{proposition} 
\label{prop:2}

The map \eqref{eqn:map} restricts to an isomorphism
\begin{equation}
\label{eqn:2}
\CP_{\bx}^{<d} \xrightarrow{\sim} P_{\bx}^{<d}
\end{equation}

\end{proposition} 

\medskip 

\begin{proof} The fact that
\[
\prod_{a<_\sigma b} \zeta_{i_ai_b} \left(\frac {z_a}{z_b} \right)  = (\text{unit}) \prod_{a<_\sigma b} (u_a - u_b)^{\delta_{x_aq^{d_{i_ai_b}}}^{x_b} - \delta_{i_b}^{i_a} \delta_{x_b}^{x_a}}
\]
implies that $\CP_{\bx}^{<d}$ is sent to $P_{\bx}^{<d}$ under the map \eqref{eqn:map}. To show that this assignment is surjective, consider any expression of the form \eqref{eqn:span p} that is homogeneous and non-zero. In that case, this expression is the leading order term (in $u_1,\dots,u_n$) of 
\[
\Sym^{\fS_{\bx}} \left[\left(\frac {z_1}{x_1}-1\right)^{d_1} \dots \left(\frac {z_n}{x_n}-1\right)^{d_n} \prod_{a<_\sigma b} \zeta_{i_ai_b} \left(\frac {z_a}{z_b} \right) \right]
\]
Therefore, any homogeneous element of $P_{\bx}^{<d}$ arises from some element of $\CP_{\bx}^{<d}$ plus higher degree terms. Since polynomials of high enough degree are automatically in $\fm^d$, we conclude that \eqref{eqn:2} is an isomorphism. \end{proof}

\medskip 

\subsection{The proof of Axiom 1}
\label{sub:proof axiom 1}

Propositions~\ref{prop:1} and~\ref{prop:2} imply that the map \eqref{eqn:map} induces an isomorphism
\[
\CP_{\bx}^{<d} \Big/ \left(\CP_{\bx}^{<d} \cap \CI\right) \xrightarrow{\sim} P_{\bx}^{<d} \Big/ \left(P_{\bx}^{<d} \cap I\right)
\]
which clearly matches the filtration by order of vanishing on the LHS with the grading by the $u_a$ variables on the RHS. Letting $d$ be high enough that any Laurent polynomial which vanishes to order $d$ at $\bx$ automatically lands in $\CI$ yields
\[
\CP_{\bx} \Big/ \left(\CP_{\bx} \cap \CI \right) \xrightarrow{\sim} P_{\bx} \Big/ \left(P_{\bx} \cap I \right)
\]
Motivated by \eqref{eqn:iso of vector spaces}, we define
\[
L(\bpsi)_{\bx}^\text{gr} = P_{\bx} \Big/ \left(P_{\bx} \cap I \right)
\]
Together with Proposition~\ref{prop:iso of vector spaces}, we conclude that we have an isomorphism
\begin{equation}
\label{eqn:big iso 1}
\Xi_{\bx} : L(\bpsi)_{\bx} \xrightarrow{\sim} L(\bpsi)_{\bx}^\text{gr} 
\end{equation}
which matches the filtration of Subsection~\ref{sub:filtration} on the LHS with the grading by the $u_a$ variables on the RHS. As such, we have isomorphisms of vector spaces for all $d$
\begin{equation}
\label{eqn:big iso 2}
\Xi_{\bx}^{\geq d} :  L(\bpsi)_{\bx}^{\geq d} \xrightarrow{\sim} L(\bpsi)_{\bx}^{\text{gr},\geq d}  
\end{equation} 
where the left-hand side is defined with respect to the filtration of Subsection~\ref{sub:filtration}, and the right-hand side is defined with respect to the grading. Taking the associated graded vector spaces in the above equation yields an isomorphism of vector spaces
\begin{equation}
\label{eqn:big iso 3}
\Xi_{\bx}^{d} : L(\bpsi)_{\bx}^d \xrightarrow{\sim} L(\bpsi)_{\bx}^{\text{gr},d}
\end{equation} 
for all $d \geq 0$. The domain of the map \eqref{eqn:big iso 3} was defined in \eqref{eqn:associated graded}, while the codomain of this map refers to the degree $d$ part of $P_{\bx}$ modulo the ideal $I$. 

\medskip 

\begin{proof}[Proof of Theorem~\ref{thm:pairing}.] Consider the pairing
\begin{equation}
\label{eqn:pairing 0}
P_{\bx} \otimes P_{\bx} \xrightarrow{(\cdot,\cdot)_\bx^{\text{gr}}} \BC 
\end{equation}
defined for any $G'$ of the form
\begin{equation}
\label{eqn:span final}
\Sym^{\fS_{\bx}} \left[u_1^{d_1} \dots u_n^{d_n} \prod_{a<_\sigma b} (u_a - u_b)^{\delta_{x_aq^{d_{i_ai_b}}}^{x_b} - \delta_{i_b}^{i_a} \delta_{x_b}^{x_a}} \right]
\end{equation}
(where $\sigma$ is an arbitrary permutation of $\{1,\dots,n\}$ and $d_1,\dots,d_n$ are arbitrary non-negative integers) and any $G \in P_{\bx}$ by the formula
\begin{equation}
\label{eqn:pairing 0 formula}
(G,G')_\bx^{\text{gr}} =\gamma_{\bn} \underset{u_{\sigma(n)} = 0}{\text{Res}} \dots \underset{u_{\sigma(1)} = 0}{\text{Res}} \frac {G(u_1,\dots,u_n)\prod_{a=1}^n u_a^{d_a+\text{ord}_{x_a}(\psi_{i_a})}}{\prod_{a<_\sigma b} (u_b - u_a)^{\delta_{x_bq^{d_{i_ai_b}}}^{x_a} - \delta_{i_b}^{i_a} \delta_{x_b}^{x_a}}} 
\end{equation}
The natural analogue of Proposition~\ref{prop:pairing n} shows that formula \eqref{eqn:pairing 0 formula} does not depend on the particular way one writes $G'$ as a linear combination of \eqref{eqn:span final}, thus yielding a well-defined symmetric pairing \eqref{eqn:pairing 0}. Moreover, it tautologically descends to a non-degenerate pairing on the finite-dimensional quotient
\begin{equation}
\label{eqn:finite quotient}
L(\bpsi)^{\text{gr}}_{\bx} = P_{\bx} \Big/ \left(P_{\bx} \cap I \right)
\end{equation}
However, the quotient above is graded with respect to degree of polynomials in the variables $u_1,\dots,u_n$, and the residue \eqref{eqn:pairing 0 formula} can be non-zero only if
\[
\deg G = \sum_{a<_\sigma b} \left( \delta_{x_bq^{d_{i_ai_b}}}^{x_a} - \delta_{i_b}^{i_a} \delta_{x_b}^{x_a} \right) - \sum_{a = 1}^n \left( d_a+\text{ord}_{x_a}(\psi_{i_a}) + 1 \right)
\]
On the other hand, for $G'$ of the form \eqref{eqn:span final} we have
\[
\deg G' = \sum_{a=1}^n d_a + \sum_{a<_\sigma b} \left( \delta_{x_aq^{d_{i_ai_b}}}^{x_b} - \delta_{i_b}^{i_a} \delta_{x_b}^{x_a} \right)  
\]
Combining the two equations above shows that 
\begin{equation}
\label{eqn:deg plus deg}
(G,G')_\bx^{\text{gr}} \neq 0 \quad \Rightarrow \quad \deg G + \deg G' = \tau(\bpsi)_{\bx}
\end{equation}
with $\tau(\bpsi)_{\bx}$ as in \eqref{eqn:tau}. We conclude that \eqref{eqn:pairing 0} only pairs non-degenerately the $d$-th graded piece of \eqref{eqn:finite quotient} with its $(\tau(\bpsi)_{\bx}-d)$-th graded piece, which implies \eqref{eqn:pairing}. \end{proof}

\bigskip 

\section{Proving Axiom $2$}
\label{sec:2}

\medskip

\subsection{Revisiting the action}
\label{sub:revisiting action}

By Theorem~\ref{thm:simple}, the generators $e_{j,d}, f_{j,d}$ of $\UU$ act on the simple module $L(\bpsi)$ via the formulas
\begin{equation}
\label{eqn:action e sl 2}
e_{j,d} \cdot F(z_{i1},\dots,z_{in_i})_{i \in I} = 	\left( \underset{y=0}{\text{Res}} - \underset{y=\infty}{\text{Res}} \right) \frac {y^dF(\dots,z_{ia},\dots,y,\dots)}{\prod_{i,a}  \zeta_{ji} \left(\frac y{z_{ia}}\right)} \frac {\psi_j(y)}{q_j^{-1}-q_j}
\end{equation}
\begin{equation}
\label{eqn:action f sl 2}
f_{j,d} \cdot F(z_{i1},\dots,z_{in_i})_{i \in I} = \text{Sym} \left[\frac {y^d  F(z_{i1},\dots,z_{in_i})_{i \in I}}{\bn!} \prod_{i,a} \zeta_{ij} \left(\frac {z_{ia}}y \right) \right] 
\end{equation}
for all $F \in \CS_{-\bn}$, where in the formulas above $y$ stands for a variable of color $j$. For any Laurent polynomial $p \in \BC[z^{\pm 1}]$, we define
\begin{align*}
&e_{j,p} : L(\bpsi)_{\bn} \rightarrow L(\bpsi)_{\bn - \bs^j} \\
&f_{j,p} : L(\bpsi)_{\bn} \rightarrow L(\bpsi)_{\bn + \bs^j} 
\end{align*}
as the linear combination of the operators \eqref{eqn:action e sl 2}-\eqref{eqn:action f sl 2} obtained by replacing $y^d$ with $p(y)$. Although the individual operators $e_{j,d}, f_{j,d}$ do not necessarily respect the generalized eigenspace decomposition \eqref{eqn:eigenspace}, the totality of these operators do.

\medskip 

\begin{proposition}
\label{prop:vs}

For any $\bn \in \nn$ and $\bx \in \CQ_{\bn}$, the vector subspace
\begin{equation}
\label{eqn:vs}
\sum_{d \in \BZ} \emph{Im} \Big( f_{j,d} : L(\bpsi)_{\bx} \rightarrow L(\bpsi)_{\bn+\bs^j} \Big)
\end{equation}
is equal to the direct sum of its intersections with the generalized eigenspace decomposition \eqref{eqn:eigenspace}. The analogous result holds for the $e_{j,d}$'s.

\end{proposition}

\medskip 

\begin{proof} While the result can be inferred from \eqref{eqn:rel 5}, it is instructive to prove it directly. Consider any $F \in L(\bpsi)_{\bx}$ for some fixed $\bx \in \CQ_{\bn}$, which means that the residue \eqref{eqn:j x} can be non-zero only if $(x_1,\dots,x_n)$ is an ordering of $\bx$. Let us then consider any ordering $(x_1',\dots,x_{n+1}')$ of any $\bx' \in \CQ_{\bn+\bs^j}$, and consider the residue \eqref{eqn:j x} with $F$ replaced by $f_{j,p}\cdot F$. By formula \eqref{eqn:action f sl 2}, the residue in question is 
\begin{equation}
\label{eqn:residue 0}
\mathop{\sum_{1 \leq k \leq n+1}}_{i_k = j} \underset{z_n = x_{n+1}'}{\text{Res}} \dots \underset{y = x_k'}{\text{Res}} \dots \underset{z_1 = x_1'}{\text{Res}} 
\end{equation}
\[
\frac {p(y) F (z_1,\dots,z_n)z_1^{d_1}\dots y^{d_k} \dots z_n^{d_{n+1}}\prod_{a=1}^{k-1} \zeta_{i_aj} \left(\frac {z_a}{y} \right) \prod_{b=k+1}^{n+1} \zeta_{i_bj} \left(\frac {z_b}y \right)}{\prod^{a \neq k \neq b}_{1\leq a < b \leq n+1} \zeta_{i_bi_a} \left(\frac {z_b}{z_a} \right) \prod_{a=1}^{k-1} \zeta_{ji_a} \left(\frac {y}{z_a} \right) \prod_{b=k+1}^{n+1} \zeta_{i_bj} \left(\frac {z_b}y \right)} \psi_j(y) \mathop{\prod_{1 \leq a \leq n+1}}_{a \neq k}\psi_{i_a}(z_a)
\]
for any $d_1,\dots,d_{n+1} \in \BZ$ (the sum goes over all possible positions $k \in \{1,\dots,n+1\}$ of the variable labeled by $y$ in \eqref{eqn:action f sl 2}). Because of the obvious cancellation of linear factors between the numerator and denominator of the expression above, we can move the residue over $y$ all the way to the very left of the other residues. Therefore, one first computes the residue over the variables that are plugged into $F$, and so the residue can be non-zero only if $\{x_1',\dots,x_{k-1}',x_{k+1}',\dots,x_{n+1}'\}$ is an ordering of $\bx$. Therefore, we can obtain a non-zero residue only if
\begin{equation} 
\label{eqn:add}
\bx' = \bx \sqcup (j,c) \in \CQ_{\bn + \bs^j}
\end{equation}
for some $c \in \BC^*$, where the notation above means that $\bx'$ is obtained by appending the entry $c$ to the color $j$ constituent tuple of $\bx$. With this in mind, the residue \eqref{eqn:residue 0} takes the form
\begin{equation}
\label{eqn:residue}
\sum_{k = 1}^{n+1}  \underset{y = c}{\text{Res}} \underset{z_n = x_n}{\text{Res}} \dots \underset{z_1 = x_1}{\text{Res}} 
\end{equation} 
\[
\frac {p(y) F (z_1,\dots,z_n)(\text{monomial})\prod_{a=1}^{k-1} \zeta_{i_aj} \left(\frac {z_a}{y} \right)}{\prod^{a \neq k \neq b}_{1\leq a < b \leq n+1} \zeta_{i_bi_a} \left(\frac {z_b}{z_a} \right) \prod_{a=1}^{k-1} \zeta_{ji_a} \left(\frac {y}{z_a} \right)} \psi_j(y) \prod_{a=1}^n \psi_{i_a}(z_a)
\]
In particular, the residue can only be non-zero if $c$ is an element of the finite set
\[
C_{\bx} = \Big\{ \text{poles of }\psi_j \Big\} \cup \Big\{x_a q^{-d_{ji_a}} \text{ for some } a \in \{1,\dots,n\} \Big\}
\]
For large enough $N$ (to be chosen in the next sentence), let us define for all $c \in C_{\bx}$ and all $d \in \{0,\dots,N-1\}$ a Laurent polynomial such that
\[
p^{\bx}_{c,d}(y) \in \delta_{cc'} \left(\frac yc-1 \right)^d + (y-c')^N \BC[y^{\pm 1}], \quad \forall c' \in C_{\bx}
\]
The number $N$ should be chosen large enough so that plugging $p(y) = p^{\bx}_{c,d}(y)$ in \eqref{eqn:residue} removes all poles other than our given choice of $c \in C_{\bx}$, so we conclude that
\[
f_{j,c,d}^{\bx} = f_{j,p^{\bx}_{c,d}}
\]
takes $L(\bpsi)_{\bx}$ to $L(\bpsi)_{\bx \sqcup (j,c)}$. With this in mind, we define
\begin{equation}
\label{eqn:vs 2}
V^{\bx}_{c,d} = \text{Im }f^{\bx}_{j,c,d} \subseteq L(\bpsi)_{\bx \sqcup (j,c)}
\end{equation}
However, any polynomial $p(z)$ can be written as a linear combination
\[
p(z) = \sum_{c \in C_{\bx}} \sum_{d=0}^{N-1} \text{coefficient} \cdot p^{\bx}_{c,d}(z)
\]
modulo $\prod_{c \in C_{\bx}}(z-c)^N$. Therefore, any vector $f_{j,d}\cdot F$ can be written as a linear combination of elements in the vector spaces $V^{\bx}_{c,d}$. We conclude that the vector space \eqref{eqn:vs} is the direct sum of the $V_{c,d}^{\bx}$'s, which concludes the proof. \end{proof} 

\medskip

\subsection{The graded action}
\label{sub:graded action}

Consider any $j \in I$, $\bx \in \CQ_{\bn}$, $c \in \BC^*$. By analogy with the construction \eqref{eqn:add}, we define 
\begin{equation} 
\label{eqn:remove}
\bx' = \bx \backslash (j,c) \in \CQ_{\bn - \bs^j}
\end{equation}
by removing from $\bx$ one copy of $c$ from the constituent color $j$ tuple (this operation is not defined if $c$ does not appear in the constituent color $j$ tuple of $\bx$, in which case all objects that are marked by $\bx \backslash (j,c)$ will be made equal to $0$ by convention). Let us recall from the proof of Proposition~\ref{prop:vs} for any  $c \in \BC^*$ and $d \geq 0$ the operators
\begin{align}
e_{j,c,d}^{\bx} : L(\bpsi)_{\bx} \rightarrow L(\bpsi)_{\bx \backslash (j,c)} \label{eqn:e j c d} \\
f_{j,c,d}^{\bx} : L(\bpsi)_{\bx} \rightarrow L(\bpsi)_{\bx \sqcup (j,c)} \label{eqn:f j c d}
\end{align}
where the former operator is defined by replacing $y^d$ with $p_{c,d}^{\bx}(y)$ in \eqref{eqn:action e sl 2}, and the latter operator is defined to be $0$ if $c \notin C_{\bx}$. It is straightforward to show that the operators \eqref{eqn:e j c d} and \eqref{eqn:f j c d} satisfy the properties
\begin{align}
&e_{j,c,d}^{\bx} \left( L(\bpsi)^{\geq d'}_{\bx} \right) \subseteq L(\bpsi)^{\geq d+d'+\beta_{j,c}^{\bx,-}}_{\bx \backslash (j,c)} \label{eqn:fall minus} \\
&f_{j,c,d}^{\bx} \left( L(\bpsi)^{\geq d'}_{\bx} \right) \subseteq L(\bpsi)^{\geq d+d'+\beta_{j,c}^{\bx,+}}_{\bx \sqcup (j,c)} \label{eqn:fall plus}
\end{align}
for any $d' \geq 0$, where
\begin{align}
&\beta_{j,c}^{\bx,-} = \text{ord}_c(\psi_j) - \sum_{(i,a)} \Big(\delta_{x_{ia}q^{-d_{ij}}}^c - \delta_i^{j} \delta_{x_{ia}}^c \Big) \label{eqn:tau minus} \\
&\beta_{j,c}^{\bx,+} = \sum_{(i,a)} \Big(\delta_{x_{ia}q^{d_{ij}}}^c - \delta_i^{j} \delta_{x_{ia}}^c \Big) \label{eqn:tau plus}
\end{align}
The reason for formulas \eqref{eqn:fall minus}-\eqref{eqn:fall plus} is that the numbers \eqref{eqn:tau minus}-\eqref{eqn:tau plus} are precisely the orders of vanishing at $z_{ia} = x_{ia}$, $y=c$ of the expressions
\[
\frac {\psi_j(y)}{\prod_{i,a} \zeta_{ji} \left(\frac y{z_{ia}} \right)} \quad \text{and} \quad \prod_{i,a} \zeta_{ij} \left(\frac {z_{ia}}y \right)
\]
respectively. Meanwhile, the polynomial $p_{c,d}^{\bx}(y)$ vanishes to order $d$ at $y = c$ by definition. Now we recall the isomorphisms $\Xi_{\bx}$ of \eqref{eqn:big iso 3}, and consider the following graded analogues of the operators \eqref{eqn:e j c d}-\eqref{eqn:f j c d}
\begin{align}
&e_{j,c,d}^{\bx,\text{gr}}  :  L(\bpsi)^{\text{gr}}_{\bx} \rightarrow L(\bpsi)^{\text{gr}}_{\bx \backslash (j,c)} \label{eqn:graded e} \\	
&f_{j,c,d}^{\bx,\text{gr}}  :  L(\bpsi)^{\text{gr}}_{\bx} \rightarrow L(\bpsi)^{\text{gr}}_{\bx \sqcup (j,c)} \label{eqn:graded f} 
\end{align} 
defined by the formulas
\[
e_{j,c,d}^{\bx,\text{gr}} \cdot G(u_{i1},\dots,u_{in_i})_{i \in I} = -\left( \underset{v=0}{\text{Res}} + \underset{v=\infty}{\text{Res}} \right) \frac {v^{d+\text{ord}_c(\psi_j)} G(\dots,u_{ia},\dots,v,\dots)}{(q_j^{-1}-q_j)\prod_{i,a} (v-u_{ia})^{\delta^c_{x_{ia}q^{-d_{ij}}} - \delta_i^j \delta^c_{x_{ia}}}}
\]
\[
f_{j,c,d}^{\bx,\text{gr}} \cdot G(u_{i1},\dots,u_{in_i})_{i \in I} = \text{Sym} \left[ \frac{v^d  G(u_{i1},\dots,u_{in_i})_{i \in I}}{\bn!} \prod_{i,a} (v-u_{ia})^{\delta^c_{x_{ia}q^{d_{ij}}} - \delta_i^j \delta^c_{x_{ia}}} \right]
\]
where $v$ always stands in for a variable of color $j$. 

\medskip 

\begin{proposition}
\label{prop:graded action}
	
For any $j,c,d,\bx$ as above, we have the commutation properties
\begin{align} 
&\Xi_{\bx \backslash (j,c)} \circ e_{j,c,d}^{\bx} = \alpha_{j,c,d}^{\bx,-} \cdot e_{j,c,d}^{\bx,\emph{gr}} \circ \Xi_{\bx} \ + \text{ higher degree terms} \label{eqn:commutation 1} \\
&\Xi_{\bx \sqcup (j,c)} \circ f_{j,c,d}^{\bx} = \alpha_{j,c,d}^{\bx,+} \cdot  f_{j,c,d}^{\bx,\emph{gr}} \circ \Xi_{\bx} \ + \text{ higher degree terms} \label{eqn:commutation 2} 
\end{align}
for non-zero constants $\alpha_{j,c,d}^{\bx,\pm}$. Specifically, the left-hand sides of the equations above send any element ``input" in the $\geq d'$ part of the filtration to an element ``output" in the $\geq d+d' + \beta_{j,c}^{\bx,\pm}$ part of the filtration. The meaning of \eqref{eqn:commutation 1}-\eqref{eqn:commutation 2} is that the degree $d+d' + \beta_{j,c}^{\bx,\pm}$ part of ``output" is precisely the composition in the right-hand side. In other words, we have commutative diagrams at the associated graded level
\begin{equation}
\label{eqn:commutative diagram 1}
\begin{tikzcd}[column sep=15ex]
L(\bpsi)^{d'}_{\bx} \arrow[d,swap,"\cong"] \arrow[r,"e_{j,c,d}^{\bx}"]  &  L(\bpsi)^{d+d'+\beta_{j,c}^{\bx,-}}_{\bx \backslash (j,c)} \arrow[d,"\cong"] \\ 
L(\bpsi)^{\emph{gr},d'}_{\bx} \arrow[r,"\alpha_{j,c,d}^{\bx,-} \cdot e_{j,c,d}^{\bx,\emph{gr}}"] & L(\bpsi)^{\emph{gr},d+d'+\beta_{j,c}^{\bx,-}}_{\bx \backslash (j,c)}
\end{tikzcd}
\end{equation}
\begin{equation}
\label{eqn:commutative diagram 2}
\begin{tikzcd}[column sep=15ex]
L(\bpsi)^{d'}_{\bx} \arrow[d,swap,"\cong"] \arrow[r,"f_{j,c,d}^{\bx}"]  &  L(\bpsi)^{d+d'+\beta_{j,c}^{\bx,+}}_{\bx \sqcup (j,c)} \arrow[d,"\cong"] \\ 
L(\bpsi)^{\emph{gr},d'}_{\bx} \arrow[r,"\alpha_{j,c,d}^{\bx,+} \cdot f_{j,c,d}^{\bx,\emph{gr}}"] & L(\bpsi)^{\emph{gr},d+d'+\beta_{j,c}^{\bx,+}}_{\bx \sqcup (j,c)} 
\end{tikzcd}
\end{equation} 
for any $d' \geq 0$. The vertical maps in the diagrams are the isomorphisms \eqref{eqn:big iso 3}.
	
\end{proposition}

\medskip

\begin{proof} The Proposition follows from \eqref{eqn:action e sl 2}-\eqref{eqn:action f sl 2} and the fact that
\begin{align*} 
&p_{c,d}^\bx(y) \frac {\psi_j(y)}{\prod_{i,a} \zeta_{ji} \left(\frac y{z_{ia}} \right)} = \frac {(\text{unit})v^{d+\text{ord}_c(\psi_j)}}{\prod_{i,a} (v-u_{ia})^{\delta^c_{x_{ia}q^{-d_{ij}}} - \delta_i^j \delta^c_{x_{ia}}}} \\
&p_{c,d}^\bx(y) \prod_{i,a} \zeta_{ij} \left(\frac {z_{ia}}y \right) = (\text{unit}) v^d \prod_{i,a} (v-u_{ia})^{\delta^c_{x_{ia}q^{d_{ij}}} - \delta_i^j \delta^c_{x_{ia}}}
\end{align*} 
with $z_{ia} = x_{ia}(1+u_{ia})$ and $y=c(1+v)$, with $(\text{unit})$ referring to a function in $u_{ia},v$ that is well-defined and non-zero at $\cdots = u_{ia} = \cdots  = v = 0$. The constants $\alpha_{j,c,d}^{\bx,\pm}$ are the leading order terms of the aforementioned units. \end{proof}

\medskip 

\subsection{The graded pairing}
\label{sub:graded pairing} 

For future reference, consider the unit
\begin{equation}
\label{eqn:unit}
\varepsilon_{\bx} = \prod_{1 \leq a \neq b \leq n} \frac {(u_a-u_b)^{\delta_{x_aq^{d_{i_ai_b}}}^{x_b} - \delta_{i_b}^{i_a}\delta_{x_b}^{x_a}}}{\zeta_{i_ai_b} \left(\frac {z_a}{z_b}\right)} \prod_{a=1}^n \frac {\psi_{i_a}(z_a)x_a}{u_a^{\text{ord}_{x_a}(\psi_{i_a})}}
\end{equation} 
in the ring $R_{\bx}$ (via the change of variables $z_a=x_a(1+u_a)$). Comparing formulas \eqref{eqn:pairing x formula} and \eqref{eqn:pairing 0 formula} yields the equality
\begin{equation}
\label{eqn:comparison of pairings}
\left(F,F'\right)_{\bx} = \left(G\varepsilon_{\bx},G'\right)_\bx^{\text{gr}} = \left(G,G'\varepsilon_{\bx}\right)_\bx^{\text{gr}} 
\end{equation}
where $G = \Xi_{\bx}(F)$ and $G' = \Xi_{\bx}(F')$, i.e. $G$ and $G'$ denote the expansions of $F$ and $F'$ under the change of coordinates \eqref{eqn:change of coordinates}, respectively. The proof of the following result follows that of \eqref{eqn:contravariance 1} quite closely, so we leave it as an exercise to the reader.

\medskip 

\begin{proposition}
\label{prop:graded contravariance}
	
The operators \eqref{eqn:graded e}-\eqref{eqn:graded f} are contravariant with respect to the graded pairings, in the sense that we have the following analogue of \eqref{eqn:contravariance 1}:
\begin{equation}
\label{eqn:graded contravariance 1}
\Big(e_{j,c,d}^{\bx,\emph{gr}} (G), G' \Big)_{\bx'}^{\emph{gr}} =  \Big(G, f_{j,c,d}^{\bx',\emph{gr}} (G') \Big)_{\bx}^{\emph{gr}}
\end{equation}
for all $j,c,d,\bx$ with $\bx = \bx' \sqcup (j,c)$, and all $G \in L(\bpsi)_{\bx}^{\emph{gr}}$, $G' \in L(\bpsi)_{\bx'}^{\emph{gr}}$.

\end{proposition}

\medskip 

\noindent The graded nature of the pairing $(\cdot,\cdot)_\bx^{\text{gr}}$, i.e. formula \eqref{eqn:deg plus deg}, makes it very useful. For instance, its non-degeneracy means that the pairing induces an isomorphism 
\begin{equation}
	\label{eqn:iso dual 1}
	\left( L(\bpsi)_{\bx}^{\text{gr},d} \right)^\vee \cong L(\bpsi)_{\bx}^{\text{gr},\tau(\bpsi)_{\bx} - d} 
\end{equation}
for all $d \geq 0$, and therefore
\begin{equation}
	\label{eqn:iso dual 2}
	\left( L(\bpsi)_{\bx}^{\text{gr}, \geq d} \right)^\vee \cong L(\bpsi)_{\bx}^{\text{gr}, \leq \tau(\bpsi)_{\bx} - d} 
\end{equation}
where the superscripts $\geq d$ and $\leq d$ refer to the direct sum of those graded components of $L(\bpsi)_{\bx}^{\text{gr}}$ whose degrees satisfy the given inequalities. However, because of \eqref{eqn:big iso 2} and the fact that the pairings $(\cdot,\cdot)_{\bx}$, $(\cdot,\cdot)^{\text{gr}}_{\bx}$ differ by a unit (see \eqref{eqn:comparison of pairings}), we conclude that $(\cdot,\cdot)_{\bx}$ also induces an isomorphism
\begin{equation}
	\label{eqn:iso dual 3}
	\left( L(\bpsi)_{\bx}^{\geq d} \right)^\vee \cong L(\bpsi)_{\bx}^{\leq \tau(\bpsi)_{\bx} - d} := L(\bpsi)_{\bx} \Big/ L(\bpsi)_{\bx}^{> \tau(\bpsi)_{\bx} - d} 
\end{equation}
for any $d \geq 0$.

\medskip 

\subsection{Restricting the action} 
\label{sub:restricting}

Fix $j \in I$ and any loop weight $\bpsi$ of the form \eqref{eqn:finite-dimensional}, so that $L(\bpsi)$ is finite-dimensional. Let us restrict the simple module
\[
\UU \curvearrowright L(\bpsi) 
\]
to the $j$-th root subalgebra 
\[
U_{q_j}(L\fsl_2) \subset \UU
\]
generated by $e_{j,d}, \ph_{j,d}^\pm, f_{j,d}$. The main result of the present Section is the following.

\medskip 

\begin{theorem}
\label{thm:filtration}
	
There is a composition series of $U_{q_j}(L\fsl_2)$-modules
\begin{equation}
\label{eqn:composition}
0 = V_0 \subset V_1 \subset \dots \subset V_{m-1} \subset V_m = L(\bpsi)
\end{equation}
which is preserved by the action of the loop Cartan subalgebra and enjoys the following property: there exist $\fsl_2$ loop weights $\psi_1,\dots,\psi_m$ and isomorphisms 
\begin{equation}
\label{eqn:iso restrict 1}
L(\psi_s) \xrightarrow{\sim} V_s/V_{s-1}, \quad \forall s \in \{1,\dots,m\}
\end{equation}
of simple $U_{q_j}(L\fsl_2)$-modules, which induce for all $x$ and $d \geq 0$ an isomorphism
\begin{equation}
\label{eqn:iso restrict 2}
L(\psi_s)_{x}^{\geq d} \xrightarrow{\sim} \frac {L(\bpsi)_{\bx}^{\geq d+\frac {\alpha_s+\tau(\bpsi)_{\bx} - \tau(\psi_s)_x}2} \cap V_s}{L(\bpsi)_{\bx}^{\geq d+\frac {\alpha_s+\tau(\bpsi)_{\bx} - \tau(\psi_s)_x}2} \cap V_{s-1}}
\end{equation}
for various $\alpha_s \in \BZ$ and $\by_s \in \CQ$. In the equation above, for any $x = (x_1,\dots,x_n)$ in the left-hand side, we write $\bx = \by_s \sqcup (j,x_1) \sqcup \dots \sqcup (j,x_n)$ in the right-hand side.
	
\end{theorem}

\medskip 

\noindent Let us first show how Theorem~\ref{thm:filtration} implies that $\chi_{q,t}^{\text{shuf}}(L(\bpsi))$ satisfies Axiom $2$. 

\medskip

\begin{proof}[Proof of Theorem~\ref{thm:main}.] The fact that $\chi_{q,t}^{\text{shuf}}(L(\bpsi))$ satisfies Axiom $1$ follows from Theorem~\ref{thm:pairing}. As for Axiom $2$, note that formula \eqref{eqn:iso restrict 2} induces an isomorphism
\[
L(\psi_s)_{x}^{d} \xrightarrow{\sim} \frac {L(\bpsi)_{\bx}^{\geq d+\frac {\alpha_s+\tau(\bpsi)_{\bx} - \tau(\psi_s)_x}2} \cap V_s}{L(\bpsi)_{\bx}^{\geq d+\frac {\alpha_s+\tau(\bpsi)_{\bx} - \tau(\psi_s)_x}2} \cap V_{s-1} + L(\bpsi)_{\bx}^{\geq d+1+\frac {\alpha_s+\tau(\bpsi)_{\bx} - \tau(\psi_s)_x}2} \cap V_s}
\]
for all $x$ and $d$. As discussed in Remark~\ref{rem:root}, the expression
\begin{equation}
\label{eqn:expression}
\psi_s \sum_{d} \sum_x \dim_{\BC} \left( L(\psi_s)_{x}^{d} \right)  t^{\tau(\psi_s)_x-2d} A_{j,x_1}^{-1} \dots A_{j,x_n}^{-1}
\end{equation}
is of the form mandated in Axiom $2$. If we write $\bx = \by_s \sqcup (j,x_1) \sqcup \dots \sqcup (j,x_n)$ as in \eqref{eqn:iso restrict 2} and let $d' = d+\frac {\alpha_s+\tau(\bpsi)_{\bx}-\tau(\psi)_x}2$, then we conclude that the expression
\begin{multline}
\label{eqn:bar}
\bpsi \sum_{d'} \sum_{\bx} \dim_{\BC} \left( \frac {L(\bpsi)_{\bx}^{\geq d'} \cap V_s}{L(\bpsi)_{\bx}^{\geq d'} \cap V_{s-1} + L(\bpsi)_{\bx}^{\geq d'+1} \cap V_s} \right) \\ t^{\tau(\bpsi)_{\bx}-2d'} \prod_{i \in I} A_{i,x_{i1}}^{-1} \dots A_{i,x_{in_i}}^{-1}
\end{multline}
is also of the form mandated in Axiom $2$; this uses the fact that
\[
\frac {\bpsi \prod_{i \in I} A_{i,x_{i1}}^{-1} \dots A_{i,x_{in_i}}^{-1}}{A_{j,x_1}^{-1} \dots A_{j,x_n}^{-1}} = \psi_s \Big(\text{monomial in } \{Y^{\pm 1}_{i,c} \}_{i \neq j, c \in \BC^*} \Big)
\]
which holds because the left-hand side of the expression above is the loop weight of a certain shuffle element $F_s \in L(\bpsi)$ (to be defined in the proof of Theorem~\ref{thm:filtration}), and the color $j$ component of said loop weight is precisely $\psi_s$. Taking the sum of the expressions \eqref{eqn:bar} over all $s$ yields precisely $\chi_{q,t}^{\text{shuf}}(L(\bpsi))$, due to the filtration 
\[
0 \subseteq \dots \subseteq \frac {L(\bpsi)_{\bx}^{\geq d'} \cap V_{s-1}}{L(\bpsi)_{\bx}^{\geq d'+1} \cap V_{s-1}}  \subseteq \frac {L(\bpsi)_{\bx}^{\geq d'} \cap V_s}{L(\bpsi)_{\bx}^{\geq d'+1} \cap V_s} \subseteq \dots \subseteq \frac {L(\bpsi)_{\bx}^{\geq d'}}{L(\bpsi)_{\bx}^{\geq d'+1}} 
\]
for all $d' \in \BZ$. We conclude that $\chi_{q,t}^{\text{shuf}}(L(\bpsi))$ is of the form predicated in \eqref{eqn:axiom 2}. \end{proof} 

\medskip 

\subsection{The composition series}
\label{sub:composition}

We will first construct the composition series \eqref{eqn:composition}, and then show that it satisfies \eqref{eqn:iso restrict 2}. Indeed, the first part of the construction is fairly straightforward: once $V_{s-1}$ has been constructed, consider the vector space
\[
W_s = \Big\{ F \in L(\bpsi) \ \Big| \ e_{j,d} \cdot F \in V_{s-1}, \forall d \in \BZ \Big\}
\]
As $V_{s-1}$ is preserved by the action of the loop Cartan subalgebra $\{\ph_{i,d}^\pm\}_{i \in I}^{d \geq 0}$, so is $W_s$. Thus, we may take $F_s \in W_s$ whose class modulo $V_{s-1}$ is a non-zero eigenvector for the loop Cartan subalgebra action, such that the generalized eigenspace of $F_s$
\begin{equation}
\label{eqn:define fs}
L(\bpsi)_{\by_s} \ni F_s
\end{equation}
is such that $\by_s$ is maximal with respect to its number of entries. Then we define
\[
V_s = \left( U_{q_j}(L\fsl_2) \cdot F_s \right) + V_{s-1}
\]
and note that it is a $U_{q_j}(L\fsl_2)$-submodule preserved by the loop Cartan subalgebra (the latter property uses the fact that the coset of $F_s$ is actually an eigenvector for the loop Cartan subalgebra). We claim that the cyclic $U_{q_j}(L\fsl_2)$-submodule $V_s/V_{s-1} \subseteq L(\bpsi)/V_{s-1}$ is actually simple, and thus
\begin{equation}
\label{eqn:iso simple}
L(\psi_s) \cong V_s/V_{s-1}
\end{equation}
where $\psi_s$ denotes the $j$-th component of the loop weight of $F_s$. Indeed, a cyclic highest weight module fails to be simple only if it contains singular vectors (i.e. vectors annihilated by $U_{q_j}^+(L\fsl_2)$) of lower weight, but the existence of such a singular vector would contradict the maximality of $\by_s$ in \eqref{eqn:define fs}.

\medskip 

\begin{proof}[Proof of Theorem~\ref{thm:filtration}:] We further assume that $F_s \in W_s$ above has been chosen (inside its coset modulo $V_{s-1}$) such that
\begin{equation}
\label{eqn:choice one}
F_s \in L(\bpsi)_{\by_s}^{\geq d_s} \backslash L(\bpsi)_{\by_s}^{\geq d_s+1}
\end{equation}
for a non-negative integer $d_s$ which is as large as possible. By \eqref{eqn:iso dual 3}, there exists
\[
F'_s \in L(\bpsi)_{\by_s}^{\geq \tau(\bpsi)_{\by_s} - d_s}
\] 
such that
\begin{equation}
\label{eqn:non-zero}
(F_s,F'_s)_{\by_s} = 1 \qquad \text{but} \qquad (L(\bpsi)_{\by_s} \cap V_{s-1}, F'_s)_{\by_s} = 0
\end{equation}	
(this can be done because the maximality of $d_s$ implies that $(F_s + V_{s-1}) \cap L(\bpsi)_{\by_s}^{> d_s} = \varnothing$). The isomorphism \eqref{eqn:iso simple} is explicitly given by
\[
E \mapsto E * F_s
\]
for any $E(z_{j1},\dots,z_{jn}) \in \BC[z_{j1}^{\pm 1},\dots,z_{jn}^{\pm 1}]^\sym$, viewed as a shuffle algebra for $\fsl_2$.

\medskip 

\begin{claim}
\label{claim:pairing}
	
For any $E,E' \in L(\psi_s)_x$ with any $x = (x_1,\dots,x_n) \subset \BC^*$, we have
\begin{equation}
\label{eqn:claim pairing}
(E,E')_x = (E * F_s, E' * F_s')_{\bx}
\end{equation}
where $\bx = \by_s \sqcup (j,x_1) \sqcup \dots \sqcup (j,x_n)$. 
	
\end{claim}

\medskip 

\noindent Let us first use Claim~\ref{claim:pairing} to conclude the proof of Theorem~\ref{thm:filtration}, and then provide the proof of the claim at the very end of this Section. We have
\[
E \in L(\psi_s)_x^{\geq d} \quad \Rightarrow \quad E*F_s \in L(\bpsi)_{\bx}^{\geq d+d_s+\gamma_s}
\]
where recall that $\bx = \by_s \sqcup (j,x_1) \sqcup \dots \sqcup (j,x_n)$, and we write
\[
\gamma_s = \sum_{x_{ia} \text{ entry of } \by_s} \sum_{t=1}^n \left(\delta^{x_t}_{x_{ia}q^{d_{ij}}} - \delta_i^j \delta_{x_{ia}}^{x_t} \right)
\]
Therefore, the isomorphism \eqref{eqn:iso simple} induces an injective map
\begin{equation}
\label{eqn:map map}
\iota : L(\psi_s)_x^{\geq d} \hookrightarrow \frac {L(\bpsi)_{\bx}^{\geq d+d_s+\gamma_s} \cap V_s}{L(\bpsi)_{\bx}^{\geq d+d_s+\gamma_s} \cap V_{s-1}}
\end{equation}
However, it is elementary to show that
\[
\gamma_s = \frac {\tau(\bpsi)_{\bx}-\tau(\bpsi)_{\by_s} - \tau(\psi_s)_x}2
\]
so $\iota$ is the sought-for map \eqref{eqn:iso restrict 2}, for $\alpha_s = 2d_s - \tau(\bpsi)_{\by_s}$. It remains to show that $\iota$ is surjective. Assume for the purpose of contradiction that there is an element
\begin{equation}
\label{eqn:formula 1}
E*F_s \in L(\bpsi)_{\bx}^{\geq d+d_s+\gamma_s} \cap V_s
\end{equation}
whose image under \eqref{eqn:iso simple} comes from some
\[
E \in L(\psi_s)_x \backslash L(\psi_s)_x^{\geq d}
\]
By \eqref{eqn:iso dual 3}, there exists 
\[
E' \in L(\psi_s)_x^{> \tau(\psi_s)_x-d}
\]
such that $(E,E')_x \neq 0$; by analogy with \eqref{eqn:formula 1}, we have
\begin{equation}
\label{eqn:formula 2}
E'*F'_s \in L(\bpsi)_{\bx}^{> \tau(\psi_s)_x-d+\tau(\bpsi)_{\by_s} - d_s+\gamma_s}
\end{equation}
Claim \ref{claim:pairing} then implies that $(E*F_s, E'* F_s')_{\bx} \neq 0$, which is impossible due to the upper exponents in formulas \eqref{eqn:formula 1} and \eqref{eqn:formula 2} adding up to more than $\tau(\bpsi)_{\bx}$.

\medskip 

\noindent It remains to prove Claim~\ref{claim:pairing}. By Proposition~\ref{prop:vs}, it suffices to take 
\[
E' = f_{j,x_1,d_1}^{(x_2,\dots,x_n)} * \dots * f_{j,x_{n-1},d_{n-1}}^{(x_n)} * f_{j,x_n,d_n}^{\varnothing}
\]
for an arbitrary ordering $x_1,\dots,x_n$ of $x$ and arbitrary $d_1,\dots,d_n \geq 0$. The contravariance \eqref{eqn:contravariance 1} implies that the left-hand side of \eqref{eqn:claim pairing} is equal to
\begin{equation}
\label{eqn:formula 3}
e_{j,x_n,d_n}^{(x_n)} \circ e_{j,x_{n-1},d_{n-1}}^{(x_{n-1},x_n)} \circ \dots \circ e_{j,x_1,d_1}^{(x_1,x_2,\dots,x_n)}  (E)
\end{equation}
with the action being taken in the simple $U_{q_j}(L\fsl_2)$-module $L(\psi_s)$. On the other hand, the same contravariance implies that the right-hand side of \eqref{eqn:claim pairing} is equal to 
\[
\Big( e_{j,x_n,d_n}^{(x_n)} \circ e_{j,x_{n-1},d_{n-1}}^{(x_{n-1},x_n)} \circ \dots \circ e_{j,x_1,d_1}^{(x_1,x_2,\dots,x_n)} (E * F_s), F_s' \Big)_{\by_s}
\]
with the action being taken in the $U_q(L\fg)$-module $L(\bpsi)$. However, the facts that $e_{j,d}(F_s) \in V_{s-1}, \forall d \in \BZ$ and that $F_s'$ pairs trivially with anything in $V_{s-1}$ imply that the only non-zero terms in the above expression can come from
\[
\Big( e_{j,x_n,d_n}^{(x_n)} \circ e_{j,x_{n-1},d_{n-1}}^{(x_{n-1},x_n)} \circ \dots \circ e_{j,x_1,d_1}^{(x_1,x_2,\dots,x_n)} (E) \Big) \cdot (F_s,F_s')_{\by_s}
\]
which matches \eqref{eqn:formula 3}. \end{proof}

\bigskip 

\section{Proving Axiom $3'$}
\label{sec:3}

\medskip 

\subsection{Standard modules}
\label{sub:standard}

In what follows, we will construct standard modules for $\UU$ using shuffle algebras. It would be interesting to relate our construction to the monoidal Jantzen filtration defined using $R$-matrices in \cite{FH}, and with the geometric construction of standard modules via Nakajima quiver varieties in \cite{Na 1}. We will work over 
\[
R = \BC[[\varepsilon]]
\]
Consider any collection of loop weights
\begin{equation}
\label{eqn:psi 1 to N}
\bpsi^1,\dots,\bpsi^N \in \mathscr{P}^I
\end{equation}
and fix generic complex numbers $\lambda_1,\dots,\lambda_N \in \BC$. Define the $R$-valued loop weight
\begin{equation}
\label{eqn:tilde psi}
\widetilde{\bpsi}(y) = \bpsi^1 \left( \frac {y}{1+\varepsilon \lambda_1} \right) \dots \bpsi^N \left( \frac {y}{1+\varepsilon \lambda_N} \right)
\end{equation}
which is an $\varepsilon$-deformation of 
\begin{equation}
\label{eqn:psi}
\bpsi = \bpsi^1 \dots \bpsi^N
\end{equation}

\medskip 

\begin{definition}
\label{def:standard}

Let $\CS_R^- = \CS^- \otimes R$. For arbitrary $\widetilde{\bpsi}$ as in \eqref{eqn:tilde psi}, let 
\begin{equation}
\label{eqn:j r}
J(\widetilde{\bpsi})_R \subseteq \CS^-_R
\end{equation} 
be the set of all elements $F \in \CS^-_R$ which satisfy the property
\begin{equation}
\label{eqn:j w}
\int_{z_1} \dots \int_{z_n} \frac {F (z_1,\dots,z_n)z_1^{d_1}\dots z_n^{d_n}}{\prod_{1\leq a < b \leq n} \zeta_{i_bi_a} \left(\frac {z_b}{z_a} \right)} \prod_{a=1}^n \widetilde{\psi}_{i_a}(z_a) = 0 
\end{equation}
for all $i_1,\dots,i_n \in I$ and all $d_1,\dots,d_n \in \BZ$. 

\end{definition} 

\medskip 

\noindent By analogy with Theorem~\ref{thm:simple}, we have the following (let $\UU_R = \UU \otimes R$).

\medskip 

\begin{theorem}
\label{thm:standard} 

For arbitrary $\widetilde{\bpsi}$ as in \eqref{eqn:tilde psi}, we have an action
\begin{equation}
\label{eqn:standard module}
\UU_R \curvearrowright M(\widetilde{\bpsi})_R
\end{equation}
where
\begin{equation}
\label{eqn:quotient standard}
M(\widetilde{\bpsi})_R = \CS^-_R \Big/ J(\widetilde{\bpsi})_R
\end{equation}
\end{theorem}

\medskip 

\noindent For any $\bn \in \nn$, condition \eqref{eqn:j w} for $F \in \CS_{-\bn,R} = \CS_{-\bn} \otimes R$ is equivalent to requiring that $F$ lie in the joint kernel of finitely many $R$-linear maps
\[
\Big\{ \Lambda_i : \CS_{-\bn,R} \rightarrow R \Big\}_{i \in \{1,\dots,m\}}
\]
(a priori, the residues that compute \eqref{eqn:j w} might take values in $K = \BC((\varepsilon))$, but we may multiply them by an appropriate power of $\varepsilon$ without affecting whether or not these residues vanish). Therefore, we conclude that every direct summand of \eqref{eqn:quotient standard}
\[
M(\widetilde{\bpsi})_{\bn,R} = \CS_{-\bn,R} \Big/ \left( \text{Ker } \Lambda_1 \cap \dots \cap \text{Ker } \Lambda_m \right)
\]
is isomorphic to an $R$-submodule of $R^m$. As such, the quotient above is a finitely-generated free module for any $\bn \in \nn$. The following is therefore immediate.

\medskip 

\begin{lemma}
\label{lem:standard}

For any $\widetilde{\bpsi}$ as in \eqref{eqn:tilde psi}, the central fiber
\begin{equation}
\label{eqn:quotient standard 2}
M(\widetilde{\bpsi}) = M(\widetilde{\bpsi})_R \Big |_{\varepsilon = 0}
\end{equation} 
inherits a $\UU$-module structure from \eqref{eqn:standard module}
\begin{equation}
\label{eqn:standard module 2}
\UU \curvearrowright M(\widetilde{\bpsi})
\end{equation} 
called a \emph{standard module}. For any $\bn \in \nn$, 
\[
M(\widetilde{\bpsi})_{\bn} = M(\widetilde{\bpsi})_{\bn,R} \Big|_{\varepsilon=0}
\] 
is finite-dimensional.

\end{lemma} 

\medskip 

\noindent Explicitly, if we define
\[
J(\widetilde{\bpsi}) \subseteq \CS^-
\]
as the image of the homomorphism
\begin{equation}
\label{eqn:image of linear map}
J(\widetilde{\bpsi})_R \Big|_{\varepsilon=0} \rightarrow \CS^-_R \Big|_{\varepsilon=0}
\end{equation}
induced by \eqref{eqn:j r}, then we have 
\begin{equation}
\label{eqn:standard as quotient}
M(\widetilde{\bpsi}) = \CS^- \Big/  J(\widetilde{\bpsi})
\end{equation}

\medskip 

\subsection{Relationship to simple modules} 
\label{sub:relationship}

We will now present, in shuffle algebra language, the relationship between standard modules and simple modules.

\begin{proposition}
\label{prop:head}

For any $\widetilde{\bpsi}$ as in \eqref{eqn:tilde psi}, we have 
\[
J(\widetilde{\bpsi}) \ \subseteq \ J(\bpsi)
\]
which induces a surjective map of $\UU$-modules
\begin{equation}
\label{eqn:map of modules}
M(\widetilde{\bpsi}) \twoheadrightarrow L(\bpsi)
\end{equation}

\end{proposition}

\medskip

\begin{proof} By the definition of $J(\widetilde{\bpsi})$ as the image of the linear map \eqref{eqn:image of linear map}, it consists of all Laurent polynomials $\bar{F}$ which are the $\varepsilon=0$ specialization of some $F$ for which \eqref{eqn:j w} holds. Since specialization commutes with $\int_z = \text{Res}_{z=0} - \text{Res}_{z = \infty}$, we conclude that the aforementioned $\bar{F}$ satisfies the analogue of \eqref{eqn:j w} with
\[
\widetilde{\bpsi}(z) \text{ replaced by its }\varepsilon=0\text{ specialization } \bpsi(z)
\]
The latter property is precisely that of $\bar{F} \in J(\bpsi)$. The fact that the induced map \eqref{eqn:map of modules} is one of $\UU$-modules is an immediate consequence of the fact that the formulas in the three bullets of Theorem~\ref{thm:simple} all commute with specialization at $\varepsilon=0$. \end{proof}

\medskip 

\subsection{Generalized eigenspaces}
\label{sub:generalized eigenspaces}

By analogy with \eqref{eqn:eigenspace}, we have a decomposition
\begin{equation}
\label{eqn:eigenspace standard r}
M(\widetilde{\bpsi})_{\bn,R}  = \bigoplus_{\bx \in \CQ_{\bn}} M(\widetilde{\bpsi})_{\bx,R}
\end{equation}
where
\begin{equation}
\label{eqn:eigenspace standard rr}
M(\widetilde{\bpsi})_{\bx,R} = \CS_{-\bn,R} \Big/ J(\widetilde{\bpsi})_{\bx,R}
\end{equation}
and $J(\widetilde{\bpsi})_{\bx,R}$ is the set of all $F \in \CS_{-\bn,R}$ such that
\begin{equation}
\label{eqn:j x r}
\underset{z_n = x_n(1+\varepsilon \lambda_{\rho_n})}{\text{Res}} \dots \underset{z_1 = x_1(1+\varepsilon \lambda_{\rho_1})}{\text{Res}} \frac {F (z_1,\dots,z_n)z_1^{d_1}\dots z_n^{d_n}}{\prod_{1\leq a < b \leq n} \zeta_{i_bi_a} \left(\frac {z_b}{z_a} \right)} \prod_{a=1}^n \widetilde{\psi}_{i_a}(z_a) = 0 
\end{equation}
for all orderings $i_1,\dots,i_n$ of $\bn$, all compatible orderings $x_1,\dots,x_n$ of $\bx$, all integers $d_1,\dots,d_n$, and all $\rho_1,\dots,\rho_n \in \{1,\dots,N\}$. The direct sum decomposition \eqref{eqn:eigenspace standard r} holds because the quotients \eqref{eqn:eigenspace standard rr} are supported on pairwise disjoint subvarieties of 
\[
\text{Spec} \left( R[z_{ia}^{\pm 1}]^{\text{sym}}_{i \in I, a \in \{1,\dots,n_i\}} \right)
\]
However, because the numbers $\lambda_1,\dots,\lambda_N$ are generic, the integrand in \eqref{eqn:j x r} does not have any poles involving $z_a$ and $z_b$ if $\rho_a \neq \rho_b$. Since our residue vanishing conditions are always stated for all $d_1,\dots,d_n$, we may always multiply the integrand by a rational function which does not vanish at the given residues. This allows us to change the order of the contours so that $\rho_1 \geq \dots \geq \rho_n$. In other words, we have
\begin{equation}
\label{eqn:functional criterion}
J(\widetilde{\bpsi})_{\bx,R} = \bigcap_{n^1+\dots+n^N=n} \bigcap_{(x_a,i_a,d_a)_{1 \leq a \leq n} \subset \BC^* \times I \times \BZ} \text{Ker }\Lambda_{(x_a,i_a,d_a)_{1 \leq a \leq n}}^{n^1,\dots,n^N}
\end{equation}
where $\Lambda_{(x_a,i_a,d_a)_{1 \leq a \leq n}}^{n^1,\dots,n^N}(F)$ is defined by
\[
\underset{z_n = x_n(1+\varepsilon \lambda_1)}{\text{Res}} \dots \underset{z_{n-n^1+1} = x_{n-n^1+1}(1+\varepsilon \lambda_1)}{\text{Res}} \dots \underset{z_{n^N} = x_{n^N}(1+\varepsilon \lambda_N)}{\text{Res}} \dots \underset{z_1 = x_1(1+\varepsilon \lambda_N)}{\text{Res}}
\]
\begin{equation}
\label{eqn:functional definition}
\frac {F (z_1,\dots,z_n)z_1^{d_1}\dots z_n^{d_n}}{\prod_{1\leq a < b \leq n} \zeta_{i_bi_a} \left(\frac {z_b}{z_a} \right)} \prod_{a=1}^n \widetilde{\psi}_{i_a}(z_a)
\end{equation} 
By taking the quotient of \eqref{eqn:eigenspace standard r} by $\varepsilon$, we obtain a direct sum decomposition
\begin{equation}
\label{eqn:eigenspace standard}
M(\widetilde{\bpsi})_{\bn}  = \bigoplus_{\bx \in \CQ_{\bn}} M(\widetilde{\bpsi})_{\bx}
\end{equation}
One might be tempted to refine the decomposition \eqref{eqn:eigenspace standard r} by specifying exactly how many of the components of $\bx$ lie in $\CQ(1+\varepsilon \lambda_1)$, \dots, $\CQ(1+\varepsilon \lambda_N)$ separately. This does not produce a direct sum of $R$-modules, but it does so when tensoring with $K = \BC((\varepsilon))$. Specifically, define
\[
M(\widetilde{\bpsi})_K = M(\widetilde{\bpsi})_R \otimes_R K
\]
which is a module over $\UU_K = \UU \otimes K$ by analogy with Lemma~\ref{lem:standard}. Then we have the following direct sum decomposition
\begin{equation}
\label{eqn:eigenspace standard k}
M(\widetilde{\bpsi})_{\bn,K}  = \mathop{\bigoplus_{\bn^1+\dots+\bn^N = \bn}}_{\bx^1 \in \CQ_{\bn^1}, \dots, \bx^N \in \CQ_{\bn^N}} M(\widetilde{\bpsi})_{\bx^1,\dots,\bx^N,K}
\end{equation}
Above, we set
\[
M(\widetilde{\bpsi})_{\bx^1,\dots,\bx^N,K} = \CS_{-\bn,K} \Big/ J(\widetilde{\bpsi})_{\bx^1,\dots,\bx^N,K}
\] 
where $\CS_{-\bn,K} = \CS_{-\bn} \otimes K$ and $J(\widetilde{\bpsi})_{\bx^1,\dots,\bx^N,K}$ is the set of all $F \in \CS_{-\bn,K}$ such that
\begin{equation}
\label{eqn:j x k}
\underset{z_n = x_n(1+\varepsilon \lambda_{\rho_n})}{\text{Res}} \dots \underset{z_1 = x_1(1+\varepsilon \lambda_{\rho_1})}{\text{Res}} \frac {F (z_1,\dots,z_n)z_1^{d_1}\dots z_n^{d_n}}{\prod_{1\leq a < b \leq n} \zeta_{i_bi_a} \left(\frac {z_b}{z_a} \right)} \prod_{a=1}^n \widetilde{\psi}_{i_a}(z_a) = 0 
\end{equation}
for all orderings $i_1,\dots,i_n$ of $\bn$, all $d_1,\dots,d_n \in \BZ$, and all 
\begin{align*} 
&x_1,\dots,x_n \in \CQ \\
&\rho_1,\dots,\rho_n \in \{1,\dots,N\}
\end{align*}
such that for all $t \in \{1,\dots,N\}$, we have the equality of $I$-colored multisets $\bx^t = \{x_a|\rho_a = t\}$. The finer decomposition \eqref{eqn:eigenspace standard k} holds because the quotients in the right-hand side are all supported on 
 disjoint subvarieties of 
\[
\text{Spec} \left( K[z_{ia}^{\pm 1}]^{\text{sym}}_{i \in I, a \in \{1,\dots,n_i\}} \right)
\]
though they would not be disjoint if replacing $K$ by $R$. 

\medskip 

\begin{proposition}
\label{prop:tensor product}

For any $\widetilde{\bpsi}$ as in \eqref{eqn:tilde psi}, we have a vector space isomorphism 
\begin{equation}
\label{eqn:tensor product}
M(\widetilde{\bpsi})_{\bx^1,\dots,\bx^N,K} \xrightarrow{\sim} L(\bpsi^1)_{\bx^1} \otimes \dots \otimes L(\bpsi^N)_{\bx^N} \otimes K
\end{equation}
for all $\bx^1 \in \CQ_{\bn^1},\dots,\bx^N \in \CQ_{\bn^N}$. By combining \eqref{eqn:eigenspace standard k} and \eqref{eqn:tensor product}, we conclude that
\begin{equation}
\label{eqn:tensor product 2}	
M(\widetilde{\bpsi})_{K} \cong L(\bpsi^1) \otimes \dots \otimes L(\bpsi^N) \otimes K
\end{equation}

\end{proposition}

\medskip 

\begin{proof} Recall condition \eqref{eqn:j x k}, which determines when $F \in \CS^-_K = \CS^- \otimes K$ lies in 
\[
J(\widetilde{\bpsi})_{\bx^1,\dots,\bx^N,K}
\]
If we have indices $a < b$ such that $\rho_a \neq \rho_b$, then the denominator of \eqref{eqn:j x k} does not have a pole at $z_a = x_a(1+\varepsilon\lambda_{\rho_a})$, $z_b = x_b(1+\varepsilon\lambda_{\rho_b})$. Therefore, we can change the order of the residues in \eqref{eqn:j x k} such that all the variables $z_a$ with $\rho_a = 1$ come first, $\dots$, all the variables $z_b$ with $\rho_b = N$ come last. Moreover, the expression
\[
\zeta_{i_bi_a} \left(\frac {z_b}{z_a} \right) 
\]
is a unit in $K$ at $z_a = x_a(1+\varepsilon\lambda_{\rho_a})$, $z_b = x_b(1+\varepsilon\lambda_{\rho_b})$, and so can be omitted from the residue \eqref{eqn:j x k}. The same is true of
\[
\frac {\widetilde{\psi}_{i_a}(z_a)}{\psi^{\rho_a}_{i_a}\left( \frac {z_a}{1+\varepsilon\lambda_{\rho_a}} \right)} = \prod_{t \in \{1,\dots,\rho_a-1,\rho_a+1,\dots,N\}} \psi^t_{i_a}\left(\frac {z_a}{1+\varepsilon \lambda_t} \right)
\]
Thus, $J(\bpsi^1,\dots,\bpsi^N)_{K,\bx^1,\dots,\bx^N}$ is the set of all $F \in \CS^-_K$ such that
\begin{equation}
\label{eqn:j x kk}
\underset{z_n = x_n(1+\varepsilon \lambda_N)}{\text{Res}} \dots \underset{z_{n-n_N+1} = x_{n-n_N+1}(1+\varepsilon \lambda_N)}{\text{Res}} \dots \underset{z_{n_1} = x_{n_1}(1+\varepsilon \lambda_1)}{\text{Res}} \dots \underset{z_1 = x_1(1+\varepsilon \lambda_1)}{\text{Res}} 
\end{equation}
\[
F(z_1,\dots,z_n)z_1^{d_1}\dots z_n^{d_n} \frac {\prod_{a=1}^{n_1} \psi^1_{i_a} \left( \frac {z_a}{1+\varepsilon\lambda_1} \right)}{\prod_{1\leq a < b \leq n_1} \zeta_{i_bi_a} \left(\frac {z_b}{z_a} \right)} \cdots \frac {\prod_{a=n-n_N+1}^{n} \psi^N_{i_a}\left( \frac {z_a}{1+\varepsilon\lambda_N} \right)}{\prod_{n-n_N+1\leq a < b \leq n} \zeta_{i_bi_a} \left(\frac {z_b}{z_a} \right)}  = 0 
\]
If we consider the assignment
\begin{equation}
\label{eqn:assignment}
F \leadsto F_1 \otimes \dots \otimes F_N
\end{equation}
(with a sum implied in the right-hand side) induced by
\[
F(z_1,\dots,z_n) = F_1\left(\frac {z_1}{1+\varepsilon\lambda_1},\dots,\frac {z_{n_1}}{1+\varepsilon\lambda_1} \right) \otimes \dots \otimes F_N \left( \frac {z_{n-n_N+1}}{1+\varepsilon\lambda_N},\dots, \frac {z_n}{1+\varepsilon\lambda_N} \right)
\]
then the discussion above implies that the condition $F \in J(\widetilde{\bpsi})_{\bx^1,\dots,\bx^N,K}$ is manifestly the same as the condition
\[
F_1 \otimes \dots \otimes F_N \in \left( J(\bpsi^1)_{\bx^1} \otimes \dots \otimes \CS_{-\bn^N} + \dots + \CS_{-\bn^1} \otimes \dots \otimes J(\bpsi^N)_{\bx^N} \right) \otimes K
\]
Therefore, the assignment \eqref{eqn:assignment} induces an injective map \eqref{eqn:tensor product}. To prove that it is surjective, we start by observing that one does not have a surjective map
\[
\CS_{-\bn,K} \rightarrow \CS_{-\bn^1,K} \otimes \dots \otimes \CS_{-\bn^N,K}
\]
due to the LHS involving functions that are symmetric with respect to a larger group than the RHS. However, the assignment induced by \eqref{eqn:assignment} on any finite-dimensional quotient supported at $\bx$ is indeed surjective, due to the analogue of the argument already given in Proposition~\ref{prop:jets}. \end{proof}

\medskip

\subsection{The filtration on standard modules}
\label{sub:filtration standard}

Let us recall the filtration by order of vanishing \eqref{eqn:filtration shuffle}, for any $\bx \in \CQ_{\bn}$. We may extend it to a filtration
\[
\CS_{-\bn,R} = \CS_{-\bn,R}^{\geq 0} \supseteq \CS_{-\bn,R}^{\geq 1} \supseteq \CS_{-\bn,R}^{\geq 2} \supseteq \dots
\]
by order of vanishing at $z_a=x_a$ (with respect to an arbitrary ordering $z_1,\dots,z_n$ of the variables of shuffle elements, and a compatible ordering $x_1,\dots,x_n$ of the entries of $\bx$) and $\varepsilon = 0$. The same filtration could equally well be defined by replacing vanishing at $x_1,\dots,x_n$ by vanishing at 
\[
x_1(1+\varepsilon\lambda_{\rho_1}),\dots,x_n(1+\varepsilon\lambda_{\rho_n})
\]
for any ordering $x_1,\dots,x_n$ of $\bx$ and any $\rho_1,\dots,\rho_n \in \{1,\dots,N\}$. By analogy with the filtration \eqref{eqn:filtration simple}, we obtain induced filtrations on standard modules:
\begin{equation}
\label{eqn:filtration standard r}
M(\widetilde{\bpsi})_{\bx,R}^{\geq 0} \supseteq M(\widetilde{\bpsi})_{\bx,R}^{\geq 1} \supseteq M(\widetilde{\bpsi})_{\bx,R}^{\geq 2} \supseteq \dots 
\end{equation}
and 
\begin{equation}
\label{eqn:filtration standard}
M(\widetilde{\bpsi})_{\bx}^{\geq 0} \supseteq M(\widetilde{\bpsi})_{\bx}^{\geq 1} \supseteq M(\widetilde{\bpsi})_{\bx}^{\geq 2} \supseteq \dots \supseteq 0
\end{equation} 
Specifically, the $d$-th part of the filtration \eqref{eqn:filtration standard} is the image of $\CS^{\geq d}_{-\bn}$ under the quotient map \eqref{eqn:standard as quotient}. We denote the associated graded vector spaces by
\[
M(\widetilde{\bpsi})_{\bx,R}^d = \frac {M(\widetilde{\bpsi})_{\bx,R}^{\geq d}}{M(\widetilde{\bpsi})_{\bx,R}^{\geq d+1}} \qquad \text{and} \qquad M(\widetilde{\bpsi})_{\bx}^d = \frac {M(\widetilde{\bpsi})_{\bx}^{\geq d}}{M(\widetilde{\bpsi})_{\bx}^{\geq d+1}}
\]
respectively. This allows us to define the $q,t$-character of standard modules as
\begin{equation}
\label{eqn:q,t standard}
\chi_{q,t}^{\text{shuf}}( M(\widetilde{\bpsi}) ) = [\bpsi] \sum_{d \geq 0} \sum_{\bx \in \CQ} \dim_{\BC} \left(M(\widetilde{\bpsi})^{d}_{\bx}\right) t^{\tau(\bpsi)_{\bx}-2d} \prod_{i \in I} A_{i,x_{i1}}^{-1} \dots A_{i,x_{in_i}}^{-1}
\end{equation} 
with $\tau(\bpsi)_{\bx}$ defined in \eqref{eqn:tau} and $\bpsi$ defined in \eqref{eqn:psi}.

\medskip 

\subsection{Refined tensor product decompositions}
\label{sub:refined}

For the remainder of the present paper, we fix arbitrary sequences
\begin{equation}
\label{eqn:sequences}
i_1,\dots,i_N \in I \qquad \text{and} \qquad k_1 \leq \dots \leq k_N \in \BZ 
\end{equation}
and replace the general loop weights \eqref{eqn:psi 1 to N} by the fundamental loop weights
\begin{equation}
\label{eqn:fundamental psi}
\bpsi^{t} = Y_{i_{t},q^{k_{t}}}
\end{equation}
for all $t \in \{1,\dots,N\}$. Explicitly, the deformed loop weight is given by
\begin{equation}
\label{eqn:particular psi}
\widetilde{\bpsi} = \left( \mathop{\prod_{1 \leq t \leq N}}_{i_t = j} \frac {y q^{d_j} - q^{k_{t}} (1+\varepsilon \lambda_t)}{y - q^{k_{t}+d_j} (1+\varepsilon \lambda_t)}  \right)_{j \in I}
\end{equation}
Let us write $L(\bpsi)_R = L(\bpsi) \otimes R$, and extend the filtration \eqref{eqn:filtration simple} to the generalized eigenspaces of $L(\bpsi)_R$ by including vanishing with respect to $\varepsilon$.

\medskip 

\begin{proposition} 
\label{prop:tensor product strong}

For any $\widetilde{\bpsi}$ as in \eqref{eqn:particular psi} and any $\bx \in \CQ_{\bn}$, there is a filtration 
\begin{equation}
\label{eqn:again filtration}
0 = V_0 \subseteq V_1 \subseteq \dots \subseteq V_{m-1} \subseteq V_m = M(\widetilde{\bpsi})_{\bx,R} 
\end{equation}
of $R$-modules with the following properties. To any $\ell \in \{1,\dots,m\}$, we associate a unique partition $\bx = \bx^1 \sqcup \dots \sqcup \bx^N$ such that
\begin{equation}
\label{eqn:filtered iso 1}
L(\bpsi^1)_{\bx^1,R} \underset{R}\otimes \dots \underset{R}\otimes L(\bpsi^N)_{\bx^N,R} \cong \frac {V_{\ell}}{V_{\ell-1}}
\end{equation}
Moreover, the isomorphism above interacts with the filtration \eqref{eqn:filtration standard} by sending
\begin{equation}
\label{eqn:filtered iso 2}
\left( L(\bpsi^1)_{\bx^1,R} \underset{R}\otimes \dots \underset{R}\otimes L(\bpsi^N)_{\bx^N,R} \right)^{\geq d}  \xrightarrow{\sim} \frac {V_{\ell} \cap M(\widetilde{\bpsi})_{\bx,R}^{\geq d+\sigma(\widetilde{\bpsi})_{\bx^1,\dots,\bx^N}}} {V_{\ell-1} \cap M(\widetilde{\bpsi})_{\bx,R}^{\geq d+\sigma(\widetilde{\bpsi})_{\bx^1,\dots,\bx^N}}}
\end{equation}
for any $d \geq 0$, where we write
\begin{equation}
\label{eqn:sigma}
\sigma(\widetilde{\bpsi})_{\bx^1,\dots,\bx^N} = \sum_{1 \leq s < t \leq N} 
\end{equation} 
\[
\left[\sum_{i,j \in I} \mathop{\sum_{n_i^1+\dots+n_i^{s-1} < a \leq n_i^1+\dots+n_i^{s}}}_{n_j^1+\dots+n_j^{t-1} < b \leq n_j^1+\dots+n_j^{t}} \left(\delta_{x_{jb}q^{d_{ij}}}^{x_{ia}} - \delta_i^j \delta_{x_{jb}}^{x_{ia}} \right) - \sum_{j \in I} \sum_{b = n_j^1+\dots+n_j^{t-1}+1}^{n_j^1+\dots+n_j^{t}} \emph{ord}_{x_{jb}}(\psi_j^s)\right]
\]
and write the coordinates of $\bx^s$ as $\{x_{i,n_i^1+\dots+n_i^{s-1}+1},\dots,x_{i,n_i^1+\dots+n_i^{s}}\}$, $\forall s$. 

\end{proposition}

\medskip 

\begin{proof} Note that $\sigma(\widetilde{\bpsi})_{\bx^1,\dots,\bx^N}$ is the order of vanishing of the rational function 
\[
\prod_{1 \leq s < t \leq N} \left[ \prod_{i,j \in I} \mathop{\prod_{n_i^1+\dots+n_i^{s-1} < a \leq n_i^1+\dots+n_i^{s}}}_{n_j^1+\dots+n_j^{t-1} < b \leq n_j^1+\dots+n_j^{t}} \zeta_{ji} \left( \frac {z_{jb}}{z_{ia}} \right) \prod_{j \in I} \prod_{b = n_j^1+\dots+n_j^{t-1}+1}^{n_j^1+\dots+n_j^{t}} \frac 1{\psi_j^s(z_{jb})} \right]
\]
when $\varepsilon = 0$ and when the $z_{ia}$ are set equal to the entries of $\bx^1 \sqcup \dots \sqcup \bx^N$. As a consequence of \cite[Theorem 4.1 and Lemma 6.1]{FM}, the $q$-character of $Y_{i,q^k}$ satisfies
\[
\chi_q(L(Y_{i,q^k})) \in Y_{i,q^k}\left(1 + A^{-1}_{i,q^{k+d_i}} \BC [A_{j,q^{\ell+d_j}}^{-1}]_{j \in I, \ell > k} \right) 
\]
Because $k_s \leq k_t$ for any $1 \leq s < t \leq N$, this implies that the numerator of $\psi_j^s(y)$ does not vanish at any entry of $\bx^t$. Therefore, we have
\begin{equation}
\label{eqn:sigma order}
\sigma(\widetilde{\bpsi})_{\bx^1,\dots,\bx^N} = \text{ord}_{z_{ia}=x_{ia}, \varepsilon=0} \left( \Sigma(\widetilde{\bpsi})_{\bx^1,\dots,\bx^N} \right) 
\end{equation}
where
\begin{equation}
\label{eqn:big sigma}
\Sigma(\widetilde{\bpsi})_{\bx^1,\dots,\bx^N} = \prod_{1 \leq s < t \leq N} 
\end{equation}
\[
\left[\prod_{i,j \in I}  \mathop{\prod_{n_i^1+\dots+n_i^{s-1} < a \leq n_i^1+\dots+n_i^{s}}}_{n_j^1+\dots+n_j^{t-1} < b \leq n_j^1+\dots+n_j^{t}} \zeta_{ji} \left( \frac {z_{jb}}{z_{ia}} \right) \cdot \prod_{b = n_{i_s}^1+\dots+n_{i_s}^{t-1}+1}^{n_{i_s}^1+\dots+n_{i_s}^{t}} \left( z_{i_sb} - q^{k_s+d_{i_s}}  (1+\varepsilon \lambda_s) \right) \right]
\]
Let us now define the filtration \eqref{eqn:again filtration}. Let $S$ be the set of partitions
\begin{equation}
\label{eqn:partition}
\bx = \bx^1 \sqcup \dots \sqcup \bx^N
\end{equation}
and let $m$ be its cardinality. To such a partition we associate the composition
\begin{equation}
\label{eqn:partition number}
n = n^1+\dots+n^N
\end{equation}
where $n^s$ is the total number of entries of $\bx^s$, $\forall s$. We consider the preorder on $S$
\begin{equation}
\label{eqn:inequality partition}
(\bx^1, \dots, \bx^N) \leq ({\bx'}^1, \dots, {\bx'}^N) 
\end{equation}
if the associated compositions $(n^1,\dots,n^N)$ and $({n'}^1,\dots,{n'}^N)$ satisfy
\begin{equation}
\label{eqn:inequality partition number}
n^s+\dots+n^N \leq {n'}^s+\dots+{n'}^N, \quad \forall s \in \{1,\dots,N\}
\end{equation}
Fix any total order on $S$ which refines \eqref{eqn:inequality partition}. With this in mind, for any $\ell \in \{1,\dots,m\}$ consider the partition $(\bx^1, \dots, \bx^N)$ which is $\ell$-th smallest in the total order, and let $n = n^1+\dots+n^N$ be its associated composition. Then we define
\[
V_{\ell} = \left( \bigcap_{(\bx^1, \dots, \bx^N) \leq ({\bx'}^1, \dots, {\bx'}^N) } \bigcap_{i_1,\dots,i_n \in I}^{d_1,\dots,d_n \in \BZ} \text{Ker } \Lambda_{(x_a,i_a,d_a)_{1 \leq a \leq n}}^{{n'}^1,\dots,{n'}^N} \right) \Big/ J(\widetilde{\bpsi})_{\bx,R}
\]
where the $\Lambda$ maps were defined in \eqref{eqn:functional criterion}, and each of their appearances in the formula above entails that $(x_1,\dots,x_{{n'}^N})$ is an ordering of $\bx^N$, $\dots$, $(x_{n-{n'}^1+1},\dots,x_n)$ is an ordering of $\bx^1$. We claim that the map
\begin{equation}
\label{eqn:map in proof}
\iota : L(\bpsi^1)_{\bx^1,R} \underset{R}\otimes \dots \underset{R}\otimes L(\bpsi^N)_{\bx^N,R} \longrightarrow \frac {V_{\ell}}{V_{\ell-1}}
\end{equation}
\[
\bigotimes_{s=1}^N F_s \left( z_{ia} \right)_{i \in I, 1 \leq a \leq n_i^{s}} \mapsto \widetilde{F} \prod_{s=1}^N  \frac 1{\bn^s!}
\]
where
\begin{equation}
\label{eqn:widetilde f}
\widetilde{F} = \text{Sym} \left[ \prod_{s=1}^N F_s \left( \frac {z_{ia}}{1+\varepsilon\lambda_s} \right)_{i \in I, n_i^1+\dots+n_i^{s-1} < a \leq n_i^1 + \dots + n_i^s} \cdot \Sigma(\widetilde{\bpsi})_{\bx^1,\dots,\bx^N} \right]
\end{equation}
satisfies the properties required in Proposition~\ref{prop:tensor product strong}. If we wish to calculate
\begin{equation}
\label{eqn:lambda}
\Lambda_{(x_a,i_a,d_a)_{1 \leq a \leq n}}^{{n'}^1,\dots,{n'}^N} (\widetilde{F})
\end{equation}
the right-most linear factors on the second line of \eqref{eqn:big sigma} force the following statements to hold:

\medskip 

\begin{itemize}[leftmargin=*]
	
\item the poles in the variables of $F_N$ lie in $q^{\BZ} (1+\varepsilon \lambda_N)$, 

\medskip 

\item the poles in the variables of $F_{N-1}$ lie in $q^{\BZ} (1+\varepsilon \lambda_{N-1}) \sqcup q^{\BZ} (1+\varepsilon \lambda_N)$, 

\medskip 

\item \dots 

\medskip 

\item the poles in the variables of $F_1$ lie in $q^{\BZ} (1+\varepsilon \lambda_1) \sqcup \dots \sqcup q^{\BZ} (1+\varepsilon \lambda_N)$, 

\end{itemize} 

\medskip 

\noindent Therefore, expression \eqref{eqn:lambda} can be non-zero only if \eqref{eqn:inequality partition number} holds, and so
\[
\widetilde{F} \in V_{\ell}
\]
Moreover, when $(n^1,\dots,n^N) = ({n'}^1,\dots,{n'}^N)$, expression \eqref{eqn:lambda} is equal to
\[
\underset{z_n = x_n(1+\varepsilon \lambda_1)}{\text{Res}} \dots \underset{z_{n-n^1+1} = x_{n-n^1+1}(1+\varepsilon \lambda_1)}{\text{Res}} \dots \underset{z_{n^N} = x_{n^N}(1+\varepsilon \lambda_N)}{\text{Res}} \dots \underset{z_1 = x_1(1+\varepsilon \lambda_N)}{\text{Res}}
\]
\begin{equation}
\label{eqn:product of residues}
z_1^{d_1} \dots z_n^{d_n} \prod_{s=1}^N  \frac {F_s \left( \frac {z_a}{1+\varepsilon\lambda_s} \right)_{1 \leq a \leq n, \rho_a = s} \prod_{1 \leq a \leq n, \rho_a = s} \psi_{i_a}^s \left( \frac {z_a}{1+\varepsilon\lambda_s} \right)}{\prod_{1 \leq a < b \leq n, \rho_a = \rho_b = s} \zeta_{i_bi_a} \left(\frac {z_b}{z_a} \right)} 
\end{equation} 
times a non-zero element of $R$. Thus, the residues above vanish if and only if
\[
F_1 \otimes \dots \otimes F_N \in \left( J(\bpsi^1)_{\bx^1,R} \underset{R}\otimes \dots \underset{R}\otimes \CS_{-\bn^N,R} + \dots + \CS_{-\bn^1,R} \underset{R}\otimes \dots \underset{R}\otimes J(\bpsi^N)_{\bx^N,R} \right)
\]
which implies that the map $\iota$ of \eqref{eqn:map in proof} is well-defined and injective. Thus, it remains to deal with its surjectivity. To this end, we note that $\iota$ is an isomorphism over $K = \BC((\varepsilon))$, because its domain and codomain have the same dimensions as $K$-vector spaces (as shown in the proof of Proposition~\ref{prop:tensor product}). In order to prove its surjectivity, it is therefore sufficient to define a left inverse
\begin{equation}
\label{eqn:jmath}
\jmath : \frac {V_{\ell}}{V_{\ell-1}} \longrightarrow L(\bpsi^1)_{\bx^1,R} \underset{R}\otimes \dots \underset{R}\otimes L(\bpsi^N)_{\bx^N,R} 
\end{equation}
Specifically, for any $\bar{F} \in V_{\ell}$ we define $\jmath(\bar{F})$ by considering the residues 
\begin{equation}
\label{eqn:multline}
\int_{z_n \text{ around }x_n} \dots \int_{z_1 \text{ around }x_1}
\frac {\bar{F} (z_1,\dots,z_n)z_1^{d_1}\dots z_n^{d_n}}{\prod_{1\leq a < b \leq n} \zeta_{i_bi_a} \left(\frac {z_b}{z_a} \right)} 
\end{equation}
\[
\prod_{s=1}^N \prod_{a=n^{s+1}+\dots+n^N+1}^{n^s+\dots+n^N} \psi^s_{i_a} \left( \frac {z_a}{1+\varepsilon \lambda_s} \right) \prod_{1 \leq s < t \leq N}  \prod_{b=n^{t+1}+\dots+n^N+1}^{n^t+\dots+n^N} \frac 1{z_b-q^{k_s+d_{i_b}}(1+\varepsilon \lambda_s)}
\]
where ``$z_a$ around $x_a$" refers to a contour of integration which is large compared to $\varepsilon$ but small enough to not include any other $x_b \neq x_a$; in other words, the integral over such a contour calculates the sum of residues at $z_a \in x_a + \varepsilon\BC[[\varepsilon]]$. However, such a residue can be non-zero only if:

\medskip 

\begin{itemize}[leftmargin=*]
	
\item $z_{n-n^1+1},\dots,z_n$ are set equal to $q^{\BZ}(1+\varepsilon \lambda_1)$ 

\medskip 

\item $z_{n-n^1-n^2+1},\dots,z_{n-n^1}$ are set equal to $q^{\BZ}(1+\varepsilon \lambda_1) \sqcup q^{\BZ}(1+\varepsilon \lambda_2)$ 

\medskip 

\item $\dots$ 

\medskip 

\item $z_1,\dots,z_{n^N}$ are set equal to $q^{\BZ}(1+\varepsilon \lambda_1) \sqcup \dots \sqcup q^{\BZ}(1+\varepsilon \lambda_N)$ 

\end{itemize}
	
\medskip 

\noindent The assumption $\bar{F} \in V_{\ell}$ forces the only surviving residue to be the one where the residues in $z_{n-n^1+1},\dots,z_n$ are taken at points in $q^{\BZ}(1+\varepsilon \lambda_1)$, $\dots$, the residues in $z_1,\dots,z_{n^N}$ are taken at points in $q^{\BZ}(1+\varepsilon \lambda_N)$. Such a residue vanishes for $\bar{F} \in V_{\ell-1}$, which implies that the map $\jmath$ is well-defined. The left inverse property
\[
\jmath \circ \iota (F_1 \otimes \dots \otimes F_N) = F_1 \otimes \dots \otimes F_N
\]
follows from the fact that if we replace $\bar{F}$ in \eqref{eqn:multline} by $\widetilde{F}$ of \eqref{eqn:widetilde f}, then the residues we encounter are precisely those on the second line of \eqref{eqn:product of residues}. 

\medskip 

\noindent The main reason why we opted to define \eqref{eqn:multline} by summing over all residues at $z_a \in x_a + \varepsilon \BC[[\varepsilon]]$ instead of just the residue at $z_a = x_a(1+\varepsilon\lambda_s)$ for a single $s \in \{1,\dots,N\}$ is that this ensures the target of the map $\jmath$ has coefficients in $R$ and not in $K = \BC((\varepsilon))$. Indeed, the integrals \eqref{eqn:multline} are all well-defined at $\varepsilon = 0$. 

\medskip 

\noindent As for the fact that the isomorphisms \eqref{eqn:filtered iso 1} interact with the filtration as in \eqref{eqn:filtered iso 2}, this is a consequence of the facts that
\[
\iota \left( \left( L(\bpsi^1)_{\bx^1,R} \underset{R}\otimes \dots \underset{R}\otimes L(\bpsi^N)_{\bx^N,R} \right)^{\geq d} \right)  \subseteq \frac {V_{\ell} \cap M(\widetilde{\bpsi})_{\bx,R}^{\geq d+\sigma(\widetilde{\bpsi})_{\bx^1,\dots,\bx^N}}} {V_{\ell-1} \cap M(\widetilde{\bpsi})_{\bx,R}^{\geq d+\sigma(\widetilde{\bpsi})_{\bx^1,\dots,\bx^N}}}
\]
\[
\jmath \left(\frac {V_{\ell} \cap M(\widetilde{\bpsi})_{\bx,R}^{\geq d}}{V_{\ell-1} \cap M(\widetilde{\bpsi})_{\bx,R}^{\geq d}}\right) \subseteq \left( L(\bpsi^1)_{\bx^1,R} \underset{R}\otimes \dots \underset{R}\otimes L(\bpsi^N)_{\bx^N,R} \right)^{\geq d-\sigma(\widetilde{\bpsi})_{\bx^1,\dots,\bx^N}}
\]
which are due to the fact that the operations \eqref{eqn:map in proof} and \eqref{eqn:jmath} involving multiplication and division (respectively) by a rational function whose order of vanishing is the number \eqref{eqn:sigma order}. \end{proof} 

\medskip 

\subsection{Multiplicativity of $q,t$-characters}
\label{sub:multiplicativity}

Let us recall the following generalization (\cite{H, Na 2}) of the deformed product of Subsection~\ref{sub:q,t sl2}. Let $\CM$ be the set of all Laurent monomials in the symbols $\{Y_{i,q^k}\}_{i \in I, k \in \BZ}$, and consider any function
\[
\Gamma : \CM \times \CM \rightarrow \BZ 
\]
which is anti-symmetric, satisfies 
\[
\Gamma \left(Y_{i,q^k}, A^{-1}_{j,q^{\ell}} \right) =  \delta_i^j \left(\delta_{\ell+d_i}^k - \delta_{\ell-d_i}^k \right)
\]
for all $i,j \in I$, $k,\ell \in \BZ$, and is additive with respect to multiplication of monomials. Define
\begin{equation}
\label{eqn:star}
m *_t m' = t^{\Gamma(m,m')}mm'
\end{equation}
for all $m,m' \in \CM$, and extend this notion to iterated $*_t$ products by associativity. It is easy to check the following equation for all $\bx^1,\dots, \bx^N \in \CQ$, with $\bx = \bx^1 \sqcup \dots \sqcup \bx^N$:
\begin{equation}
\label{eqn:equation}
2\sigma(\widetilde{\bpsi})_{\bx^1,\dots,\bx^N} = \tau(\bpsi)_{\bx} - \tau(\bpsi^1)_{\bx^1} - \dots - \tau(\bpsi^N)_{\bx^N} + \sum_{1 \leq s < t \leq N} 
\end{equation} 
\[
\left[ \Gamma(\bpsi^s,\bpsi^t) - \Gamma \left(\bpsi^s \prod_{i\in I} \prod_{a = n_i^1+\dots+n_i^{s-1}+1}^{n_i^1+\dots+n_i^{s}} A_{i,x_{ia}}^{-1}, \bpsi^t \prod_{j\in I} \prod_{b = n_j^1+\dots+n_j^{t-1}+1}^{n_j^1+\dots+n_j^{t}} A_{j,x_{jb}}^{-1} \right) \right] 
\]
With this in mind, Proposition~\ref{prop:tensor product strong} immediately implies the following.

\medskip 

\begin{corollary}
\label{cor:product}

For any $\widetilde{\bpsi}$ as in \eqref{eqn:particular psi}, we have
\begin{equation}
\label{eqn:cor product}
\chi_{q,t}^{\emph{shuf}}( M(\widetilde{\bpsi}) )  = t^{-\sum_{1 \leq a < b \leq N} \Gamma(\bpsi^a,\bpsi^b)} \chi_{q,t}^{\emph{shuf}}\left( L(\bpsi^1) \right) *_t \dots *_t \chi_{q,t}^{\emph{shuf}}\left( L(\bpsi^N) \right)
\end{equation}

\end{corollary}

\medskip 

\begin{proof} By taking $\varepsilon = 0$ and descending the isomorphism \eqref{eqn:filtered iso 2} to the associated graded yields isomorphisms
\begin{multline}
\label{eqn:filtered iso 3}
\bigoplus_{d_1+\dots+d_N = d-\sigma(\widetilde{\bpsi})_{\bx^1,\dots,\bx^N}} L(\bpsi^1)^{d_1}_{\bx^1} \otimes \dots \otimes L(\bpsi^N)^{d_N}_{\bx^N} \\ \xrightarrow{\sim}  \frac {V_{\ell}|_{\varepsilon=0} \cap M(\widetilde{\bpsi})_{\bx}^{\geq d}}{V_{\ell-1}|_{\varepsilon=0} \cap M(\widetilde{\bpsi})_{\bx}^{\geq d} + V_{\ell}|_{\varepsilon=0} \cap M(\widetilde{\bpsi})_{\bx}^{\geq d+1}} 
\end{multline}
for all $d \geq 0$. Summing the two sides of the equation above over all $\ell \in \{1,\dots,m\}$, weighted by $t^{\tau(\bpsi)_{\bx} - 2d}$, yields \eqref{eqn:cor product}. \end{proof}

\medskip

\subsection{$R$-valued pairings} 
\label{sub:pairing standard}

By analogy with Proposition~\ref{prop:pairing n}, there is a symmetric contravariant $R$-bilinear form
\begin{equation}
\label{eqn:pairing standard}
M(\widetilde{\bpsi})_{R} \underset{R}\otimes M(\widetilde{\bpsi})_{R} \xrightarrow{(\cdot,\cdot)_{R}} R
\end{equation}
defined as the direct sum over $\bn \in \nn$ of the pairings
\begin{equation}
\label{eqn:pairing standard n}
M(\widetilde{\bpsi})_{\bn,R} \underset{R}\otimes M(\widetilde{\bpsi})_{\bn,R} \xrightarrow{(\cdot,\cdot)_{\bn,R}} R
\end{equation}
given by formula \eqref{eqn:pairing n formula} with $\psi$ replaced by $\widetilde{\psi}$. It restricts for any $\bx \in \CQ_{\bn}$ to a pairing
\begin{equation}
\label{eqn:pairing standard x}
M(\widetilde{\bpsi})_{\bx,R} \underset{R}\otimes M(\widetilde{\bpsi})_{\bx,R} \xrightarrow{(\cdot,\cdot)_{\bx,R}} R
\end{equation}
given by formula \eqref{eqn:pairing x formula} with $\psi$ replaced by $\widetilde{\psi}$, and with the residues at $z_a = x_a$ replaced by the residues at $z_a = x_a (1+\varepsilon \lambda_t)$ for various $t \in \{1,\dots,N\}$. While the pairings above are all non-degenerate over $R$, a fact which is proved exactly as the analogous statements in Section~\ref{sec:algebra}, their restrictions to the central fiber
\[
M(\widetilde{\bpsi}) \otimes M(\widetilde{\bpsi}) \xrightarrow{(\cdot,\cdot)} \BC
\]
and 
\begin{align*} 
&M(\widetilde{\bpsi})_{\bn} \otimes M(\widetilde{\bpsi})_{\bn} \xrightarrow{(\cdot,\cdot)_{\bn}} \BC \\
&M(\widetilde{\bpsi})_{\bx} \otimes M(\widetilde{\bpsi})_{\bx} \xrightarrow{(\cdot,\cdot)_{\bx}} \BC
\end{align*} 
are in general degenerate. In order to measure the magnitude of this degeneracy, we define the following Jantzen-like filtration
\begin{align*}
&W^k_{R} = \left\{F \in M(\widetilde{\bpsi})_{R} \ \Big | \ (F,M(\widetilde{\bpsi})_{R}) \in (\varepsilon^k) \right\} \\
&W^k = \text{Im}\left(W^k_{R} \hookrightarrow M(\widetilde{\bpsi})_{R} \xrightarrow{|_{\varepsilon=0}} M(\widetilde{\bpsi})\right)
\end{align*}
For any $k \geq 0$, the associated graded vector space
\[
Q^k = W^k \Big/ W^{k+1}
\]
is a $\UU$-module, which is a straightforward consequence of the contravariance of the pairing \eqref{eqn:pairing standard}. For example, we have (see Proposition~\ref{prop:head}):
\begin{equation}
\label{eqn:one}
W^1 = J(\bpsi) \Big/ J(\widetilde{\bpsi}) \quad \Rightarrow \quad Q^0 = L(\bpsi)
\end{equation}

\medskip 

\subsection{Non-degenerate pairings} 
\label{sub:pairing non-degenerate}

Moreover, we can define a symmetric pairing
\begin{equation}
\label{eqn:pairing standard q}
Q^k \otimes Q^k \xrightarrow{(\cdot,\cdot)^k} \BC
\end{equation}
by the formula
\[
(v,w)^k = \frac {(\bar{v},\bar{w})_{R}}{\varepsilon^k} \Big|_{\varepsilon = 0}
\]
for any $v,w \in W^k$ with lifts $\bar{v},\bar{w}$ in $W^k_{R}$. It is easy to see that the right-hand side of the expression above does not depend on the choice of the lifts, and vanishes if either $v$ or $w$ actually lies in $W^{k+1}$. Moreover, as in the classical theory, the pairing \eqref{eqn:pairing standard q} is non-degenerate. We will write
\begin{align*}
&W^k = \bigoplus_{\bn \in \nn} W^k_{\bn}, \qquad W^k_{\bn} = \bigoplus_{\bx \in \CQ_{\bn}} W^k_{\bx} \\
&Q^k = \bigoplus_{\bn \in \nn} Q^k_{\bn}, \qquad Q^k_{\bn} = \bigoplus_{\bx \in \CQ_{\bn}} Q^k_{\bx} 
\end{align*}
for the natural decompositions of the Jantzen-like filtration in terms of $\bn$ and $\bx$ (respectively). The corresponding restricted pairings
\begin{align*}
&Q^k_{\bn} \otimes Q^k_{\bn} \xrightarrow{(\cdot,\cdot)^k_{\bn}} \BC \\
&Q^k_{\bx} \otimes Q^k_{\bx} \xrightarrow{(\cdot,\cdot)^k_{\bx}} \BC 
\end{align*}
are also non-degenerate, for any $\bn \in \nn$ and $\bx \in \CQ_{\bn}$. For any $\bx$, the subspace $W^k_{\bx}$ and the subquotient $Q^k_{\bx}$ inherit the filtration by order of vanishing at $\bx$:
\begin{equation}
\label{eqn:w filtration}
W^{k,\geq d}_{\bx} = W^k_{\bx} \cap M(\widetilde{\bpsi})_{\bx}^{\geq d}
\end{equation}
\begin{equation}
\label{eqn:q filtration}
Q^{k,\geq d}_{\bx} = W^{k,\geq d}_{\bx} \Big/ W^{k+1,\geq d}_{\bx}
\end{equation}
and so we may define
\[
\chi_{q,t}^{\text{shuf}}(Q^k) = [\bpsi] \sum_{d \geq 0} \sum_{\bx \in \CQ} \dim_{\BC} \left( Q^{k,d}_{\bx} \right) t^{\tau(\bpsi)_{\bx}-2d} \prod_{i \in I} A_{i,x_{i1}}^{-1} \dots A_{i,x_{in_i}}^{-1}
\]
where 
\[
Q^{k,d}_{\bx} = Q^{k,\geq d}_{\bx} \Big / Q^{k,\geq d+1}_{\bx}
\]

\medskip 

\begin{proof}[Proof of Theorem~\ref{thm:axiom 3 prime}.] By analogy with the proof of Theorem~\ref{thm:pairing}, one shows that
\begin{equation}
\label{eqn:pairing q}
\dim_{\BC}(Q^{k,d}_{\bx}) = \dim_{\BC}(Q^{k,\tau(\bpsi)_{\bx}+k-d}_{\bx})
\end{equation}
The $+k$ in the superscript in the right-hand side is due to the pairing \eqref{eqn:pairing standard q} having degree $\tau(\bpsi)_{\bx}+k$ due to the division by $\varepsilon^k$. Indeed, by analogy with Subsection~\ref{sub:proof axiom 1}, one can introduce a graded version of the pairing \eqref{eqn:pairing standard q} via the change of variables $z_a = x_a(1+u_a)$ and the assignment $\deg u_a = \deg \varepsilon = 1$. This allows us to prove that the orthogonal complements with respect to the pairing \eqref{eqn:pairing standard q} satisfy
\begin{equation}
\label{eqn:sup}
\left(Q^{k,\geq d}_{\bx}\right)^\vee \cong Q^k_{\bx} \Big/ Q^{k,>\tau(\bpsi)_{\bx}+k-d}_{\bx}
\end{equation} 
for all $d \geq 0$, which implies \eqref{eqn:pairing q}. Formula \eqref{eqn:pairing q} implies that
\begin{equation}
\label{eqn:skew symmetry}
\chi_{q,t^{-1}}^{\text{shuf}}(Q^k) = t^{2k} \chi_{q,t}^{\text{shuf}}(Q^k)
\end{equation}
There exist unique Laurent polynomials $P_{\widetilde{\bpsi}\bpsi'}^{(k)}(t) \in \BN[t^{\pm 1}]$ such that
\begin{equation}
\label{eqn:chi q}
\chi_{q,t}^{\text{shuf}}(Q^k) = \sum^{\text{dominant}}_{\bpsi' \leq \bpsi} P_{\widetilde{\bpsi}\bpsi'}^{(k)}(t) \cdot \chi_{q,t}^{\text{shuf}}(L(\bpsi'))
\end{equation}
(the existence of these Laurent polynomials will be proved in detail in the upcoming Subsection~\ref{sub:thm standard}). By \eqref{eqn:one}, we have
\[
P_{\widetilde{\bpsi}\bpsi'}^{(0)}(t) = \delta_{\bpsi'}^{\bpsi}
\]
Formula \eqref{eqn:skew symmetry} and Axiom $1$ for $\chi_{q,t}^{\text{shuf}}(L(\bpsi'))$ imply that
\[
P_{\widetilde{\bpsi}\bpsi'}^{(k)}(t^{-1}) = t^{2k} P_{\widetilde{\bpsi}\bpsi'}^{(k)}(t)
\]
Therefore, if we define
\[
P_{\widetilde{\bpsi}\bpsi'}(t,r) = \sum_{k \geq 0} P_{\widetilde{\bpsi}\bpsi'}^{(k)} (t) r^k
\]
we obtain precisely formula \eqref{eqn:functional identity}. Multiplying relation \eqref{eqn:chi q} by $r^k$, and then summing the result over all $k \geq 0$, yields precisely \eqref{eqn:axiom 3 prime}. \end{proof}

\medskip 

\subsection{Composition series}
\label{sub:thm standard}

To deduce Axiom $3$ for $\chi_{q,t}^{\text{shuf}}$ from Axiom $3'$ for $\chi_{q,t}^{\text{shuf}}$, we must further show that
\begin{equation}
\label{eqn:purity}
P_{\widetilde{\bpsi}\bpsi'}^{(k)} \in t^{-k} \BN, \quad \forall \bpsi' \leq \bpsi
\end{equation}
for any $k \geq 0$. In the present Subsection, we will show that Conjecture~\ref{conj:jantzen} implies \eqref{eqn:purity} (which would conclude the proof of Conjecture~\ref{conj:main}, as explained in the introduction). Thus, we suppose that we can choose a composition series
\begin{equation}
\label{eqn:composition series}
W^{k+1} = V_0 \subset V_1 \subset \dots \subset V_{n-1} \subset V_n = W^k
\end{equation}
such that for all $\ell \in \{1,\dots,n\}$,
\begin{equation}
\label{eqn:simple quotient}
L(\bpsi_\ell) \cong V_{\ell}/V_{\ell-1}
\end{equation}
is a simple module generated by the coset of some $F_{\ell} \in W^k$ that satisfies properties \eqref{eqn:conj 1} and \eqref{eqn:conj 2}. As in the proof of Theorem~\ref{thm:filtration}, the key step is the following.

\medskip 

\begin{claim}
\label{claim}

The isomorphism \eqref{eqn:simple quotient} respects the filtrations as follows
\begin{equation}
\label{eqn:want}
L(\bpsi_\ell)^{\geq d}_{\bx'} \cong \frac {V_{\ell} \cap M(\widetilde{\bpsi})^{\geq d'}_{\bx}}{V_{\ell-1} \cap M(\widetilde{\bpsi})^{\geq d'}_{\bx}} 
\end{equation}
for all $\bx = \by_{\ell} \sqcup \bx'$, where $d$ and $d'$ are related by the equation
\begin{equation}
\label{eqn:numbers}
2d' - \tau(\bpsi)_{\bx} = 2d_{\ell} - \tau(\bpsi)_{\by_{\ell}} + 2d - \tau(\bpsi_{\ell})_{\bx'}
\end{equation}

\end{claim}

\medskip 

\noindent Taking the associated graded version of the isomorphism \eqref{eqn:want} yields
\[
L(\bpsi_\ell)^{d}_{\bx'} \cong \frac {V_{\ell} \cap M(\widetilde{\bpsi})^{\geq d'}_{\bx}}{V_{\ell-1} \cap M(\widetilde{\bpsi})^{\geq d'}_{\bx} + V_{\ell} \cap M(\widetilde{\bpsi})^{\geq d'+1}_{\bx}} 
\]
Summing over $d \geq 0$ and $\bx' \in \CQ$ implies that $\chi_{q,t}^{\text{shuf}}\left(L(\bpsi_\ell) \right)$ equals
\[
[\bpsi] \sum_{d \geq 0} \sum_{\bx} \dim_{\BC} \left( \frac {V_{\ell} \cap M(\widetilde{\bpsi})^{\geq d'}_{\bx}}{V_{\ell-1} \cap M(\widetilde{\bpsi})^{\geq d'}_{\bx} + V_{\ell} \cap M(\widetilde{\bpsi})^{\geq d'+1}_{\bx}} \right) t^{\tau(\bpsi_{\ell})_{\bx'} - 2d} \prod_{i \in I} A_{i,x_{i1}}^{-1} \dots A_{i,x_{in_i}}^{-1} = 
\]
\[
= t^k [\bpsi] \sum_{d' \geq 0} \sum_{\bx} \dim_{\BC} \left( \frac {V_{\ell} \cap M(\widetilde{\bpsi})^{\geq d'}_{\bx}}{V_{\ell-1} \cap M(\widetilde{\bpsi})^{\geq d'}_{\bx} + V_{\ell} \cap M(\widetilde{\bpsi})^{\geq d'+1}_{\bx}} \right) t^{\tau(\bpsi)_{\bx} - 2d'} \prod_{i \in I} A_{i,x_{i1}}^{-1} \dots A_{i,x_{in_i}}^{-1}
\]
with the equality between the two lines due to \eqref{eqn:numbers} and the assumption $2d_{\ell} - \tau(\bpsi)_{\by_{\ell}} = k$ in Conjecture~\ref{conj:jantzen}. By summing the equality above over $\ell$, we obtain
\[
\sum_{\ell = 1}^n \chi_{q,t}^{\text{shuf}}\left(L(\bpsi_\ell) \right) = t^k [\bpsi] \sum_{d' \geq 0} \sum_{\bx} \dim_{\BC} \left( \frac {W^{k,\geq d'}_{\bx}}{W^{k+1,\geq d'}_{\bx} + W^{k,\geq d'+1}_{\bx}} \right) t^{\tau(\bpsi)_{\bx} - 2d'} \prod_{i \in I} A_{i,x_{i1}}^{-1} \dots A_{i,x_{in_i}}^{-1}
\]
The vector space inside the large round parentheses in the above relation is naturally isomorphic to $Q^{k,d'}_{\bx}$, which implies \eqref{eqn:purity}. 

\medskip 

\begin{proof}[Proof of Claim~\ref{claim}.] We will closely follow the proof of Theorem~\ref{thm:filtration}. The isomorphism \eqref{eqn:simple quotient} is given by
\[
L(\bpsi_\ell) \mapsto V_{\ell}/V_{\ell-1}, \qquad E \mapsto E * F_{\ell}
\]
It is elementary to show that 
\begin{equation}
\label{eqn:form 0}
E \in L(\bpsi_\ell)_{\bx'}^{\geq d} \quad \Rightarrow \quad E*F_{\ell} \in M(\widetilde{\bpsi})_{\bx}^{\geq d+d_{\ell}+\gamma_{\ell}}
\end{equation}
(where we recall that $\bx = \by_{\ell} \sqcup \bx'$) and
\[
\gamma_{\ell} = \sum_{y_{jb} \text{ entry of }\by_{\ell}} \sum_{x_{ia}\text{ entry of }\bx'} \left(\delta_{y_{jb}q^{d_{ij}}}^{x_{ia}} - \delta_i^j \delta_{y_{jb}}^{x_{ia}} \right) 
\]
Moreover, the elementary identity 
\[
\gamma_{\ell} = \frac {\tau(\bpsi)_{\bx} - \tau(\bpsi)_{\by_{\ell}} - \tau(\bpsi_{\ell})_{\bx'}}2
\]
implies that the assignment $E \mapsto E * F_{\ell}$ induces a linear map 
\[
L(\bpsi_\ell)^{\geq d}_{\bx'} \longrightarrow \frac {V_{\ell} \cap M(\widetilde{\bpsi})^{\geq d'}_{\bx}}{V_{\ell-1} \cap M(\widetilde{\bpsi})^{\geq d'}_{\bx}}
\]
where $d$ and $d'$ are related by equation \eqref{eqn:numbers}. The linear map above is injective due to the fact that \eqref{eqn:simple quotient} is an isomorphism, so it remains to prove that it is surjective. To this end, note that \eqref{eqn:sup} and the defining properties of $F_{\ell}$ allow us to choose
\[
F_{\ell}' \in W^{k,\geq \tau(\bpsi)_{\by_{\ell}}-d_{\ell}+k}_{\by_{\ell}} 
\]
such that
\[
(F_{\ell},F_{\ell}')^k = 1 \qquad \text{and} \qquad \left(\frac {V_{\ell-1}}{W^{k+1}},F_{\ell}' \right)^k = 0
\]
Assume for the purpose of contradiction that some
\begin{equation}
\label{eqn:form 1}
E*F_{\ell} \in V_{\ell} \cap M(\widetilde{\bpsi})^{\geq d'}_{\bx}
\end{equation}
for some
\[
E \in L(\bpsi_\ell)_{\bx'} \backslash L(\bpsi_\ell)^{\geq d}_{\bx'}
\]
This implies that there exists $E' \in L(\bpsi_\ell)_{\bx'}^{> \tau(\bpsi_{\ell})_{\bx'} - d}$ such that
\[
(E,E')_{\bx'} \neq 0
\]
However, we have
\[
(E,E')_{\bx'} = (E*F_{\ell}, E' * F_{\ell}')^k_{\bx}
\]
which is proved just like Claim~\ref{claim:pairing} (using the contravariance of the pairing on the right, as well as the fact that $F_{\ell}$ is a singular vector of $V_{\ell}/V_{\ell-1}$). Therefore, 
\begin{equation}
\label{eqn:form 3}
(E*F_{\ell}, E' * F_{\ell}')^k_{\bx} \neq 0
\end{equation}
By analogy with \eqref{eqn:form 0}, the fact that $E' \in L(\bpsi_\ell)_{\bx'}^{> \tau(\bpsi)_{\bx'} - d}$ implies
\begin{equation}
\label{eqn:form 2}
E'*F'_{\ell} \in W^{k,> \tau(\bpsi_{\ell})_{\bx'} - d' + \tau(\bpsi)_{\by_{\ell}}-d_{\ell}+k + \frac {\tau(\bpsi)_{\bx} - \tau(\bpsi)_{\by_{\ell}} - \tau(\bpsi_{\ell})_{\bx'}}2}_{\bx}
\end{equation}
then formulas \eqref{eqn:form 1} and \eqref{eqn:form 2} contradict \eqref{eqn:form 3} in light of \eqref{eqn:sup}. \end{proof}

\end{document}